\documentclass[12pt,leqno]{amsart}

\usepackage[T1]{fontenc}

\usepackage[
  a4paper,
  top=1.2in,
  bottom=1.2in,
  left=1in,
  right=1in,
  headheight=0.5in,
  footskip=0.5in
]{geometry}

\usepackage[none]{hyphenat}  

\usepackage{amssymb}   
\usepackage{mathrsfs}  
\IfFileExists{accents.sty}{\usepackage{accents}}{}   
\IfFileExists{mathdots.sty}{\usepackage{mathdots}}{}  
\usepackage{nccmath}   
\IfFileExists{stmaryrd.sty}{\usepackage{stmaryrd}}{}  
\usepackage{marvosym}  
\usepackage{scalerel}
\usepackage{xurl}

\usepackage{graphicx}  
\usepackage[dvipsnames]{xcolor}
\usepackage{tikz}     
\usepackage{float}    

\usepackage[format=plain,justification=centering]{caption}
\usepackage{subfig}   

\usepackage[shortlabels]{enumitem}
\setlist[itemize,enumerate]{leftmargin=11mm}

\usepackage{comment}

\usepackage[foot]{amsaddr}
\usepackage[nodayofweek]{datetime}

\IfFileExists{keytheorems.sty}{\usepackage[thmtools-compat]{keytheorems}}{\usepackage{thmtools,thm-restate}}

\usepackage{cite}

\usepackage{hyperref}
\hypersetup{
  colorlinks=true,
  linkcolor=black,
  urlcolor=Blue,
  citecolor=black
}

\usepackage[capitalise,nameinlink]{cleveref}

\crefname{conjecture}{Conjecture}{Conjectures}
\crefname{question}{Question}{Questions}
\crefname{observation}{Observation}{Observations}

\IfFileExists{keytheorems.sty}{%
\newkeytheorem{theorem}[parent=section]

\newkeytheorem{
  statement,lemma,proposition,corollary,conjecture,
  question,observation,claim,fact
}[sibling=theorem,style=plain]

\newkeytheorem{axiom,definition,example}[
  sibling=theorem,
  style=definition
]

\newkeytheorem{remark}[sibling=theorem,style=remark]

}{%
\newtheorem{theorem}{Theorem}[section]

\newtheorem{lemma}[theorem]{Lemma}

\newtheorem{corollary}[theorem]{Corollary}
\newtheorem{conjecture}[theorem]{Conjecture}
\newtheorem{question}[theorem]{Question}
\newtheorem{observation}[theorem]{Observation}

\theoremstyle{definition}

\theoremstyle{remark}

\theoremstyle{plain}
}

\newcommand{\mf}{\mathfrak}
\newcommand{\mca}{\mathcal}
\newcommand{\poi}{\mathbb{N}}
\newcommand{\eps}{\varepsilon}
\newcommand{\sr}{\mathsf{sr}}

\newcommand{\er}{\mathsf{ER}}
\newcommand{\ram}{\mathsf{R}}
\newcommand{\supp}{\mathsf{supp}}
\newcommand{\ar}{\mathsf{A}}
\newcommand{\smallparen}[2][0.7]{\scaleobj{#1}{\boldsymbol{(}}#2\scaleobj{#1}{\boldsymbol{)}}}

\newcommand{\dd}{\text{-}}

\newcommand{\bigmath}[2][0.75]{%
  \mathord{\scalebox{#1}{$\displaystyle #2$}}%
}

\newcounter{tbox}
\crefname{tbox}{Statement}{Statements}

\newcommand{\sta}[1]{%
  \par\medskip\medskip
  \refstepcounter{tbox}%
  \noindent
  \parbox{\linewidth}{(\thetbox) \emph{#1}}%
  \par\vspace*{0.3cm}%
}

\newcommand{\mylongtitle}[1]{%
  \ifodd\value{page}%
    \protect\parbox{0.97\linewidth}{#1}\hfill
  \else
    \hfill\protect\parbox{0.97\linewidth}{#1}%
  \fi
}

\usepackage{letterspace}
\title[Lexicographic amplification for directed hypergraphs]{%
  \textls*[-15]{Lexicographic amplification for directed hypergraphs}}

\author{Sepehr Hajebi$^{\ast\dagger}$}

\thanks{$^{\ast}$ Department of Mathematics, University of Toronto,
  Toronto, Ontario, Canada.}
\thanks{$^{\dagger}$ Supported by the Canada Postdoctoral Research Award (CPRA) program.}

\date{\today}

\begin{document}

\begin{abstract}
An \textit{$r$-digraph} consists of finitely many vertices and arcs, where each arc is an ordered $r$-tuple of pairwise distinct vertices (and distinct arcs with the same support are allowed). We prove an amplification theorem for $r$-digraphs, asserting (roughly) that for every integer $r\geq 3$, there are arbitrarily large $r$-digraphs with subpolynomial independence number that agree with lexicographic powers of a single arc on every small subdigraph (whereas each such power as a whole has polynomial-size independent sets -- hence the ``amplification''). This innocent-looking theorem, applied as a black box, resolves a number of open problems concerning polynomial growth of variants of Ramsey numbers; namely, it yields:

\begin{itemize}[itemsep=1mm,topsep=3pt,leftmargin=6mm]
    \item A proof of a conjecture due to Conlon, Fox, Gunby, He, Mubayi, Suk, Verstra\"{e}te, and Yu that characterizes, for each $r\geq 3$, the $r$-uniform hypergraphs $H$ for which the \textit{off-diagonal Ramsey number} $\ram(H,n)$ is polynomial in $n$, and in fact a proof of a stronger conjecture due to He and Nie that characterizes polynomial growth of hypergraph \textit{Erd\H{o}s-Rogers functions} for all uniformities $r\geq 3$.  These results conclude an extensive line of work initiated by Erd\H{o}s and Hajnal in 1972 on polynomial growth of off-diagonal hypergraph Ramsey numbers.
    
    \item A disproof of the \textit{multicolor Erd\H{o}s-Hajnal conjecture} for every number of colors at least three, along with a characterization of all true instances for every number of colors at least four. These results give negative answers to problems of Conlon, Fox, and R\"{o}dl, and of Axenovich and Weber. They also disprove a weakening of the multicolor Erd\H{o}s-Hajnal conjecture due to Axenovich and Weber.
    
    \item A disproof of the \textit{directed Erd\H{o}s-Hajnal conjecture} due to Harutyunyan, McDiarmid, and Puig i Surroca (already for the cyclic triangle), and of a stronger conjecture of Harutyunyan, Le, Newman, and Thomass\'e, that the dichromatic number of digraphs with no cyclic triangle is polynomially bounded by their independence number.
\end{itemize}

The proof of our amplification theorem proceeds in three steps:

\begin{enumerate}[1.,itemsep=1mm,topsep=3pt,leftmargin=6mm]
\item First, for all $h\geq 1$ and $r\geq 3$, we construct an $r$-digraph $G$ whose Shannon capacity is smaller than its number of vertices, such that the lexicographic powers of $G$ agree with lexicographic powers of a single arc on subdigraphs with at most $h$ arcs. 
\item Then, for every $r$-digraph $G$ with submaximal Shannon capacity, we obtain a constant $\eps>0$ such that, for every $s\in\poi$ and all sufficiently large $n\in \poi$, at most an $n^{-\eps n}$ fraction of the ordered $n$-tuples of vertices in the $s^{\rm th}$ tensor power of a suitable lexicographic power of $G$ have independent support.
\item Finally, using a new notion of power for $r$-digraphs (roughly a union of blowups of tensor powers indexed by the hyperedges of a regular uniform hypergraph), we turn the polynomial saving of $n^\eps$ per entry from step~2 into the wherewithal for a single $r$-digraph $G$ of submaximal Shannon capacity supplied by step~1 to serve as the seed for arbitrarily large Ramsey constructions (while maintaining the local agreement from step 1 with lexicographic powers of an arc).
\end{enumerate}

The first step combines an elementary construction of arc-colored digraphs with an application of Tao's slice-rank method. The second and third steps feature several novel techniques that we believe are of independent interest.
\end{abstract}
\maketitle

\section{Introduction}\label{sec:intro}
\subsection{Overview}\label{subsec:overview} This paper proves, for every integer $r\geq 3$, an amplification theorem for \textit{$r$-uniform directed hypergraphs}, or \textit{$r$-digraphs} for short. Stated as \Cref{thm:main} below, this result says that for each $r\geq 3$, every $c\in \poi$ and all sufficiently large $n\in \poi$, there exists an $r$-digraph $G$ on $n^c$ vertices and with no independent set of cardinality $n$ such that $G$ agrees with some lexicographic power of a single arc on every subdigraph with few arcs. (All necessary definitions will be given in Subsection~\ref{subsec:prelim}.)

\begin{restatable}[Lexicographic amplification for $r$-digraphs]{theorem}{main}\label{thm:main}
Let $c,h,r\in \poi$ with $h\geq 2$ and $r\geq 3$, and let 
$$n_0=2^{2^{37(hr)^2}(c+1)^{h}}.$$
Then, for every integer $n\geq n_0$, there exists an $h$-lexicographic $r$-digraph $G$ such that $|V(G)|=n^c$ and $\alpha(G)<n$.
\end{restatable}

\Cref{thm:main} is a powerful tool for establishing superpolynomial lower bounds for variants of Ramsey numbers in restricted settings. In this work, we give three (groups of) such applications, each requiring only a small amount of work beyond applying \Cref{thm:main} as a black box. Specifically,

\begin{itemize}[itemsep=1.5mm,leftmargin=7mm]
    \item We prove a conjecture of Conlon, Fox, Gunby, He, Mubayi, Suk, Verstra\"{e}te, and Yu \cite{mainconjecture}, that for each integer $r\geq 3$ and every $r$-uniform hypergraph $H$, the \textit{off-diagonal Ramsey number} $\ram(H,n)$ is polynomial in $n$ if and only if $H$ is isomorphic to a subgraph of some lexicographic power of a single hyperedge. In fact, we prove a stronger conjecture due to He and Nie \cite{ERconj}, that for every integer $r\geq 3$ and fixed $r$-graphs $F$ and $H$ (where $F$ has at least one hyperedge), the \textit{Erd\H{o}s-Rogers function} $\er_{F,H}(n)$ is polynomial in $n$ if and only if $H$ is isomorphic to a subgraph of some lexicographic power of $F$. (When $F$ is a single hyperedge, the two conjectures are identical.)
    
    \item We disprove the \textit{multicolor Erd\H{o}s-Hajnal conjecture} \cite{ErdosHajnal1989,FoxGrinshpunPach}, asserting that for each integer $C\geq 2$ and every $C$-edge-colored complete graph $H$, there exists $\gamma\in (0,1)$ such that every $n$-vertex $C$-edge-colored complete graph with no (induced) copy of $H$ contains a set of at least $n^{\gamma}$ vertices within which at least one color is missing. We show that the conjecture fails even when $C=4$ and $H$ is a rainbow triangle, and when $C=3$ and $H$ is the two-edge-coloring of the four-vertex complete graph with each color inducing a four-vertex path. These cases in particular resolve a problem of Conlon, Fox, and R\"{o}dl \cite[Problem~4]{ConlonFoxRodl} in the negative, disprove a conjecture of Axenovich and Weber \cite[Conjecture~2]{AxenovichWeber}, and answer their questions \cite[Questions~1 and~2]{AxenovichWeber} in the negative as well. From the above results, we also derive, for every number of colors $C\geq 4$, a complete characterization of all $C$-edge-colored complete graphs $H$ for which the multicolor Erd\H{o}s-Hajnal conjecture is true.
    
    \item We disprove the \textit{directed Erd\H{o}s-Hajnal conjecture}, due to Harutyunyan, McDiarmid, and Puig i Surroca \cite{diEHconj}, that for every tournament $H$, there exists $\eps\in (0,1)$ such that every $n$-vertex digraph with no (induced) copy of $H$ (and no digons) has an acyclic induced subdigraph on at least $n^{\eps}$ vertices. We show that the conjecture fails already when $H$ is the cyclic triangle (and so it holds if and only if $H$ is transitive). This also refutes a stronger conjecture of Harutyunyan, Le, Newman, and Thomass\'e \cite[Conjecture~1.6]{HarutyunyanLeNewmanThomasse}, that the dichromatic number of every digraph with no cyclic triangle is polynomially bounded by its independence number.
\end{itemize}

The exact definitions and statements, along with more background on each conjecture, will appear in the corresponding subsection of \Cref{sec:app}.

\subsection{Organization}\label{subsec:org} The remainder of this paper is organized as follows. In the next subsection, we set up some notation and terminology to be used throughout the paper. More specialized notations and definitions will be given immediately before their first use. \Cref{sec:app} is devoted to the applications of \Cref{thm:main}, where we prove the results described in the three bullets above. Starting in \Cref{sec:ingredients}, we embark on the proof of \Cref{thm:main}. There we outline the three main steps in the proof, namely Theorems~\ref{thm:smallshannon}, \ref{thm:indcounting}, and \ref{thm:amplification}, and derive \Cref{thm:main} from them. We then prove those three results, in reverse order, in Sections~\ref{sec:amplification}, \ref{sec:counting}, and \ref{sec:smallshannon}.

\subsection{Preliminaries}\label{subsec:prelim}
Here, we introduce the basic notations and terminology that we will use throughout the rest of this paper.

\subsubsection{{\rm \bf Sets, functions and tuples}}
All logarithms are to base $2$.
We denote the set of all positive integers by $\poi$, and for every integer $k$, we write $[k]$ for the set of all positive integers at most $k$ (so $[k]=\varnothing$ whenever $k\leq 0$). For a set $A$ and integer $k\geq 0$, the set of all $k$-subsets of $A$ is denoted by $\binom{A}{k}$. For sets $A,B$, we denote the set of all functions from $A$ to $B$ by $B^{A}$. If $A=[n]$ for some $n\in \poi$, we write $B^{n}$ instead of $B^{[n]}$, and identify each $x\in B^{n}$ with the ordered $n$-tuple $(x(1),\ldots,x(n))$. For $x\in B^{n}$ and $i\in [n]$, we sometimes write $x_i$ instead of $x(i)$ (while making sure that this does not cause any ambiguity). For $f\in A^B$, $X\subseteq B$, $Y\subseteq A$, $n\in \poi$ and $x\in B^n$, we write $f(X)=\{f(x):x\in X\}$, $f^{-1}(Y)=\{x\in B:f(x)\in Y\}$, and $f(x)=(f(x_1),\ldots,f(x_n))\in A^n$. We also write $\supp(x)=\{x_1,\ldots,x_n\}$ for the support of $x$, and define 
$$B^{\underline{n}}=\{y\in B^n:|\supp(y)|=n\}.$$

\subsubsection{{\rm \bf Hypergraphs}}
A \textit{hypergraph} $G$ is an ordered pair $(V(G),E(G))$, where $V(G)$ is a finite set of \textit{vertices} and $E(G)$ is a set of nonempty subsets of $V(G)$, called the \textit{hyperedges}. Two hypergraphs $G_1=(V_1,E_1)$ and $G_2=(V_2,E_2)$ are \textit{isomorphic} if there exists a bijective map $f:V_1\to V_2$ such that for every $e\subseteq V_1$, we have $e\in E_1$ if and only if $f(e)\in E_2$. A \textit{subgraph} of $G$ is a hypergraph $G'$ with $V(G')\subseteq V(G)$ and $E(G')\subseteq E(G)$. We say that $G'$ is \textit{induced} if $E(G')=\{e\in E(G):e\subseteq V(G')\}$. For $X\subseteq V(G)$, we denote by $G[X]$ the induced subgraph of $G$ with vertex set $X$. An (\textit{induced}) \textit{copy} of a hypergraph $H$ in $G$ is an (induced) subgraph of $G$ isomorphic to $H$. A \textit{stable set} in a hypergraph $G$ is a set $S$ of vertices that contains no hyperedge, and $\alpha(G)$ is the maximum cardinality of a stable set in $G$. For an integer $r\geq 2$, an \textit{$r$-uniform} hypergraph, or an \textit{$r$-graph}, is a hypergraph in which every hyperedge has cardinality $r$. An $r$-graph is \textit{complete} if all $r$-subsets of its vertices are hyperedges. The notation $K_n^{\smallparen{r}}$ stands for the complete $r$-graph on $n\in \poi$ vertices (which is unique up to isomorphism).

\subsubsection{{\rm \bf Lexicographic powers of $r$-graphs}}
Let $r\geq 2$ be an integer. For an $r$-graph $G=(V,E)$ and integer $n\in \poi$, the $n^{\rm th}$ \textit{lexicographic power} of $G$, denoted by $G^{\mkern2mu\odot n}$, is the $r$-graph with vertex set $V^n$ such that an $r$-subset $\{x_1,\ldots,x_r\}$ of $V^n$ is a hyperedge of $G^{\mkern2mu\odot n}$ if and only if there exists $i\in [n]$ such that $\{x_1(i),\ldots,x_r(i)\}\in E$ and $x_1(j)=\cdots=x_r(j)$ for all $j\in [i-1]$. For $r$-graphs $F$ and $H$, we say that $H$ is \textit{$F$-lexicographic} if $H$ is isomorphic to a subgraph of $F^{\mkern2mu\odot n}$ for some $n\in \poi$, and we say that $H$ is \textit{lexicographic} if $H$ is $K_r^{\smallparen{r}}$-lexicographic. For an $r$-graph $F$ and $h\in \poi$, we say that an $r$-graph $G$ is \textit{$(F,h)$-lexicographic} if every subgraph of $G$ with at most $h$ hyperedges is $F$-lexicographic. We also say that $G$ is \textit{$h$-lexicographic} if $G$ is $(K_r^{\smallparen{r}},h)$-lexicographic.

\subsubsection{{\rm \bf Directed uniform hypergraphs}}
Let $r\geq 2$ be an integer. An \textit{$r$-digraph} $G$ is a pair $(V(G),A(G))$, where $V(G)$ is a finite set of \textit{vertices} and $A(G)\subseteq V(G)^{\underline{r}}$. Each element of $A(G)$ is called an \textit{arc}; note that $G$ may have distinct arcs with the same support. We say that $G$ is \textit{simple} if no two distinct arcs of $G$ have the same support, and by a \textit{digraph} we mean a simple $2$-digraph\footnote{We will only use (simple) digraphs in Subsection~\ref{subsec:diEH}, and in the very last section.}. We denote by $\ar_r$ the $r$-digraph with vertex set $[r]$ and a single arc $(1,\ldots,r)$. Two $r$-digraphs $G_1=(V_1,A_1)$ and $G_2=(V_2,A_2)$ are \textit{isomorphic} if there exists a bijective map $f:V_1\to V_2$ such that for every $a\in V_1^{\underline{r}}$, we have $a\in A_1$ if and only if $f(a)\in A_2$. A \textit{subdigraph} of $G$ is an $r$-digraph $G'$ with $V(G')\subseteq V(G)$ and $A(G')\subseteq A(G)$, and we say that $G'$ is \textit{induced} if $A(G')=\{a\in A(G):\supp(a)\subseteq V(G')\}$. For $X\subseteq V(G)$, we denote by $G[X]$ the induced subdigraph of $G$ with vertex set $X$. An (\textit{induced}) \textit{copy} of an $r$-digraph $H$ in $G$ is an (induced) subdigraph of $G$ isomorphic to $H$. A set $S\subseteq V(G)$ is \textit{stable} in $G$ if there is no arc $a\in A(G)$ with $\supp(a)\subseteq S$. We denote by $\alpha(G)$ the maximum cardinality of a stable set in $G$.

\subsubsection{{\rm \bf Powers of $r$-digraphs}}
Three notions of powers for $r$-digraphs\footnote{As with lexicographic powers, tensor and strong powers also have analogous definitions for undirected uniform hypergraphs. But we do not need those definitions here.} will be used extensively in this paper. Let $n,r\in \poi$ with $r\geq 2$. For an $r$-digraph $G=(V,A)$, the $n^{\rm th}$ \textit{tensor power}, \textit{strong power}, and \textit{lexicographic power} of $G$ are denoted respectively by 
$G^{\times n}$, $G^{\mkern2mu\boxtimes n}$ and $G^{\mkern2mu\odot n}$. These are all $r$-digraphs with vertex set $V^n$, whose arc sets are defined as follows. Let 
$(x_1,\ldots,x_r)\in (V^n)^{\underline{r}}$. Let $I$ be the set of all $i\in [n]$ for which $x_1(i),\ldots,x_r(i)$ are not all equal. Note that $I\neq \varnothing$ because $x_1,\ldots,x_r$ are all distinct. Let $i_0=\min I$. Then,
\medskip

\begin{itemize}[itemsep=1.5mm,topsep=3pt]
    \item $(x_1,\ldots,x_r)\in A(G^{\times n})$ if and only if $(x_1(i),\ldots,x_r(i))\in A$ for every $i\in[n]$.
    \item $(x_1,\ldots,x_r)\in A(G^{\mkern2mu\boxtimes n})$ if and only if $(x_1(i),\ldots,x_r(i))\in A$ for every $i\in I$.
    \item $(x_1,\ldots,x_r)\in A(G^{\mkern2mu\odot n})$ if and only if $(x_1(i_0),\ldots,x_r(i_0))\in A$.
\end{itemize}
\medskip

Note that $G^{\times n}$ is a subdigraph of $G^{\mkern2mu\boxtimes n}$, which in turn is a subdigraph of $G^{\mkern2mu\odot n}$. We say that an $r$-digraph $H$ is \textit{lexicographic} if $H$ is isomorphic to a subdigraph of $\ar_r^{\mkern2mu\odot n}$ for some $n\in \poi$. For $h\in \poi$, we say that an $r$-digraph $G$ is \textit{$h$-lexicographic} if every subdigraph of $G$ with at most $h$ arcs is lexicographic.

\section{Applications}\label{sec:app}
Let us begin by addressing a natural question: What about \Cref{thm:main} makes it suitable for all the applications we are about to discuss? In those applications, we start with an $h$-lexicographic $r$-digraph given by the amplification theorem, ``embed'' a specific structure onto each arc, and then take their union to obtain a large structure that will prove or disprove the corresponding statement. There are two features of \Cref{thm:main} that make this approach work. First, being $h$-lexicographic ensures that every sufficiently small substructure of the resulting large structure is ``composite,'' meaning roughly that it is obtained from smaller structures by ``blowups.'' Second, the substructures embedded onto the arcs must be ``compatible'' (so that the large union structure is well defined). This is exactly where being \textit{directed} come to the rescue. The key lies almost entirely in a simple feature of $2$-lexicographic $r$-digraphs: if the supports of two arcs $a_1,a_2$ share at least two vertices, then every vertex in $\supp(a_1)\cap \supp(a_2)$ occupies the same entry position in both $a_1$ and $a_2$. It is useful to state and prove this as a separate lemma:

\begin{lemma}\label{lem:samepositions}
Let $h,r\geq 2$ be integers, let $G$ be an $h$-lexicographic $r$-digraph, and let $a=(x_1,\ldots,x_r)$ and $a'=(x'_1,\ldots,x'_r)$ be two arcs of $G$ with $|\supp(a)\cap \supp(a')|\geq 2$. Then, for all $i,i'\in [r]$, if $x_i=x'_{i'}$, then $i=i'$.
\end{lemma}

\begin{proof}
Since $G$ is $h$-lexicographic and $h\geq 2$, it follows that there exist $n\in \poi$ and an injective map $x\mapsto y_x$ from $\supp(a)\cup \supp(a')$ to $[r]^n$ such that
$$(y_{x_1},\ldots,y_{x_r})\quad \text{ and }\quad (y_{x'_1},\ldots,y_{x'_r})$$
are both arcs of $\ar_r^{\odot n}$. Let $j\in [n]$ be minimum for which $y_{x_1}(j),\ldots,y_{x_r}(j)$ are not all equal, and let $j'\in [n]$ be minimum for which $y_{x'_1}(j'),\ldots,y_{x'_r}(j')$ are not all equal. Then, by the definition of lexicographic powers, we have
$$(y_{x_1}(j),\ldots,y_{x_r}(j))=(y_{x'_1}(j'),\ldots,y_{x'_r}(j'))=(1,\ldots,r).$$
Choose distinct $u,v\in \supp(a)\cap \supp(a')$. By the choice of $j$ and $j'$ and the above equality, we have $j=j'=\min\{k\in [n]:y_u(k)\neq y_v(k)\}$. Now, let $i,i'\in [r]$ with $x_i=x'_{i'}$. Then $y_{x_i}=y_{x'_{i'}}$, and so
$$i=y_{x_i}(j)=y_{x'_{i'}}(j')=i'.$$
This completes the proof of \Cref{lem:samepositions}.
\end{proof}

\subsection{Off-diagonal Ramsey numbers and Erd\H{o}s-Rogers functions}
Let $r\geq 2$ be an integer. For an $r$-graph $H$ and $n\in \poi$, the (off-diagonal) \textit{Ramsey number} $\ram(H,n)$ is the minimum $N\in \poi$ for which every red/blue coloring of the hyperedges of $K_N^{\smallparen{r}}$ contains either a red copy of $H$ or a blue copy of $K_n^{\smallparen{r}}$. Equivalently, $\ram(H,n)$ is the minimum $N\in \poi$ such that every $N$-vertex $r$-graph $G$ with $\alpha(G)<n$ contains a copy of $H$. It is well known that $\ram(H,n)$ is polynomial in $n$ for every fixed $H$ when $r=2$; for $r=3$, however, this fails even for $H=K_4^{\smallparen{3}}$ (see \cite{CFS}).

The question of which $r$-graphs $H$ retain a polynomial bound for $\ram(H,n)$ has consequently kept Ramsey theorists busy for decades; while this question appears to have been raised explicitly first by Conlon at an AIM workshop in 2015 \cite{Conlon2015,mainconjecture}, its origins go back to work of Erd\H{o}s and Hajnal \cite{ErdosHajnal1972} in 1972. In particular, Erd\H{o}s and Hajnal proved \cite{ErdosHajnal1972} that in the case $r=3$, the Ramsey number $\ram(H,n)$ is polynomial in $n$ if $H$ is lexicographic (see also \cite{newbounds,FoxHe} for related work). Similar methods extend this result to every $r\geq 3$ (see, for instance, \cite{linear}). Conlon, Fox, Gunby, He, Mubayi, Suk, Verstra\"{e}te, and Yu \cite{mainconjecture} famously conjectured\footnote{Their Conjecture~1.1 in \cite{mainconjecture} concerns only the case $r=3$, and they propose its extension to higher uniformities in \cite[Section~4]{mainconjecture}. The formulation for all uniformities also appears elsewhere; for instance, in \cite{linear}.} that the converse is also true:

\begin{conjecture}[Conlon, Fox, Gunby, He, Mubayi, Suk, Verstra\"{e}te, Yu {\cite{mainconjecture}}]\label{conj:mainramsey}
Let $r\geq 3$ be an integer. Then, for an $r$-graph $H$, there exists $c\in \poi$ such that $\ram(H,n)\leq n^c$ for every $n\in \poi$ (if and) only if $H$ is lexicographic.
\end{conjecture}

Our first application of \Cref{thm:main} is to give a full proof of \Cref{conj:mainramsey} for all $r\geq 3$. In fact, we prove a stronger (and more recent) conjecture of He and Nie \cite{ERconj} that the same characterization holds for polynomial growth of hypergraph Erd\H{o}s-Rogers functions. Fix an integer $r\geq 2$. For $r$-graphs $F$ and $G$, we denote by $\alpha_F(G)$ the maximum cardinality of a set $S\subseteq V(G)$ such that $G[S]$ contains no copy of $F$; thus, $\alpha_F(G)=\alpha(G)$ when $F=K_r^{\smallparen{r}}$. For fixed $r$-graphs $F$ and $H$, the (generalized) \textit{Erd\H{o}s-Rogers function} $\er_{F,H}(n)$, evaluated at $n\in \poi$, is the minimum $N\in \poi$ such that every $N$-vertex $r$-graph $G$ with $\alpha_F(G)<n$ contains a copy of $H$. In particular, $\er_{F,H}(n)=\ram(H,n)$ when $F=K_r^{\smallparen{r}}$.

He and Nie \cite{ERconj} proved the direct analogue of the result of Erd\H{o}s and Hajnal \cite{ErdosHajnal1972} for Erd\H{o}s-Rogers functions, namely that $\er_{F,H}(n)$ is polynomial in $n$ if $H$ is $F$-lexicographic. They further conjectured that the converse is also true:

\begin{conjecture}[He and Nie {\cite{ERconj}}]\label{conj:ER}
Let $r\geq 3$ be an integer. Then, for $r$-graphs $F$ and $H$ with $E(F)\neq\varnothing$, there exists $c\in \poi$ such that $\er_{F,H}(n)\leq n^c$ for every $n\in \poi$ (if and) only if $H$ is $F$-lexicographic.
\end{conjecture}

We prove \Cref{conj:ER}. Remarkably, despite considerable effort and several partial results \cite{onoffdiagonal,mainconjecture,linear,newbounds,orientedpallete}, even \Cref{conj:mainramsey} had remained open\footnote{The case $r=3$ had particularly attracted a great deal of attention. For this reason, shortly before the present work, we released a separate, self-contained account of the proof of \Cref{conj:mainramsey} for $r=3$, joint with Gishboliner and Li \cite{3uniform}, so that readers can access that proof without first having to wade through the full technical machinery developed here.} when $r=3$ and $H$ is the $7$-vertex Fano plane.

We apply \Cref{thm:main} to prove the following strengthening of the ``only if'' implication of \Cref{conj:ER}. For an integer $r\geq 2$ and $r$-graphs $F$ and $G$, we write $\alpha^{\rm ind}_F(G)$ for the maximum cardinality of a set $S\subseteq V(G)$ such that $G[S]$ contains no \textit{induced} copy of $F$.

\begin{theorem}\label{thm:generalER}
Let $r\geq 3$ be an integer and let $F$ be an $r$-graph with $|V(F)|=\phi\in \poi$ and $E(F)\neq\varnothing$. Then, for all integers $c,h\in \poi$ with $h\geq 2$, and every integer
$$n\geq 2^{2^{37(h\phi)^2}(c+1)^h},$$
there exists an $(F,h)$-lexicographic $r$-graph $G$ with $|V(G)|=n^c$ and $\alpha^{\rm ind}_F(G)<n$.
\end{theorem}

\begin{proof}
Let $V(F)=\{v_1,\ldots,v_{\phi}\}$. Since $\phi\geq r\geq 3$, it follows from \Cref{thm:main} applied with uniformity $\phi$ that there is an $h$-lexicographic $\phi$-digraph $D$ with $|V(D)|=n^c$ and $\alpha(D)<n$. Let $G$ be the $r$-graph with $V(G)=V(D)$ and
$$E(G)=\bigcup_{(x_1,\ldots,x_{\phi})\in A(D)}\left\{\{x_i:i\in I\}: I\in\binom{[\phi]}{r},\ \{v_i:i\in I\}\in E(F)\right\}.$$

Clearly, $|V(G)|=n^c$. We further claim that

\sta{\label{st:generalERinducedF} For each $a=(x_1,\ldots,x_{\phi})\in A(D)$, $v_i\mapsto x_i$ is an isomorphism from $F$ to $G[\supp(a)]$.}

In order to prove this, by the construction of $G$, it suffices to show that for every $I\in\binom{[\phi]}{r}$, if $\{x_i:i\in I\}\in E(G)$, then $\{v_i:i\in I\}\in E(F)$. Let $I\in\binom{[\phi]}{r}$ with $\{x_i:i\in I\}\in E(G)$. Then, there exist $a'=(x'_1,\ldots,x'_{\phi})\in A(D)$ and $I'\in\binom{[\phi]}{r}$ such that
$$\{x_i:i\in I\}=\{x'_i:i\in I'\}\quad\text{and}\quad\{v_i:i\in I'\}\in E(F).$$
Since $|\supp(a)\cap\supp(a')|\geq r>2$, it follows from \Cref{lem:samepositions} that $I=I'$, and therefore 
$\{v_i:i\in I\}=\{v_i:i\in I'\}\in E(F)$. This proves \eqref{st:generalERinducedF}.
\medskip

By \eqref{st:generalERinducedF}, for each $S\subseteq V(G)=V(D)$ that contains the support of some arc of $D$, the induced subgraph $G[S]$ of $G$ contains an induced copy of $F$. Therefore,
$$\alpha^{\rm ind}_F(G)\leq \alpha(D)<n.$$

It remains to show that $G$ is $(F,h)$-lexicographic. Let $H$ be a subgraph of $G$ with at most $h$ hyperedges. For each $e\in E(H)$, by the construction of $G$, we may choose an arc $a_e=(x_{e,1},\ldots,x_{e,\phi})\in A(D)$ and $I_e\in\binom{[\phi]}{r}$ such that
$$e=\{x_{e,i}:i\in I_e\}\quad\text{and}\quad\{v_i:i\in I_e\}\in E(F).$$

Let $D'$ be the subdigraph of $D$ with
$$V(D')=V(H)\cup\left(\bigcup_{e\in E(H)}\supp(a_e)\right)$$
and
$$A(D')=\{a_e:e\in E(H)\}.$$
(Note that we need $D'$ to contain all vertices of $H$, including the isolated ones.) Since $D$ is $h$-lexicographic and $|A(D')|\leq |E(H)|\leq h$, it follows that there exist $t\in\poi$ and an injective map $x\mapsto y_x$ from $V(D')$ to $[\phi]^t$ such that
$$(y_{x_{e,1}},\ldots,y_{x_{e,\phi}})\in A\! \left(\ar_{\phi}^{\odot t}\right)$$
for every $e\in E(H)$.

For each $x\in V(D')$, define $z_x\in V(F)^t$ by 
$$z_x(j)=v_{y_x(j)}$$ for every $j\in[t]$. Since $v_1,\ldots,v_{\phi}$ are pairwise distinct vertices of $F$, it follows that the map $x\mapsto z_x$ is injective.

Now, let $e\in E(H)$, and let $j_e\in[t]$ be minimum such that $y_{x_{e,1}}(j_e),\ldots,y_{x_{e,\phi}}(j_e)$ are not all equal. Then, since $(y_{x_{e,1}},\ldots,y_{x_{e,\phi}})$ is an arc of $\ar_{\phi}^{\odot t}$, it follows from the definition of lexicographic powers that 
\begin{itemize}[itemsep=1.5mm,topsep=3pt]
    \item $(y_{x_{e,1}}(j_e),\ldots,y_{x_{e,\phi}}(j_e))=(1,\ldots,\phi)$; and
\item $y_{x_{e,1}}(j)=\cdots=y_{x_{e,\phi}}(j)$ for all $j\in[j_e-1]$.
\end{itemize}
Consequently, 
\begin{itemize}[itemsep=1.5mm,topsep=3pt]
    \item $\{z_x(j_e):x\in e\}=\{v_i:i\in I_e\}\in E(F)$; and
\item $z_x(j)=z_{x'}(j)$ for all $x,x'\in e$ and $j\in[j_e-1]$.
\end{itemize}
But now by the definition of $F^{\odot t}$, we have 
$\{z_x:x\in e\}\in E(F^{\odot t})$. Hence, the map $x\mapsto z_x$, restricted to $V(H)$, is an isomorphism from $H$ to a subgraph of $F^{\odot t}$. This completes the proof of \Cref{thm:generalER}.
\end{proof}

From \Cref{thm:generalER}, we obtain the following explicit superpolynomial lower bounds (which we have made no effort to optimize) not only for one $r$-graph $H$, but also for any finite set $\mca{H}\neq\varnothing$ of $r$-graphs. For $r,n\in \poi$ with $r\geq 2$ and a set $\mca{H}\neq \varnothing$ of $r$-graphs, let $\ram(\mca{H},n)$ be the smallest $N\in \poi$ such that every $N$-vertex $r$-graph $G$ with $\alpha(G)<n$ contains a copy of some $H\in\mca{H}$. For an $r$-graph $F$, let $\er_{F,\mca{H}}(n)$ be the minimum $N\in\poi$ such that every $N$-vertex $r$-graph $G$ with $\alpha_F(G)<n$ contains a copy of some $H\in\mca{H}$.

The following proves (the ``only if'' implication of) \Cref{conj:mainramsey,conj:ER}:

\begin{corollary}\label{cor:quantlower}
Let $r\geq 3$ be an integer, let $\mca{H}\neq\varnothing$ be a finite set of $r$-graphs, and let $h=\max_{H\in\mca{H}}|E(H)|$. Let $F$ be an $r$-graph with $|V(F)|=\phi$ and $E(F)\neq\varnothing$. If no member of $\mca{H}$ is $F$-lexicographic (and thus $h\geq 2$), then
$$\er_{F,\mca{H}}(n)>2^{2^{-37(h\phi)^2-1}(\log n)^{1+\frac{1}{h}}}$$
for every integer $n\geq 2^{2^{37(h\phi)^2+2h}}$. Consequently, if no member of $\mca{H}$ is lexicographic, then
$$\ram(\mca{H},n)>2^{2^{-37(hr)^2-1}(\log n)^{1+\frac{1}{h}}}$$
for every integer $n\geq 2^{2^{37(hr)^2+2h}}$.
\end{corollary}

\begin{proof}
Let $L=\log n$, let $a=2^{37(h\phi)^2}$, let $b=(L/a)^{1/h}$, and let $c=\lfloor b\rfloor-1$. Then $b\geq 4$ and $L=ab^h\geq a(c+1)^h$. By \Cref{thm:generalER}, there is an $(F,h)$-lexicographic $r$-graph $G$ on $n^c$ vertices with $\alpha_F(G)\leq \alpha^{\rm ind}_F(G)<n$. Since no member of $\mca{H}$ is $F$-lexicographic and each has at most $h$ hyperedges, $G$ contains no copy of any $H\in\mca{H}$. Also, $c>b-2\geq b/2$. Therefore,
$$\log\er_{F,\mca{H}}(n)>\log n^c=cL>\mfrac{bL}{2}=\mfrac{L^{1+(1/h)}}{2a^{1/h}}\geq \mfrac{L^{1+(1/h)}}{2a},$$
as desired.
\end{proof}

Note that the condition of $\mca{H}$ being finite is necessary here. For instance, if $r\geq 3$ and $\mca{H}$ is the set of \textit{all} non-lexicographic $r$-graphs, then $\ram(\mca{H},n)\leq n^2$ (because every lexicographic $r$-graph $G$ satisfies $\alpha(G)\geq |V(G)|^{1/2}$; we omit the details).

\subsection{Multicolor Erd\H{o}s-Hajnal}\label{sec:multicolorEH}
Let $C\geq 2$ be an integer. A \textit{$C$-edge-colored complete graph} $G$ is a pair $(V(G),\varphi_G)$ where $V(G)$ is a finite vertex set and $\varphi_G:\binom{V(G)}{2}\to[C]$ is a function that assigns a \textit{color} in $[C]$ to each $2$-subset of $V(G)$. Let $G$ be a $C$-edge-colored complete graph. For $X\subseteq V(G)$, we denote by $G[X]$ the $C$-edge-colored complete graph 
$$\left(X,\varphi_G\bigm|_{\binom{X}{2}}\right).$$
For $i\in [C]$, we say that $X$ \textit{misses the color $i$} if 
$i\notin \varphi_G(\binom{X}{2})$, and we say that \textit{$X$ misses a color} if $X$ misses some color $i\in [C]$ in $G$.
A \textit{copy} of a $C$-edge-colored complete graph $H$ in $G$ is a set $X\subseteq V(G)$ for which there exists a bijective function $f:V(H)\to X$ such that $\varphi_G(\{f(u),f(v)\})=\varphi_H(\{u,v\})$ for all distinct $u,v\in V(H)$; we call $f$ an \textit{isomorphism}\footnote{Note that copies preserve the labels of the colors.} from $H$ to $G[X]$. We say that $G$ is \textit{$H$-free} if there is no copy of $H$ in $G$.

For each $C\geq 2$, the largest cardinality of a set of vertices that misses a color in a $C$-edge-colored complete graph $G$ need not be larger than $O(\log |V(G)|)$. The multicolor Erd\H{o}s-Hajnal conjecture \cite{ErdosHajnal1989,FoxGrinshpunPach} asserts that forbidding any fixed edge-colored complete graph $H$ from $G$ improves this bound dramatically to $|V(G)|^{\gamma}$ for some constant $\gamma\in (0,1)$ depending on $H$. For $C\geq 2$, we say that a $C$-edge-colored complete graph $H$ has the \textit{Erd\H{o}s-Hajnal property for $C$ colors} if there exist $c,n_0\in\poi$ such that for every integer $n\geq n_0$, every $H$-free $C$-edge-colored complete graph on $n^c$ vertices contains a set of at least $n$ vertices that misses a color\footnote{Equivalently, $H$ has the Erd\H{o}s-Hajnal property for $C$ colors if there exists $\gamma\in (0,1)$ such that every $H$-free $C$-edge-colored complete graph $G$ on $n\in \poi$ vertices contains a set of at least $n^{\gamma}$ vertices that misses a color in $G$.}.

\begin{conjecture}[Multicolor Erd\H{o}s-Hajnal conjecture \cite{ErdosHajnal1989,FoxGrinshpunPach}]\label{conj:multicolorEH}
For each integer $C\geq 2$, every $C$-edge-colored complete graph $H$ has the Erd\H{o}s-Hajnal property for $C$ colors.
\end{conjecture}

\begin{figure}[!t]
    \centering
    \includegraphics[width=0.5\linewidth]{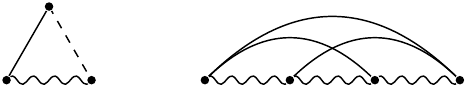}
    \caption{A rainbow triangle and a two-coloring of $K_4$ in which each color induces a four-vertex path.}
    \label{fig:EHfalse}
\end{figure}

The case $C=2$, known commonly as the ``Erd\H{o}s-Hajnal conjecture,'' remains wide open. Here, we disprove \Cref{conj:multicolorEH} for every $C\geq 3$. Specifically, the conjecture turns out to be false already when
\begin{itemize}[itemsep=1.5mm,topsep=3pt]
    \item $C\geq 4$ and $H$ is a \textit{rainbow triangle}; that is, a three-vertex $C$-edge-colored complete graph $H$ with $\varphi_H$ assigning pairwise distinct colors to the three $2$-subsets of $V(H)$;
    \item $C\geq 3$ and $H$ is a four-vertex $C$-edge-colored complete graph where the image of $\varphi_H$ contains only two colors, each inducing a four-vertex path.
\end{itemize}
See \Cref{fig:EHfalse}.

 These special cases of \Cref{conj:multicolorEH} have been singled out: Conlon, Fox, and R\"{o}dl \cite[Problem~4]{ConlonFoxRodl} proposed that rainbow triangles have the Erd\H{o}s-Hajnal property for four colors\footnote{This is best possible: Fox, Grinshpun, and Pach \cite{FoxGrinshpunPach} proved that rainbow triangles do have the Erd\H{o}s-Hajnal property for three colors.}. The same question was reiterated by Axenovich and Weber \cite[Question~2]{AxenovichWeber}, who also asked \cite[Question~1]{AxenovichWeber} whether the double-path coloring of the four-vertex complete graph described in the second bullet above has the Erd\H{o}s-Hajnal property for three colors. 

We therefore answer all these questions in the negative. Indeed, we prove a stronger result. For an integer $C\geq 2$ and a $C$-edge-colored complete graph $H$, a set $U\subseteq V(H)$ is \textit{homogeneous in $H$} if, for every $v\in V(H)\setminus U$, we have  $\varphi_H(\{u,v\})=\varphi_H(\{u',v\})$ for all $u,u'\in U$; that is, all edges from $v$ to $U$ have the same color (and that color can vary as $v$ changes). We say that $U$ is \textit{proper} if in addition $2\leq |U|<|V(H)|$.

\begin{theorem}\label{thm:multicolorEHfalse}
For all $c,C,k\in \poi$ with $C\geq 2$ and $k\geq 3$, and every integer 
$$n\geq 2^{2^{148C^2k^4}(c+1)^{k^2}},$$
there exists a $(C+1)$-edge-colored complete graph $G$ on $n^c$ vertices such that no $n$-subset of $V(G)$ misses a color, and for every $X\subseteq V(G)$ with $3\leq |X|\leq k$ that misses the color $C+1$, there is a proper homogeneous set in $G[X]$.
\end{theorem}

\begin{proof}
By \Cref{thm:main} applied with $h=k^2$ and $r=2C$, there is a $k^2$-lexicographic $2C$-digraph $D$ with $|V(D)|=n^c$ and $\alpha(D)<n$.

For each $2$-subset $\{x,y\}$ of $V(D)$, define $\phi_{\{x,y\}}\in[C+1]$
by
$$\phi_{\{x,y\}}=
\begin{cases}
i&\text{if }i\in[C]\text{ and }\{x,y\}=\{x_{2i-1},x_{2i}\}\text{ for some arc }(x_1,\ldots,x_{2C})\in A(D);\\
C+1&\text{otherwise}.
\end{cases}$$
See \Cref{fig:matchingcolor}. We first claim that

\sta{\label{st:multicolorpositions} The map $\{x,y\}\mapsto \phi_{\{x,y\}}$ from $\binom{V(D)}{2}$ to $[C+1]$ is well defined. Furthermore, for every arc $(x_1,\ldots,x_{2C})\in A(D)$ and all distinct $p,q\in[2C]$, we have
$$\phi_{\{x_p,x_q\}}=
\begin{cases}
i&\text{if }\{p,q\}=\{2i-1,2i\}\text{ for some }i\in[C];\\
C+1&\text{otherwise}.
\end{cases}$$}
\begin{figure}[!t]
    \centering
\includegraphics[width=0.5\linewidth]{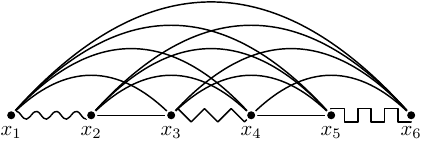}
    \caption{The coloring $\varphi$ in the proof of \Cref{thm:multicolorEHfalse} (with $C=3$).}
    \label{fig:matchingcolor}
\end{figure}
To see this, let $i,i'\in[C]$ and let $(x_1,\ldots,x_{2C})$ and $(x'_1,\ldots,x'_{2C})$ be arcs of $D$ such that $\{x_{2i-1},x_{2i}\}=\{x'_{2i'-1},x'_{2i'}\}$. By \Cref{lem:samepositions}, we have $i=i'$. Thus, $\{x,y\}\mapsto \phi_{\{x,y\}}$ is well defined. Let $(x_1,\ldots,x_{2C})\in A(D)$ and let $p,q\in[2C]$ be distinct. Assume that $\{p,q\}=\{2i-1,2i\}$ for some $i\in[C]$. Then $\phi_{\{x_p,x_q\}}=i$ by definition. Conversely, suppose that $\phi_{\{x_p,x_q\}}=i$ for some $i\in[C]$. Then there exists an arc $(x'_1,\ldots,x'_{2C})\in A(D)$ for which
we have $\{x_p,x_q\}=\{x'_{2i-1},x'_{2i}\}$. Therefore, by \Cref{lem:samepositions}, $\{p,q\}=\{2i-1,2i\}$. This proves \eqref{st:multicolorpositions}.
\medskip

Let $G$ be the $(C+1)$-edge-colored complete graph with $V(G)=V(D)$ and
$$\varphi_G: \{x,y\}\mapsto \phi_{\{x,y\}}.$$
Since $C\geq 2$, it follows from \eqref{st:multicolorpositions} that for every $a\in A(D)$, $\supp(a)$ misses no colors in $G$. Since $\alpha(D)<n$, every $n$-subset of $V(G)$ contains the support of an arc of $D$, and so misses no colors in $G$.

Now, let $X\subseteq V(G)$ with $3\leq |X|\leq k$ such that $X$ misses the color $C+1$ in $G$. Our goal is to show that there is a proper homogeneous set in $G[X]$. For each $e\in\binom{X}{2}$, choose an arc $a_e=(x_{e,1},\ldots,x_{e,2C})$ of $D$ such that $e=\{x_{e,2\phi_e-1},x_{e,2\phi_e}\}$. Let $D'$ be the subdigraph of $D$ with
$$V(D')=X\cup\left(\bigcup_{e\in\binom{X}{2}}\supp(a_e)\right)
\quad\text{and}\quad
A(D')=\left\{a_e:e\in\binom{X}{2}\right\}.$$
Since $D$ is $k^2$-lexicographic and $|A(D')|\leq \binom{|X|}{2}\leq k^2$, there exist $t\in\poi$ and an injective map $x\mapsto y_x$ from $V(D')$ to $[2C]^t$ such that
$$(y_{x_{e,1}},\ldots,y_{x_{e,2C}})\in A(\ar_{2C}^{\odot t})$$
for every $e\in\binom{X}{2}$.

Let $j\in[t]$ be minimum for which $|\{y_x(j):x\in X\}|>1$. For each $\ell\in[2C]$, let 
$$X_\ell=\{x\in X:y_x(j)=\ell\}.$$
It follows that $X_1,\ldots, X_{2C}$ are pairwise disjoint. Moreover,  by the choice of $j$, at least two of $X_1,\ldots, X_{2C}$ are nonempty. We further claim that

\sta{\label{st:multicolorparts} Let $\ell,\ell'\in[2C]$ be distinct, let $x\in X_\ell$ and $x'\in X_{\ell'}$, and let $e=\{x,x'\}$. Then $\{\ell,\ell'\}=\{2\phi_e-1,2\phi_e\}$.}

Let $\ell,\ell'\in[2C]$ be distinct with $X_\ell,X_{\ell'}\neq\varnothing$, choose $x\in X_\ell$ and $x'\in X_{\ell'}$, and let $e=\{x,x'\}$. Let $j_e\in[t]$ be minimum for which $y_{x_{e,1}}(j_e),\ldots,y_{x_{e,2C}}(j_e)$ are not all equal. Since $(y_{x_{e,1}},\ldots,y_{x_{e,2C}})\in A(\ar_{2C}^{\odot t})$, we have
$y_{x_{e,p}}(j_e)=p$ for every $p\in [2C]$.
In particular, since $e=\{x_{e,2\phi_e-1},x_{e,2\phi_e}\}$, we have $y_x(j_e)\neq y_{x'}(j_e)$, and so $j\leq j_e$. On the other hand, we have $y_x(j)\neq y_{x'}(j)$, which in turn implies that $j_e\leq j$. We deduce that $j_e=j$, and
$\{\ell,\ell'\}=\{y_x(j),y_{x'}(j)\}=\{2\phi_e-1,2\phi_e\}$. This proves \eqref{st:multicolorparts}.
\medskip

Fix $\ell\in[2C]$ with $X_\ell\neq\varnothing$, and let $i\in[C]$ such that $\ell\in\{2i-1,2i\}$. By \eqref{st:multicolorparts}, we have $X_{\ell'}=\varnothing$ for every $\ell'\in[2C]\setminus\{2i-1,2i\}$. It follows that $X$ is the disjoint union of the two nonempty sets $X_{2i-1}$ and $X_{2i}$, and $\varphi_G(\{x,x'\})=i$ for every $(x,x')\in X_{2i-1}\times X_{2i}$. Since $|X|\geq 3$, at least one of $X_{2i-1}$ and $X_{2i}$ has cardinality at least two, and is therefore a proper homogeneous set in $G[X]$. This completes the proof of \Cref{thm:multicolorEHfalse}.
\end{proof}

Note that the edge-colored complete graphs in \Cref{fig:EHfalse} have no proper homogeneous set. Thus, by \Cref{thm:multicolorEHfalse}, the one on the left does not have the Erd\H{o}s-Hajnal property for four colors, and the one on the right does not have the Erd\H{o}s-Hajnal property for three colors. This yields the promised negative answers to \cite[Problem~4]{ConlonFoxRodl} and \cite[Questions~1 and 2]{AxenovichWeber}. The case of rainbow triangles also disproves a weaker version of the multicolor Erd\H{o}s-Hajnal conjecture due to Axenovich and Weber \cite[Conjecture~2]{AxenovichWeber}, where the single forbidden coloring is replaced by (the stronger assumption of) forbidding all colorings with a prescribed number of occurrences of each color. We omit the details.
\medskip

As a somewhat more serendipitous corollary, for each $C\geq 4$, we obtain the following characterization of all $C$-edge-colored complete graphs $H$ with the Erd\H{o}s-Hajnal property for $C$ colors. The ``only if'' implication is proved using \Cref{thm:multicolorEHfalse}, and the ``if'' implication is proved by a straightforward adaptation of a now standard argument due to Alon, Pach, and Solymosi \cite{APS}.

\begin{corollary}\label{cor:multicolorEHchar}
Let $C\geq 4$ be an integer and let $H$ be a $C$-edge-colored complete graph. Then $H$ has the Erd\H{o}s-Hajnal property for $C$ colors if and only if $H[X]$ has a proper homogeneous set for every $X\subseteq V(H)$ with $|X|\geq 3$.
\end{corollary}

\begin{proof}
The ``if'' implication indeed holds for every $C\geq 2$, and we prove it by induction on $|V(H)|$ for fixed $C$. It suffices to show that there exist $c,n_0\in\poi$ such that, for every integer $n\geq n_0$ and every $H$-free $C$-edge-colored complete graph $G$ with $|V(G)|=n^c$, there is an $n$-subset $S$ of $V(G)$ that misses a color in $G$. The result is immediate if $|V(H)|\leq 2$. Assume that $|V(H)|\geq 3$. It follows that there is a proper homogeneous set $U$ in $H$. Choose $u\in U$, let
$H_1=H[(V(H)\setminus U)\cup\{u\}]$ and let $H_2=H[U]$.
Both $H_1$ and $H_2$ have fewer vertices than $H$. Thus, by the inductive hypothesis, there exist $c_1,c_2,N\in\poi$ such that, for every integer $n\geq N$, every $H_1$-free $C$-edge-colored complete graph on $n^{c_1}$ vertices and every $H_2$-free $C$-edge-colored complete graph on $n^{c_2}$ vertices contain a set of $n$ vertices that misses a color.

Let $\ell=|V(H_1)|$, say, $V(H_1)=\{v_1,\ldots,v_{\ell}\}$ with $v_{\ell}=u$. Let 
$$c=c_1\ell+c_2$$
and let 
$$n_0=\max\left\{\left\lceil\ell^{1/c_1}\right\rceil,N\right\}.$$

Let
$n\geq n_0$ be an integer, and let $G$ be an $H$-free $C$-edge-colored complete graph on $n^c$ vertices. Our goal is to prove that some $n$-subset of $V(G)$ misses some color $i\in [C]$ in $G$. Suppose not. Let $m=n^{c_1}$; then, $m\geq \ell$. By the choice of $c_1$, every $m$-subset of $V(G)$ contains a copy of $H_1$. Let $\mca{X}$ be the set of all tuples $x\in V(G)^{\underline{\ell}}$ for which the map $v_i\mapsto x_i$ is an isomorphism from $H_1$ to $G[\supp(x)]$. Let $\mca{I}$ be the set of all pairs $(M,x)$ where $M$ is an $m$-subset of $V(G)$ and $x\in \mca{X}$ with $\supp(x)\subseteq M$. Then
$$\binom{n^c}{m}\leq |\mca{I}|\leq |\mca{X}|\binom{n^c-\ell}{m-\ell}$$
and thus\footnote{Note that for every $0\leq j\leq \ell-1$, we have $\mfrac{n^c-j}{m-j}\geq \mfrac{n^c}{m}$ because $n^c>n^{c_1}=m$.}
$$|\mca{X}|\geq 
\mfrac{\binom{n^c}{m}}{\binom{n^c-\ell}{m-\ell}}
=\mfrac{\binom{n^c}{\ell}}{\binom{m}{\ell}}=
\prod_{j=0}^{\ell-1}\mfrac{n^c-j}{m-j}
\geq \left(\mfrac{n^c}{m}\right)^\ell
=n^{\ell(c-c_1)}
=n^{c(\ell-1)+(c-\ell c_1)}
=n^{c(\ell-1)}n^{c_2}.$$
On the other hand, for each $x^-=(x_1,\ldots,x_{\ell-1})\in V(G)^{\underline{\ell-1}}$, let
$$W_{x^-}=\{x\in V(G)\setminus\{x_1,\ldots,x_{\ell-1}\}:
(x_1,\ldots,x_{\ell-1},x)\in\mca{X}\}.$$
Since $U$ is homogeneous in $H$, for each $x^-\in V(G)^{\underline{\ell-1}}$ and every copy $Y\subseteq W_{x^-}$ of $H_2$ in $G[W_{x^-}]$, $Y\cup \supp(x^-)$ is a copy of $H$ in $G$. Since $G$ is $H$-free, it follows that for every $x^-\in V(G)^{\underline{\ell-1}}$, $G[W_{x^-}]$ is $H_2$-free; consequently, we have $|W_{x^-}|<n^{c_2}$, since otherwise from the inductive hypothesis applied to any $n^{c_2}$-subset of $W_{x^-}$, we obtain an $n$-subset of $W_{x^-}\subseteq V(G)$ that misses a color in $G$, which is impossible. Recall also that $|V(G)|=n^c$. Hence,
$$|\mca{X}|=\sum_{x^-\in V(G)^{\underline{\ell-1}}}|W_{x^-}|<n^{c(\ell-1)}n^{c_2},$$
a contradiction. This proves the ``if'' implication.
\medskip

To prove the ``only if'' implication, suppose that there exists $X\subseteq V(H)$ with $|X|\geq 3$ such that $H[X]$ has no proper homogeneous set. We claim that

\sta{\label{st:multicolorobstruction} $H[X]$ contains either a rainbow triangle or a two-coloring of the edges of the four-vertex complete graph in which each color induces a four-vertex path.}

Suppose not. Choose a color 
$i\in \varphi_H(\binom{X}{2})$.
Let $J$ be the graph with vertex set $X$ whose edges are the $2$-subsets $e$ of $X$ with $\varphi_H(e)=i$. First, we show that $J$ is connected. Otherwise, let $U\subsetneq X$ be the vertex set of a connected component of $J$ with at least two vertices. Since $U$ is not a homogeneous set in $H[X]$, it follows that there is an edge $\{u,u'\}\subseteq U$ of $J$ and a vertex $v\in X\setminus U$ such that 
$\varphi_H(\{u,v\})\neq \varphi_H(\{u',v\})$.
Moreover, we have $\varphi_H(\{u,v\})\neq i$ and $\varphi_H(\{u',v\})\neq i$ (because $U$ is the vertex set of a component of $J$). But now $H[\{u,u',v\}]$ is a rainbow triangle, a contradiction. Second, we show that $J$ has no induced four-vertex path. Otherwise, let $P$ be an induced four-vertex path in $J$ with vertices $x_1,x_2,x_3,x_4$ and edges $\{x_1,x_2\}, \{x_2,x_3\}$ and $\{x_3,x_4\}$. If $\varphi_H(\{x_1,x_4\})\neq \varphi_H(\{x_2,x_4\})$, then $H[\{x_1,x_2,x_4\}]$ is a rainbow triangle in $H$. Likewise, if $\varphi_H(\{x_1,x_3\})\neq \varphi_H(\{x_1,x_4\})$, then $H[\{x_1,x_3,x_4\}]$ is a rainbow triangle in $H$, which is impossible. But now  
$\varphi_H(\{x_1,x_3\})=\varphi_H(\{x_1,x_4\})=\varphi_H(\{x_2,x_4\})$,
and so $H[\{x_1,x_2,x_3,x_4\}]$ is a two-coloring of the edges of the four-vertex complete graph in which each color induces a four-vertex path, a contradiction. Since $J$ is connected with no induced four-vertex path, it follows (see for instance \cite{cograph}) that $V(J)=X$ is the disjoint union of two nonempty subsets $U_1,U_2$ such that for every $(u_1,u_2)\in U_1\times U_2$, $\{u_1,u_2\}$ is an edge of $J$, and in particular $\varphi_H(\{u_1,u_2\})=i$. But now since $|X|\geq 3$, one of $U_1$ and $U_2$ has cardinality at least two, and is therefore a proper homogeneous set in $H[X]$, a contradiction. This proves \eqref{st:multicolorobstruction}.
\medskip

By \eqref{st:multicolorobstruction}, $H$ contains a copy $Y$ of a $C$-edge-colored complete graph $H'$ with at least three vertices and no proper homogeneous set, such that $Y$ misses at least one color in $H$ (because $C\geq 4$). By relabeling the colors if necessary, we may assume that $Y$ misses the color $C$. Consequently, by \Cref{thm:multicolorEHfalse} (applied with $C-1$ instead of $C$, and with $k=|V(H')|$), for every integer $c\geq 1$ and all sufficiently large $n$, there is an $H'$-free -- and hence $H$-free -- $C$-edge-colored complete graph $G$ on $n^c$ vertices such that no $n$-subset of vertices in $G$ misses any color. Thus, $H$ does not have the Erd\H{o}s-Hajnal property for $C$ colors. This completes the proof of \Cref{cor:multicolorEHchar}.
\end{proof}

\subsection{Directed Erd\H{o}s-Hajnal}\label{subsec:diEH}
Recall that a \textit{digraph} is a simple $2$-digraph; so every pair of distinct vertices in a digraph supports at most one arc. A \textit{cycle} in a digraph $D$ is a cycle $C$ in the underlying undirected graph of $D$, and $A(C)$ denotes the set of arcs of $D$ corresponding to the edges of $C$. We say that $C$ is \textit{directed} if one may enumerate the vertices of $C$ as $v_{1},\ldots,v_{k}$ such that $A(C)=\{(v_{i},v_{i+1}):i\in[k-1]\}\cup\{(v_{k},v_{1})\}$; otherwise, we say that $C$ is \textit{undirected}. A digraph is \textit{acyclic} if it contains no directed cycle, and a set $S$ of vertices of a digraph $D$ is \textit{acyclic} if $D[S]$ is acyclic. We denote by $\beta(D)$ the maximum cardinality of an acyclic set in $D$. A \textit{tournament} is a digraph in which every pair of distinct vertices supports an arc. The \textit{cyclic triangle} is the (unique up to isomorphism) three-vertex non-acyclic tournament.
\medskip

The (two-color) Erd\H{o}s-Hajnal conjecture has an equivalent \cite{APS} formulation in terms of tournaments: For every tournament $H$, there exist $c,n_0\in\poi$ such that for every integer $n\geq n_0$, every tournament $G$ with $n^c$ vertices and no (induced) copy of $H$ satisfies $\beta(G)\geq n$. Note that if $H$ is not a tournament, then the latter is false because random tournaments both exclude $H$ and have no acyclic set larger than logarithmic in the number of vertices with high probability \cite{erdosramsey}. Harutyunyan, McDiarmid, and Puig i Surroca \cite{diEHconj} conjectured, however, that the statement remains true when the host digraph $G$ is not necessarily a tournament.

Let us say that a digraph $H$ has the \textit{directed Erd\H{o}s-Hajnal property} if there exist $c,n_0\in\poi$ such that for every integer $n\geq n_0$, every digraph $D$ with $n^c$ vertices and no induced copy of $H$ satisfies $\beta(D)\geq n$. So, a digraph $H$ has the directed Erd\H{o}s-Hajnal property only if it is a tournament. Harutyunyan, McDiarmid, and Puig i Surroca \cite{diEHconj} conjectured that the converse is also true:

\begin{conjecture}[Harutyunyan, McDiarmid, Puig i Surroca {\cite{diEHconj}}]\label{conj:directedEH}
Every tournament has the directed Erd\H{o}s-Hajnal property.
\end{conjecture}

We disprove \Cref{conj:directedEH}. In particular, the authors in \cite{diEHconj} ask specifically whether the cyclic triangle has the directed Erd\H{o}s-Hajnal property. We answer this in the negative:

\begin{theorem}\label{thm:directedEH}
For all $c\in\poi$ and every integer $n\geq 2^{2^{5328}(c+1)^3}$, there exists a digraph $D$ with $|V(D)|=n^c$, $\beta(D)<n$, and no cyclic triangle.
\end{theorem}

\begin{proof}
Since $5328=37\times 12^2$, by \Cref{thm:main} applied with $h=3$ and $r=4$, there is a $3$-lexicographic $4$-digraph $G$ with $|V(G)|=n^c$ and $\alpha(G)<n$. Let
$$B=\{(1,2),(2,3),(3,4),(4,1)\},$$
and let $D$ be the $2$-digraph with $V(D)=V(G)$ and
$$A(D)=\bigcup_{(x_1,x_2,x_3,x_4)\in A(G)}\big\{(x_i,x_j):(i,j)\in B\big\}.$$
Clearly, $|V(D)|=n^c$. We further claim that

\sta{\label{st:directedcycles} Let $a=(x_1,x_2,x_3,x_4)\in A(G)$. Then the arcs of the induced subdigraph $D[\supp(a)]$ of $D$ are exactly $(x_1,x_2),(x_2,x_3),(x_3,x_4)$ and $(x_4,x_1)$.}

Note that $(x_1,x_2),(x_2,x_3),(x_3,x_4),(x_4,x_1)\in A(D)$ by the construction of $D$. Suppose that for some distinct $i,j\in[4]$, we have $(x_i,x_j)\in A(D)$. Then there exist an arc $a'=(x'_1,x'_2,x'_3,x'_4)\in A(G)$ as well as $(i',j')\in B$ such that $x_i=x'_{i'}$ and $x_j=x'_{j'}$. In particular, $|\supp(a)\cap\supp(a')|\geq 2$, and so by \Cref{lem:samepositions}, we have $i=i'$ and $j=j'$. But then $(i,j)\in B$. This proves \eqref{st:directedcycles}.
\medskip

Since every arc of $D$ is an arc of $D[\supp(a)]$ for some $a\in A(G)$, it follows from \eqref{st:directedcycles} that $D$ is simple, and so $D$ is a digraph. It also follows from \eqref{st:directedcycles} that every acyclic set in $D$ is a stable set in $G$, and thus
$$\beta(D)\leq \alpha(G)<n.$$

It remains to show that $D$ contains no cyclic triangle. Suppose for a contradiction that there are pairwise distinct vertices $u,v,w\in V(D)$ such that $(u,v),(v,w),(w,u)\in A(D)$. It follows that there exist $(x_1,x_2,x_3,x_4),(x'_1,x'_2,x'_3,x'_4),(x''_1,x''_2,x''_3,x''_4)\in A(G)$ as well as $(i,j),(i',j'),(i'',j'')\in B$ such that
$$u=x_i=x''_{j''};\qquad v=x_j=x'_{i'};\qquad w=x'_{j'}=x''_{i''}.$$
Let $G'$ be the subdigraph of $G$ with
$$V(G')=\{x_1,x_2,x_3,x_4,x'_1,x'_2,x'_3,x'_4,x''_1,x''_2,x''_3,x''_4\}$$
and
$$A(G')=\{(x_1,x_2,x_3,x_4),(x'_1,x'_2,x'_3,x'_4),(x''_1,x''_2,x''_3,x''_4)\}.$$
Since $G$ is $3$-lexicographic and $|A(G')|\leq 3$, there exist $t\in\poi$ and an injective map $x\mapsto y_x$ from $V(G')$ to $[4]^t$ such that
$$(y_{x_1},y_{x_2},y_{x_3},y_{x_4}),(y_{x'_1},y_{x'_2},y_{x'_3},y_{x'_4}),(y_{x''_1},y_{x''_2},y_{x''_3},y_{x''_4})\in A(\ar_4^{\odot t}).$$

Let $k\in[t]$ be minimum such that $y_u(k)\neq y_v(k)$, let $k'\in[t]$ be minimum such that $y_v(k')\neq y_w(k')$, and let $k''\in[t]$ be minimum such that $y_w(k'')\neq y_u(k'')$. From the definition of lexicographic powers, it follows that

\sta{\label{st:firstsplit} We have
$$(y_u(k),y_v(k))=(i,j);\quad (y_v(k'),y_w(k'))=(i',j');\quad (y_w(k''),y_u(k''))=(i'',j'').$$}

Now, let $l\in[t]$ be minimum such that $y_u(l),y_v(l)$ and $y_w(l)$ are not all equal. If $y_u(l),y_v(l)$ and $y_w(l)$ are pairwise distinct, then by \eqref{st:firstsplit}, we have
$$(y_u(l),y_v(l)),\ (y_v(l),y_w(l)),\ (y_w(l),y_u(l))\in B,$$
which is impossible. Otherwise, exactly two of $y_u(l),y_v(l)$ and $y_w(l)$ are equal, and so $l$ is equal to exactly two of $k,k',k''$; without loss of generality, we may assume that $l<k$ and $l=k'=k''$. But then by \eqref{st:firstsplit},
$$(y_v(l),y_w(l)),\ (y_w(l),y_u(l))\in B,$$
which is again impossible because $y_u(l)=y_v(l)$ (as $l<k$) and no two pairs in $B$ have the same support. This completes the proof of \Cref{thm:directedEH}.
\end{proof}

Recall that a tournament $H$ is \textit{transitive} if there is an enumeration $v_1,\ldots,v_k$ of the vertices of $H$ such that $A(H)=\{(v_i,v_j):1\leq i<j\leq k\}$. It is well known that a tournament is transitive if and only if it contains no cyclic triangle, and that every transitive tournament has the directed Erd\H{o}s-Hajnal property\footnote{The latter follows from the bound $\ram(m,n)\leq \binom{m+n-2}{m-1}\leq n^{m-1}$ for off-diagonal Ramsey numbers of graphs; we omit the details.}. It therefore follows from \Cref{thm:directedEH} that

\begin{corollary}\label{cor:directedEHcharacterization}
A digraph $H$ has the directed Erd\H{o}s-Hajnal property if and only if it is a transitive tournament.
\end{corollary}

Another conjecture about digraphs with no cyclic triangle, due to Harutyunyan, Le, Newman, and Thomass\'e \cite[Conjecture~1.6]{HarutyunyanLeNewmanThomasse}, asserts that there exists $c\in\poi$ such that every such digraph $D$ has \textit{dichromatic number} at most $\alpha(D)^c$, meaning that the vertex set of $D$ can be partitioned into at most $\alpha(D)^c$ acyclic sets. It is easily seen that this conjecture would imply that the cyclic triangle has the directed Erd\H{o}s-Hajnal property, and so \Cref{thm:directedEH} refutes the Harutyunyan-Le-Newman-Thomass\'e conjecture as well; we omit the details.

 \section{Ingredients: Shannon capacity and stable tuple counting}\label{sec:ingredients}

We now start working our way toward the proof of \Cref{thm:main}. First, let us give a definition that is central to almost the entire remainder of this paper. For an integer $r\geq 2$ and an $r$-digraph $G$ with at least one vertex, the \textit{Shannon capacity} of $G$ is defined as
$$\Theta(G)=\sup_{n\in \poi}\ \alpha\!\left(G^{\mkern2mu\boxtimes n}\right)^{\! 1/n}.$$
We also define the \textit{Shannon ratio} of $G$ as
$$\overline{\Theta}(G)=\mfrac{\Theta(G)}{|V(G)|}.$$
Note that $\alpha(G)\leq \Theta(G)\leq |V(G)|$, and so $0<\overline{\Theta}(G)\leq 1$. Also, $\alpha(G^{\boxtimes n})\leq \overline{\Theta}(G)^{n}|V(G)|^{n}$ for all $n\in \poi$; thus, a Shannon ratio below $1$ yields exponential savings in the density of stable sets in strong powers. As we will see, our proof of \Cref{thm:main} leans rather heavily on this fact.
\medskip

 The proof of \Cref{thm:main} comprises three main steps. The first is to prove the existence of $h$-lexicographic $r$-digraphs with Shannon ratio below $1$ for all $h\geq 2$ and $r\geq 3$:

\begin{restatable}{theorem}{smallshannon}\label{thm:smallshannon}
Let $r,h\in\poi$ with $r\geq 3$ and $h\geq 2$. Then there exists an $h$-lexicographic $r$-digraph $G_0$ with $|V(G_0)|\leq 2^{12hr^2}$ and $\overline{\Theta}(G_0)\leq 1/4$.
\end{restatable}

Most of the technical work in the proof of \Cref{thm:main} goes into the second step, which is to prove \Cref{thm:indcounting} below. This result also makes the role of the assumption $\overline{\Theta}(G_{0})<1$ explicit. Specifically, it turns the gap $1-\overline{\Theta}(G_0)>0$ into a polynomial saving of $n^{\eps}$ per entry in the number of $n$-tuples of vertices with stable support in tensor powers of suitable lexicographic powers of $G_{0}$. For an $r$-digraph $G$ and $n\in \poi$, an ordered $n$-tuple of not necessarily distinct vertices in $G$ is \textit{stable} if its support is a stable set in $G$. We denote the set of stable $n$-tuples of $G$ by $\mf{T}_{n}(G)$, and define $\mf{t}_{n}(G)=|\mf{T}_{n}(G)|$.

\begin{restatable}{theorem}{indcounting}\label{thm:indcounting}
Let $r\geq 3$ and $\nu\geq 1$ be integers, let $\theta\in (0,1)$, and let 
$$\eps=\left(\mfrac{1-\theta}{16\nu}\right)^{3}.$$
Let $G_0$ be an $r$-digraph on $\nu$ vertices with $\overline{\Theta}(G_0)\leq \theta$. Then, for all $n,s\in \poi$ with $n\geq 2^{s/\eps}$, there exists $t\in \poi$ such that
$$\mf{t}_{n}\!\left(\left(G_0^{\mkern2mu\odot t}\right)^{\! \times s}\right)
<\left(\mfrac{\nu^{st}}{n^{\eps}}\right)^{\! n}.$$
\end{restatable}

The third and last step is where the actual ``amplification'' takes place: starting with fixed $h\in \poi$ and an $r$-digraph $G_{0}$ with Shannon ratio below $1$, we obtain arbitrarily large Ramsey constructions that agree with some lexicographic power of $G_{0}$ on every subdigraph with $h$ or fewer arcs:

\begin{restatable}{theorem}{amplification}\label{thm:amplification}
Let $c,h\in \poi$ with $h\geq 2$, let $\eps\in (0,1)$, and let
$$s=\binom{\lceil h(c+1)/\eps\rceil-1}{h-1}.$$
Let $r\geq 3$ be an integer and let $G_0$ be an $h$-lexicographic $r$-digraph on $\nu$ vertices. Assume that for some $n,t\in \poi$ with $n\geq 2$, we have
$\mf{t}_n((G_0^{\mkern2mu\odot t})^{\times s})<\left(\nu^{st}n^{-\eps}\right)^{n}$.
Then there exist $\tau\in \poi$ and an $h$-lexicographic $r$-digraph $G$ such that $|V(G)|=n^c$, $\alpha(G)<n$, and every subdigraph of $G$ with at most $h$ arcs is isomorphic to a subdigraph of $G_0^{\mkern2mu\odot\tau}$.
\end{restatable}

To derive \Cref{thm:main} from the above three results, the last remaining piece is \Cref{lem:lexlocal} below, showing that lexicographic powers preserve being $h$-lexicographic. We use an alternate recursive way to recognize lexicographic $r$-digraphs. The proof is straightforward and we omit it.

\begin{observation}\label{obs:recursivelexicographic}
Let $r\geq 2$ be an integer, let $H$ be an $r$-digraph, and let $(V_{1},\ldots,V_{r})$ be an ordered $r$-tuple of pairwise disjoint and possibly empty sets with union $V(H)$, such that $H[V_{i}]$ is lexicographic for every $i\in [r]$, and for each $a=(x_1,\ldots,x_r)\in A(H)$, either $\supp(a)\subseteq V_i$ for some $i\in [r]$, or $x_i\in V_i$ for every $i\in[r]$. Then $H$ is lexicographic.
\end{observation}

We deduce that:

\begin{lemma}\label{lem:lexlocal}
Let $h,r\in \poi$ with $r\geq 2$, and let $G$ be an $h$-lexicographic $r$-digraph. Then $G^{\mkern2mu\odot n}$ is $h$-lexicographic for all $n\in \poi$.
\end{lemma}

\begin{proof}
We prove by induction on $m+n$ that, for all integers $m\geq 0$ and $n\geq 1$, every subdigraph $H=(V,A)$ of $G^{\odot n}$ with $|V|=m$ and $|A|\leq h$ is lexicographic. The result is immediate if $m\leq 1$, and for $n=1$, the result follows from the assumption that $G$ is $h$-lexicographic. So assume that $m,n\geq 2$. Let
$U=\{x(1):x\in V\}$.
If $|U|=1$, then the map $x\mapsto (x(2),\ldots,x(n))$ is an isomorphism from $H$ to a subdigraph of $G^{\odot (n-1)}$ with at most $h$ arcs, and so the inductive hypothesis implies that $H$ is lexicographic. Assume that $|U|\geq 2$. Let 
$A_{1}=\{(x_1,\ldots,x_r)\in A: |\{x_1(1),\ldots,x_r(1)\}|>1\}$. For every $(x_1,\ldots,x_r)\in A_{1}$, it follows from the definition of $G^{\odot n}$ that $(x_1(1),\ldots,x_r(1))\in A(G)$ (and so $|\{x_1(1),\ldots,x_r(1)\}|=r$). Let $G'$ be the subdigraph of $G$ with $V(G')=U$ and
$$A(G')=\{(x_1(1),\ldots,x_r(1)):(x_1,\ldots,x_r)\in A_{1}\}.$$
It follows that $G'$ is lexicographic because $|A(G')|\leq |A_{1}|\leq |A|\leq h$, and so we may choose $p\in \poi$ minimum for which there is an injective map $\phi:U\to [r]^{p}$ such that for every $(u_1,\ldots,u_r)\in A(G')$, we have
$$(\phi(u_1),\ldots,\phi(u_r))\in A(\ar_r^{\odot p}).$$

For each $u\in U$, write $\phi(u)=y_{u}$. We claim that $|\{y_{u}(1):u\in U\}|\geq 2$. Suppose not. Then, since $|U|\geq 2$ and $\phi$ is injective, it follows that $p\geq 2$. But now the map $\phi':u\mapsto (y_{u}(2),\ldots,y_{u}(p))$ contradicts the minimality of $p$. This proves the claim.

Now, for each $i\in [r]$, let
$V_{i}=\{x\in V:y_{x(1)}(1)=i\}$. It follows from the above claim that $(V_{1},\ldots,V_{r})$ is a partition of $V$ into $r$ proper (and possibly empty) subsets. In particular, for every $i\in [r]$, we have $|V_{i}|<m$, and so by the inductive hypothesis, $H[V_{i}]$ is lexicographic. Moreover, let $a=(x_1,\ldots,x_r)\in A$. If $|\{x_1(1),\ldots,x_r(1)\}|=1$, then $\supp(a)\subseteq V_{i}$ for some $i\in [r]$. Otherwise, $(x_1(1),\ldots,x_r(1))\in A(G')$. By the choice of $\phi$, we have $(y_{x_1(1)},\ldots,y_{x_r(1)})\in A(\ar_r^{\odot p})$. Specifically, either $y_{x_1(1)}(1)=\ldots=y_{x_r(1)}(1)$ or $(y_{x_1(1)}(1),\ldots,y_{x_r(1)}(1))=(1,\ldots,r)$. In other words, either $\supp(a)\subseteq V_{i}$ for some $i\in [r]$, or $x_i\in V_i$ for every $i\in [r]$. Hence, by \Cref{obs:recursivelexicographic}, $H$ is lexicographic. This completes the proof of \Cref{lem:lexlocal}.
\end{proof}

Let us now put Theorems~\ref{thm:amplification}, \ref{thm:smallshannon} and \ref{thm:indcounting} together and prove \Cref{thm:main}, which we restate:

\main*

\begin{proof}[Proof (assuming Theorems~\ref{thm:amplification}, \ref{thm:smallshannon} and \ref{thm:indcounting})]
By \Cref{thm:smallshannon}, there is an $h$-lexicographic $r$-digraph $G_{0}$ with $|V(G_{0})|\leq 2^{12hr^{2}}$ and $\overline{\Theta}(G_{0})\leq 1/4$. Let $\nu=|V(G_{0})|$ and let
$$\eps=\left(\mfrac{1-(1/4)}{16\nu}\right)^{3}=\left(\mfrac{3}{64\nu}\right)^{3}>\left(\mfrac{1}{32\nu}\right)^{3}.$$
Since $h\geq 2$ and $r\geq 3$, it follows that
$(hr)^{2}\geq 9h^{2}\geq h^{2}+16h>h\log h+15h$. Combined with $\nu\leq 2^{12hr^{2}}$, this yields
$$\log((h/\eps)^{h})<h\log\big(h(32\nu)^{3}\big)=h\log h+15h+3h\log\nu<(hr)^{2}+3h\log\nu\leq 37(hr)^{2}.$$

Now, let $n\geq 2^{2^{37(hr)^{2}}(c+1)^{h}}$ be an integer, and let
$$s=\binom{\lceil h(c+1)/\eps\rceil-1}{h-1}.$$
Then $s\leq (\lceil h(c+1)/\eps\rceil-1)^{h-1}<h^{h}(c+1)^{h}/\eps^{h-1}$, and so $n\geq 2^{(h/\eps)^{h}(c+1)^{h}}>2^{s/\eps}$. Thus, by \Cref{thm:indcounting} (with $\theta=1/4$), there exists $t\in \poi$ such that
$$\mf{t}_{n}\!\left(\left(G_{0}^{\mkern2mu\odot t}\right)^{\! \times s}\right)<\left(\mfrac{\nu^{st}}{n^{\eps}}\right)^{\! n}.$$
Consequently, by \Cref{thm:amplification}, there exist $\tau\in \poi$ and an $r$-digraph $G$ with $|V(G)|=n^{c}$ and $\alpha(G)<n$ such that every subdigraph of $G$ with at most $h$ arcs is isomorphic to a subdigraph of $G_{0}^{\mkern2mu\odot \tau}$. Since $G_{0}$ is $h$-lexicographic, it follows from \Cref{lem:lexlocal} that $G_{0}^{\mkern2mu\odot \tau}$ is $h$-lexicographic as well. Hence, every subdigraph of $G$ with at most $h$ arcs is lexicographic; that is, $G$ is $h$-lexicographic. This completes the proof of \Cref{thm:main}.
\end{proof}

It remains to prove Theorems~\ref{thm:smallshannon}, \ref{thm:indcounting} and \ref{thm:amplification}, which we will do in the reverse order in the next three sections.

We conclude this section with a brief digression about the Shannon ratio of (undirected) hypergraphs. Both the Shannon capacity and the Shannon ratio are defined analogously for $r$-graphs (using strong powers for $r$-graphs, which we have not defined in this paper).  Shannon capacity is an extensively studied parameter, especially for graphs (see \cite{Alon2002} for a survey). We have not found a standard name for what we call Shannon ratio here\footnote{One would very much like to call $\overline{\Theta}(G)$ the ``normalized Shannon capacity'' of $G$. Unfortunately, that name has already been commandeered for the different quantity $\log\Theta(G)/\log|V(G)|$; see \cite{KeevashLong2016}.}. However, a number of major results can be stated as assertions that the Shannon ratio is strictly smaller than $1$ for certain complete uniform hypergraphs. For instance, the exponential saving in the breakthrough ``cap-set theorem'' of Ellenberg and Gijswijt \cite{capset} is precisely the statement that
$\overline{\Theta}\left(K_{3}^{\smallparen{3}}\right)<1$.
Similarly, the Erd\H{o}s-Szemer\'{e}di sunflower conjecture, of which a proof was recently announced by Buci\'{c}, He, and Lee \cite{BucicHeLee2026}, is (qualitatively) equivalent to the statement that for every fixed integer $r\geq 3$ and all sufficiently large $\nu\in \poi$, we have
$\overline{\Theta}\left(K_{\nu}^{\smallparen{r}}\right)<1$.
(See \cite{AlonShpilkaUmans2013} and \cite[Proposition~8]{BucicHeLee2026}.) We wonder whether the assumption that $\nu$ is sufficiently larger than $r$ is necessary:

\begin{question}\label{qu:singleedgecapacity}
Is it true that $\overline{\Theta}(K_{r}^{\smallparen{r}})<1$ for every integer $r\geq 4$?
\end{question}

This would give a particularly nice (and natural) extension of the cap-set theorem. Somewhat surprisingly, we have not found this precise question stated in the literature. One would not expect \Cref{qu:singleedgecapacity} to be easy: an affirmative answer would imply the Erd\H{o}s-Szemer\'{e}di sunflower conjecture. (In fact, for each fixed $r\geq 3$, even one ``alphabet size'' $\nu\geq r$ with $\overline{\Theta}(K_{\nu}^{\smallparen{r}})<1$ suffices to imply the ``$r$-petal case'' of the sunflower conjecture; once again, see \cite[Proposition~8]{BucicHeLee2026}.)

\section{The amplification step}\label{sec:amplification}

In this section, we prove \Cref{thm:amplification}. The key tool is a new (fourth) notion of powers for $r$-digraphs: an extension of tensor powers in which an $r$-digraph is raised to the power of an arbitrary hypergraph (we only use this when the latter is also uniform, but the definition works in general). For an integer $r\geq 2$, an $r$-digraph $G=(V,A)$ and a hypergraph $\Gamma=(W,F)$,  let $G^{\mkern2mu\Gamma}$ be the $r$-digraph with vertex set $V^{W}$ and arc set defined as follows: For $(x_1,\ldots, x_r)\in (V^{W})^{\underline{r}}$, we have $(x_1,\ldots, x_r)\in A(G^{\mkern2mu\Gamma})$ if and only if there exists $f\in F$ such that 
$$(x_1(w),\ldots,x_r(w))\in A$$
for all $w\in f$. In particular, if $\Gamma=([n],\{[n]\})$ for some $n\in \poi$, then $G^{\mkern2mu\Gamma}=G^{\times n}$.

A useful feature of this notion, proved in \Cref{lem:shearerapp} below, is an upper bound on the number of stable $n$-tuples in $G^{\mkern2mu\Gamma}$ in terms of the same counts for restrictions to the hyperedges of $\Gamma$. The proof uses the ``counting form'' of Shearer's inequality \cite{originalshearer,shearer}. Recall that the \textit{degree} of a vertex $v$ in a hypergraph $\Gamma$ is the number of hyperedges of $\Gamma$ that contain $v$.

\begin{lemma}[See \cite{originalshearer} and {\cite[Corollary~3.2]{shearer}}]\label{lem:shearer}
Let $\Gamma=(W,F)$ be a hypergraph in which every vertex has degree at least $d\in \poi$. Then, for every finite set $S$ and every $\mca{X}\subseteq S^{W}$, we have
$$|\mca{X}|\leq \left(\prod_{f\in F} \big|\{x\big|_{f}:x\in \mca{X}\}\big|\right)^{\! 1/d}.$$
\end{lemma}

From \Cref{lem:shearer}, we deduce the following\footnote{The proof is nearly identical to that of \cite[Lemma~2.2]{3uniform}. We include it here for completeness.}:

\begin{lemma}\label{lem:shearerapp}
Let $h,r\in \poi$ with $r\geq 2$, let $G=(V,A)$ be an $r$-digraph, and let $\Gamma=(W,F)$ be a hypergraph in which every vertex has degree exactly $h$. Then, for every $n\in \poi$,
$$\mf{t}_{n}\! \left(G^{\mkern2mu\Gamma}\right)\leq 
\left(\prod_{f\in F}\mf{t}_{n}\! \left(G^{\times |f|}\right)\right)^{\! 1/h}.$$
\end{lemma}

\begin{proof}
For each $x\in (V^{W})^{n}$, define $\hat{x}\in (V^{n})^{W}$ by
$\hat{x}(w)=(x_{1}(w),\ldots,x_{n}(w))\in V^{n}$. Then $x\mapsto \hat{x}$ is a bijection from $(V^{W})^{n}$ to $(V^{n})^{W}$. Let
$$\mca{X}=\left\{\hat{x}:x\in \mf{T}_{n}\big(G^{\mkern2mu\Gamma}\big)\right\}$$
and for each $f\in F$, let
$$\mca{X}_{f}=\left\{\hat{x}|_{f}:x\in \mf{T}_{n}\big(G^{\mkern2mu\Gamma}\big)\right\}.$$
Then $\mca{X}\subseteq (V^{n})^{W}$ with $|\mca{X}|=\mf{t}_{n}\! \left(G^{\mkern2mu\Gamma}\right)$. Moreover,

\sta{\label{st:tuplerestriction} $|\mca{X}_{f}|\leq \mf{t}_{n}(G^{\times |f|})$ for every $f\in F$.}

Let $f=\{w_{1},\ldots,w_{m}\}$. For each $y\in \mca{X}_{f}\subseteq (V^{n})^{f}$, write $y_{j}=y(w_{j})$ for every $j\in [m]$, and define $\check{y}\in (V^{m})^{n}$ by 
$$\check{y}(i)=(y_{1}(i),\ldots,y_{m}(i))\in V^{m}$$
for every $i\in [n]$. Clearly, the map $y\mapsto \check{y}$ is well defined and injective from $\mca{X}_{f}$ into $(V^{m})^{n}$. We further claim that $\check{y}\in \mf{T}_{n}\big(G^{\times m}\big)$ for every $y\in \mca{X}_{f}$. Suppose that $\check{y}\notin \mf{T}_{n}\big(G^{\times m}\big)$. Then there exist distinct $i_1,\ldots,i_r\in[n]$ such that $(\check{y}(i_1),\ldots,\check{y}(i_r))\in A(G^{\times m})$. Let $x\in \mf{T}_{n}\big(G^{\mkern2mu\Gamma}\big)$ such that $y=\hat{x}|_{f}$. Then, by the definition of $\hat{x}$, we have
$$\check{y}(i)=(x_{i}(w_{1}),\ldots,x_{i}(w_{m}))$$
for every $i\in[n]$. It follows that $(x_{i_1}(w_j),\ldots,x_{i_r}(w_j))\in A$ for every $j\in[m]$. But now from $f\in F$, we deduce that $\{x_{i_1},\ldots,x_{i_r}\}$ supports an arc of $G^\Gamma$, contrary to the choice of $x\in \mf{T}_{n}\big(G^{\mkern2mu\Gamma}\big)$.
The claim follows, and so $|\mca{X}_{f}|\leq |\mf{T}_{n}\big(G^{\times m}\big)|=\mf{t}_{n}\big(G^{\times m}\big)$. This proves \eqref{st:tuplerestriction}.
\medskip

From \eqref{st:tuplerestriction} and \Cref{lem:shearer} applied to $S=V^{n}$ and $d=h$, we deduce that
$$\mf{t}_{n}\! \left(G^{\mkern2mu\Gamma}\right)=|\mca{X}|\leq \left(\prod_{f\in F} |\mca{X}_{f}|\right)^{\! 1/h}\leq \left(\prod_{f\in F}\mf{t}_{n}\! \left(G^{\times |f|}\right)\right)^{\! 1/h}.$$
This completes the proof of \Cref{lem:shearerapp}.
\end{proof}

We are now in a position to prove \Cref{thm:amplification}, which we restate:

\amplification*

\begin{proof}[Proof]
Since $\mf{t}_n((G_0^{\mkern2mu\odot t})^{\times s})<\nu^{nst}$, it follows that $A(G_{0})\neq \varnothing$, and therefore $\nu\geq r\geq 3$. Let
$\eta=\lceil h(c+1)/\eps\rceil$. Then 
$$s=\binom{\eta-1}{h-1}\geq 2.$$
For each $i\in [\eta]$, let 
$$f_{i}=\{S\subseteq [\eta]:|S|=h,\ i\in S\}.$$
Let $\Gamma=(W,F)$ be the $s$-graph with 
$$W=\{S\subseteq [\eta]:|S|=h\}$$
and
$$F=\{f_{i}:i\in [\eta]\}.$$ 
Note that $|F|=\eta$ (as $\eta>h$), and every vertex has degree exactly $h$ in $\Gamma$. Let
$$\Omega=\left(G_{0}^{\mkern2mu\odot t}\right)^{\! \Gamma}.$$
Then $\Omega$ is an $r$-digraph with $$|V(\Omega)|=\nu^{t\binom{\eta}{h}}=\nu^{st\eta/h}.$$

We further claim that

\sta{\label{st:Hfree} Let $\tau=t+(st\eta/h)\in \poi$. Then every subdigraph of $\Omega$ with at most $h$ arcs is isomorphic to a subdigraph of $G_{0}^{\mkern2mu\odot \tau}$.}

Let $H$ be a subdigraph of $\Omega$ with at most $h$ arcs. By the construction of $\Omega$, for every $a=(x_{1},\ldots,x_{r})\in A(H)$, there exists $i_{a}\in [\eta]$ such that $(x_{1}(S),\ldots,x_{r}(S))\in A(G_{0}^{\mkern2mu\odot t})$ for all $S\in f_{i_{a}}$. Choose an $h$-subset $S_{0}$ of $[\eta]$ containing $\{i_{a}:a\in A(H)\}$; this is possible as $|A(H)|\leq h$. Then, $S_{0}\in f_{i_{a}}$ for every $a\in A(H)$, and thus $(x_{1}(S_{0}),\ldots,x_{r}(S_{0}))\in A(G_{0}^{\mkern2mu\odot t})$ for every $(x_{1},\ldots,x_{r})\in A(H)$. Moreover, since $|V(H)|\leq |V(\Omega)|=\nu^{st\eta/h}$, we may choose an injection $x\mapsto \hat{x}$ from $V(H)$ into $V(G_{0})^{st\eta/h}$. For every $x\in V(H)$, define $x^{+}\in V(G_{0})^{\tau}$ by 
$x^{+}|_{[t]}=x(S_{0})$ and $x^{+}(t+i)=\hat{x}(i)$ for every $i\in [st\eta/h]$; in other words, $x^{+}$ is obtained by ``concatenating'' $x(S_{0})\in V(G_{0}^{\mkern2mu\odot t})=V(G_{0})^{t}$ and $\hat{x}\in V(G_{0})^{st\eta/h}$ to form an element of $V(G_{0})^{\tau}$. Note that the map $x\mapsto x^{+}$ from $V(H)$ into $V(G_{0})^{\tau}$ is injective. Also, for each $(x_{1},\ldots,x_{r})\in A(H)$, since $(x_{1}(S_{0}),\ldots,x_{r}(S_{0}))\in A(G_{0}^{\mkern2mu\odot t})$, it follows that $(x_{1}^{+},\ldots,x_{r}^{+})\in A(G_{0}^{\mkern2mu\odot \tau})$. So $H$ is isomorphic to a subdigraph of $G_{0}^{\mkern2mu\odot \tau}$. This proves \eqref{st:Hfree}.
\medskip

Now, let $N=n^{c}$. Since $V(G_0)\neq \varnothing$, it follows that $\mf{t}_{n}((G_{0}^{\mkern2mu\odot t})^{\times s})\geq 1$, and so  $\nu^{st}>n^{\eps}$. Consequently,
$$|V(\Omega)|=\nu^{st\eta/h}>n^{\eps\eta/h}\geq n^{c+1}>N.$$

Our goal is to show that there exists an $n^{c}$-subset $Z$ of $V(\Omega)$ with $\alpha(\Omega[Z])<n$. This, together with \eqref{st:Hfree}, would imply that $G=\Omega[Z]$ is the desired $r$-digraph. Suppose for a contradiction that no such $Z\subseteq V(\Omega)$ exists. Let $\mca{I}$ be the set of all pairs $(Z,S)$ where $Z$ is an $N$-subset of $V(\Omega)$ and $S$ is an $n$-subset of $Z$ which is a stable set in $\Omega$. Then\footnote{Since $\mf{t}_{n}(\Omega)$ counts tuples, we could save a factor of $n!$ in the upper bound, but we do not need to.}
$$\binom{\nu^{st\eta/h}}{N}\leq |\mca{I}|\leq \mf{t}_{n}(\Omega)\binom{\nu^{st\eta/h}-n}{N-n}$$
and so
$$\mf{t}_{n}(\Omega)\geq \dfrac{\bigmath{\binom{\nu^{st\eta/h}}{N}}}{\bigmath{\binom{\nu^{st\eta/h}-n}{N-n}}}
=\dfrac{\bigmath{\binom{\nu^{st\eta/h}}{n}}}{\bigmath{\binom{N}{n}}}\geq \dfrac{\left(\mfrac{\nu^{st\eta/h}}{n}\right)^{\! n}}{N^{n}}
=\left(\mfrac{\nu^{st}}{n^{h(c+1)/\eta}}\right)^{\! n\eta/h}
\geq \left(\mfrac{\nu^{st}}{n^{\eps}}\right)^{\! n\eta/h}.$$
On the other hand, from \Cref{lem:shearerapp} applied to $G_{0}^{\mkern2mu\odot t}$ and $\Gamma$, it follows that
$$\mf{t}_{n}(\Omega)=\mf{t}_{n}\!\left((G_{0}^{\mkern2mu\odot t})^{\Gamma}\right)\leq \left(\mf{t}_{n}\!\left((G_{0}^{\mkern2mu\odot t})^{\times s}\right)\right)^{\eta/h}.$$
But now we have $\mf{t}_{n}((G_{0}^{\mkern2mu\odot t})^{\times s})\geq \left(\nu^{st}/n^{\eps}\right)^{n}$, a contradiction. This completes the proof of \Cref{thm:amplification}.
\end{proof}

\section{Counting stable tuples}\label{sec:counting}
In this section, we prove \Cref{thm:indcounting}. The main technical step is \Cref{lem:completeparts} below. It shows that for all $s,t\in \poi$, every suitably dense set $X$ of vertices in $(G_0^{\mkern2mu\odot t})^{\times s}$ contains pairwise disjoint subsets $X_{1},\ldots, X_{r}$ of polynomially smaller density such that every tuple in $X_1\times\cdots\times X_r$ is an arc of $(G_0^{\mkern2mu\odot t})^{\times s}$.

For a finite set $U\neq \varnothing$ and $X\subseteq U$, the \textit{density of $X$ in $U$} is $|X|/|U|$. For $\delta\in [0,1]$, a \textit{$\delta$-dense subset of $U$} is a subset of $U$ with density at least $\delta$.  In this section, by a \textit{candidate} we mean a tuple $(\Gamma,G_0,r,s,t)$ where $r,s,t\in \poi$ with $r\geq 3$, $G_0$ is an $r$-digraph, and $\Gamma=(G_0^{\mkern2mu\odot t})^{\times s}$.

\begin{restatable}{lemma}{completeparts}\label{lem:completeparts}
Let $(\Gamma,G_0,r,s,t)$ be a candidate with $|V(G_0)|=\nu\in \poi$ and $\overline{\Theta}(G_0)\leq \theta$ for some $\theta\in (0,1)$. Let
$$\mu=\mfrac{208\nu\log\nu}{(1-\theta)^{2}},$$
and let $\delta\in (0,1]$ such that
$$\mfrac{4\nu(s+2)}{1-\theta}\leq \log(1/\delta)\leq \mfrac{(1-\theta)^{2}t}{104\nu}.$$
Then, for every $\delta$-dense subset $X$ of $V(\Gamma)$, there exist $X_{1},\ldots,X_{r}\subseteq X$, each of density at least $\delta^{\mu}$ in $V(\Gamma)$, such that $(x^{\smallparen{1}},\ldots,x^{\smallparen{r}})\in A(\Gamma)$ for every $(x^{\smallparen{1}},\ldots,x^{\smallparen{r}})\in X_{1}\times \cdots\times X_{r}$.
In particular, $X_{1},\ldots,X_{r}$ are pairwise disjoint.
\end{restatable}

\Cref{thm:indcounting} is almost immediate from this lemma: every stable set inside such a set $X$ is contained in one of $$X\setminus X_{1},\ldots, X\setminus X_{r}.$$
Starting with $X=V(\Gamma)$, we iterate this process inside each of $X\setminus X_{1},\ldots,X\setminus X_{r}$, eventually finding a small family of containers for all stable sets of $\Gamma$, each small enough to yield the desired count on stable tuples:

\indcounting*

\begin{proof}[Proof (Assuming \Cref{lem:completeparts})]
Since $\alpha(G_0)\leq \theta\nu<\nu$, it follows that $A(G_0)\neq \varnothing$, and so $\nu\geq r>1$. We will prove that
$$t=\left\lceil\mfrac{\log n}{2\log\nu}\right\rceil$$
satisfies the theorem. Let
$$\mu=\mfrac{208\nu\log\nu}{(1-\theta)^{2}}$$
be as in \Cref{lem:completeparts}. Then
$$\eps\mu=\mfrac{13(1-\theta)\log\nu}{256\nu^{2}}<\mfrac{1-\theta}{12\nu}<\mfrac{1}{2}.$$

Let
$$\delta=n^{-1/\mu}.$$

We deduce that

\sta{\label{st:densityrange} We have $4\nu(s+2)/(1-\theta)\leq \log(1/\delta)\leq (1-\theta)^{2}t/(104\nu)$.}

 By the choice of $t$, we have $\log(1/\delta)=(\log n)/\mu\leq (2t\log\nu)/\mu=((1-\theta)^{2}t)/(104\nu)$. For the lower bound, note that since $\eps\mu< (1-\theta)/(12\nu)$ and since $n\geq 2^{s/\eps}$, we have
$\log(1/\delta)=(\log n)/\mu\geq s/(\eps\mu)> 12\nu s/(1-\theta)\geq 4\nu(s+2)/(1-\theta)$.
This proves \eqref{st:densityrange}.
\medskip

Write $\Gamma=(G_0^{\mkern2mu\odot t})^{\times s}$. Then $(\Gamma,G_0,r,s,t)$ is a candidate. By \eqref{st:densityrange}, we can combine \Cref{lem:completeparts} with the following inductive argument to obtain, for every $X\subseteq V(\Gamma)$ of controlled density, a small family of small containers for all stable sets in $\Gamma[X]$.

\sta{\label{st:containers}
For all $\kappa\in \poi$ and every set $X\subseteq V(\Gamma)$ of density at most $\kappa\delta^{\mu}$ in $V(\Gamma)$, there is a set $\mca{S}$ of at most $r^{\kappa-1}$ subsets of $X$, each of density at most $\delta$ in $V(\Gamma)$, such that every stable set in $\Gamma[X]$ is a subset of one of the sets in $\mca{S}$.}

We proceed by induction on $\kappa$. If $|X|\leq \delta \nu^{st}=\delta|V(\Gamma)|$, the result follows by taking $\mca{S}=\{X\}$. So, we may assume that $|X|>\delta \nu^{st}$, and thus $\kappa\geq 2$. By \Cref{lem:completeparts}, there exist $X_{1},\ldots,X_{r}\subseteq X$, each of density at least $\delta^{\mu}$ in $V(\Gamma)$, such that $(x^{\smallparen{1}},\ldots,x^{\smallparen{r}})\in A(\Gamma)$ for every $(x^{\smallparen{1}},\ldots,x^{\smallparen{r}})\in X_{1}\times \cdots\times X_{r}$. In particular, every stable set in $\Gamma[X]$ is contained in one of $X\setminus X_{1},\ldots,X\setminus X_{r}$. For each $i\in [r]$, since $X_{i}$ has density at least $\delta^{\mu}$ and $X$ has density at most $\kappa \delta^{\mu}$ in $V(\Gamma)$, it follows that $X\setminus X_{i}$ has density at most $(\kappa-1)\delta^{\mu}$ in $V(\Gamma)$. Therefore, by the inductive hypothesis, for every $i\in [r]$, there is a set $\mca{S}_{i}$ of at most $r^{\kappa-2}$ subsets of $X\setminus X_{i}$, each of density at most $\delta$ in $V(\Gamma)$, such that every stable set in $\Gamma[X\setminus X_{i}]$ is contained in some member of $\mca{S}_{i}$. Now the result follows by taking $\mca{S}=\mca{S}_{1}\cup \cdots\cup \mca{S}_{r}$. This proves \eqref{st:containers}.
\medskip

Now, by \eqref{st:containers} with $\kappa=n=\delta^{-\mu}$ and $X=V(\Gamma)$, there is a set $\mca{S}$ of at most $r^{n-1}$ subsets of $V(\Gamma)$, each of cardinality at most $\delta\nu^{st}$, such that every stable set in $\Gamma$ is contained in some $S\in \mca{S}$. In particular, every stable $n$-tuple of vertices in $\Gamma$ is a stable $n$-tuple of vertices in $\Gamma[S]$ for some $S\in \mca{S}$. Consequently,
$$\mf{t}_{n}(\Gamma)\leq \sum_{S\in \mca{S}}|S|^{n}
\leq r^{n-1}\left(\delta\nu^{st}\right)^{\! n}<\left(r\delta\nu^{st}\right)^{\! n}.$$
Furthermore, by \eqref{st:densityrange}, we have $1/\delta\geq 2^{4\nu(s+2)/(1-\theta)}>2^{2\nu}\geq 2^{2r}\geq r^{2}$, which in turn implies that
$r\delta < \delta^{1/2}=n^{-1/(2\mu)}<n^{-\eps}$ (recall that $\eps\mu<1/2$). This completes the proof of \Cref{thm:indcounting}.
\end{proof}

It remains to prove \Cref{lem:completeparts}, and that will occupy the remainder of this section.

\subsection{Replacing vertices in a fertile arc}\label{subsec:fertileedges} Let $\Gamma$ be an $r$-digraph for some $r\geq 2$. Given an arc $a=(v^{\smallparen{1}},\ldots,v^{\smallparen{r}})\in A(\Gamma)$, and $k\in [r]$, we say that a vertex $x$ of $\Gamma$ \textit{replaces $v^{\smallparen{k}}$ in $a$} if
$$\left(v^{\smallparen{1}},\ldots,v^{\smallparen{k-1}},x,v^{\smallparen{k+1}},\ldots,v^{\smallparen{r}}\right)\in A(\Gamma).$$
Roughly, the idea of the proof of \Cref{lem:completeparts} is to find an arc $a=(v^{\smallparen{1}},\ldots,v^{\smallparen{r}})$ of $\Gamma=(G_0^{\mkern2mu\odot t})^{\times s}$ and sets $X_{1},\ldots,X_{r}\subseteq X$, each of density at least $\delta^{\mu}$ in $V(\Gamma)$ (with $\delta,\mu$ as in \Cref{lem:completeparts}), such that for each $k\in [r]$, replacing $v^{\smallparen{k}}$ in $a$ by any vertex of $X_{k}$ yields an arc of $\Gamma$, and this property is maintained when all $r$ replacements are made simultaneously.

To make this precise, note that for a candidate $(\Gamma,G_0,r,s,t)$, it follows from the definition of tensor and lexicographic powers that for each $a=(v^{\smallparen{1}},\ldots,v^{\smallparen{r}})\in A(\Gamma)$, there exists a unique $\lambda\in [t]^{s}$ such that for every $i\in [s]$, we have
\begin{itemize}
    \item $v_i^{\smallparen{1}}(j)=\cdots=v_i^{\smallparen{r}}(j)$ for each $j\in [\lambda_{i}-1]$; and
    \item $(v_i^{\smallparen{1}}(\lambda_i),\ldots,v_i^{\smallparen{r}}(\lambda_i))\in A(G_0)$.
\end{itemize}
We call $\lambda$ the \textit{certificate of $a$ in $\Gamma$}, and define
$$\sigma(a)=\lambda_{1}+\cdots+\lambda_{s}.$$
For each $v\in\supp(a)$, define
$$\mca{R}_{\Gamma}(a,v)=\left\{x\in V(\Gamma):x_{i}\bigm|_{[\lambda_{i}]}=v_{i}\bigm|_{[\lambda_{i}]}\text{ for all }i\in [s]\right\}.$$
It is now straightforward to observe that

\begin{observation}\label{obs:replace}
Let $(\Gamma,G_0,r,s,t)$ be a candidate, let $a=(v^{\smallparen{1}},\ldots,v^{\smallparen{r}})\in A(\Gamma)$, and let $\lambda\in [t]^{s}$ be the certificate of $a$ in $\Gamma$. Then, for every $k\in [r]$, every vertex in $\mca{R}_{\Gamma}(a,v^{\smallparen{k}})$ replaces $v^{\smallparen{k}}$ in $a$.
Moreover, for every $(x^{\smallparen{1}},\ldots,x^{\smallparen{r}})\in \mca{R}_{\Gamma}(a,v^{\smallparen{1}})\times \cdots\times \mca{R}_{\Gamma}(a,v^{\smallparen{r}})$, we have $(x^{\smallparen{1}},\ldots,x^{\smallparen{r}})\in A(\Gamma)$.
\end{observation}

Given a candidate $(\Gamma,G_0,r,s,t)$, a set $X\subseteq V(\Gamma)$, and a real number $\Delta\in [0,1]$, we say that an arc $a$ of $\Gamma$ is \textit{$(X,\Delta)$-fertile} if $\mca{R}_{\Gamma}(a,v)\cap X$ is $\Delta$-dense in $V(\Gamma)$ for every $v\in\supp(a)$. It follows from \Cref{obs:replace} that, in order to prove \Cref{lem:completeparts}, it suffices to find, for $X,\delta$ and $\mu$ as in \Cref{lem:completeparts}, an $(X,\delta^{\mu})$-fertile arc in $\Gamma$. We find such an arc from a tuple $\mf{a}$ of not necessarily distinct arcs in $\Gamma$ with two properties:

\begin{itemize}[itemsep=1.5mm,topsep=3pt]
    \item $\sigma(a)$ is small for each entry $a$ of $\mf{a}$; and
    \item each vertex of $\Gamma$ occurs in few entries of $\mf{a}$.
\end{itemize}
The former bounds the number of possibilities for certificates, and the latter ensures that a large portion of $\mf{a}$ cannot come from a small subset of $V(\Gamma)$. We prove that, with the correct choice of ``small'' and ``few'', any such tuple $\mf{a}$ with sufficiently many entries contained in $X$ has at least one $(X,\delta^{\mu})$-fertile entry.
\medskip

Formally, for a candidate $(\Gamma,G_0,r,s,t)$ and an $M$-tuple $\mf{a}\in A(\Gamma)^{M}$ for some $M\in \poi$, we define
$$\sigma_{\mf{a}}=\max_{m\in [M]}\sigma(\mf{a}_{m})$$
and
$$\tau_{\mf{a}}=\max_{x\in V(\Gamma)}|\{m\in [M]:x\in \supp(\mf{a}_{m})\}|.$$

We prove that

\begin{lemma}\label{lem:choosefertileedge}
Let $(\Gamma,G_0,r,s,t)$ be a candidate with $|V(G_0)|=\nu\in \poi$, let $X\subseteq V(\Gamma)$, and let $\Delta\in (0,1)$. Let $\mf{a}\in A(\Gamma)^{M}$, for some $M\in \poi$, such that
$$|\{m\in [M]: \supp(\mf{a}_m)\subseteq X\}|\geq \tau_{\mf{a}}\nu^{2\sigma_{\mf{a}}+s(r+t-1)}\Delta.$$
Then there exists $m\in [M]$ for which $\mf{a}_{m}$ is $(X,\Delta)$-fertile.
\end{lemma}

\begin{proof}
Write $V=V(G_0)$ and $\mca{M}=\{m\in [M]:\supp(\mf{a}_{m})\subseteq X\}$. For each $m\in [M]$, write
$$\mf{a}_{m}=(v_{m}^{\smallparen{1}},\ldots,v_{m}^{\smallparen{r}}).$$
Let $\Lambda=\{\lambda\in [t]^{s}:\lambda_{1}+\cdots+\lambda_{s}\leq \sigma_{\mf{a}}\}$. Then
$$|\Lambda|\leq \binom{\sigma_{\mf{a}}}{s}\leq 2^{\sigma_{\mf{a}}}<\nu^{\sigma_{\mf{a}}}.$$
For each $\lambda\in \Lambda$, let $\mca{P}_{\lambda}$ be the set of all ordered $rs$-tuples
$p=(p_{1,1},\ldots,p_{1,s},\ldots,p_{r,1},\ldots,p_{r,s})$
such that for every $i\in [s]$,
\medskip

\begin{itemize}[itemsep=2mm]
\item $p_{1,i},\ldots,p_{r,i}\in V^{\lambda_{i}}$;
\item $p_{1,i}(j)=\cdots=p_{r,i}(j)$ for all $j\in [\lambda_{i}-1]$; and
\item $(p_{1,i}(\lambda_i),\ldots,p_{r,i}(\lambda_i))\in A(G_0)$.
\end{itemize}
In other words, each $p\in \mca{P}_{\lambda}$ is a profile of ``arc-making prefixes'' whose length at each of the $s$ coordinates is controlled by the corresponding entry of $\lambda$.

We also write $\mca{P}=\bigcup_{\lambda\in \Lambda}\mca{P}_{\lambda}$. Let $\lambda\in \Lambda$ and let $p\in \mca{P}_{\lambda}$. For every $k\in [r]$, define
$$X_{k,p}=\{x\in X:x_{i}(j)=p_{k,i}(j)\text{ for all }i\in [s]\text{ and }j\in [\lambda_{i}]\}.$$
For each $p\in \mca{P}$, let
$$\mca{M}_{p}=\left\{m\in \mca{M}:\left(v_{m}^{\smallparen{1}},\ldots,v_{m}^{\smallparen{r}}\right)\in X_{1,p}\times \cdots\times X_{r,p}\right\}.$$

We claim that

\sta{\label{st:prefixproperties} The following hold:
\begin{itemize}[itemsep=1.5mm,topsep=3pt]
\item For each $p\in \mca{P}$, every $m\in \mca{M}_{p}$ and every $k\in [r]$, we have $$\mca{R}_{\Gamma}\!\left(\mf{a}_{m},v_{m}^{\smallparen{k}}\right)\cap X=X_{k,p}.$$
\item $|\mca{P}|\leq \nu^{2\sigma_{\mf{a}}+(r-1)s}$.
\item The nonempty sets among $(\mca{M}_{p}:p\in \mca{P})$ form a partition of $\mca{M}$.
\end{itemize}}

The first bullet is immediate from \Cref{obs:replace} and the definitions of $X_{k,p}$ and $\mca{M}_{p}$. To prove the second bullet, note that for every $\lambda\in \Lambda$, since $\lambda_{1}+\cdots+\lambda_{s}\leq \sigma_{\mf{a}}$, we have
$$|\mca{P}_{\lambda}|=|A(G_0)|^{s}\nu^{\lambda_{1}+\cdots+\lambda_{s}-s}\leq \nu^{\sigma_{\mf{a}}+(r-1)s}.$$
Recall that $|\Lambda|<\nu^{\sigma_{\mf{a}}}$. Therefore, $|\mca{P}|\leq |\Lambda|\nu^{\sigma_{\mf{a}}+(r-1)s}\leq \nu^{2\sigma_{\mf{a}}+(r-1)s}$. To prove the third bullet, let $m\in \mca{M}$, and let $\lambda\in [t]^{s}$ be the certificate of $\mf{a}_{m}$ in $\Gamma$. Then $\lambda\in \Lambda$ since $\sigma(\mf{a}_{m})\leq \sigma_{\mf{a}}$. For each $i\in [s]$ and $k\in [r]$, define $p_{k,i}\in V^{\lambda_{i}}$ by
$$p_{k,i}:j\mapsto v_{m,i}^{\smallparen{k}}(j).$$
Since $\mf{a}_{m}\in A(\Gamma)$, it follows that $p=(p_{1,1},\ldots,p_{1,s},\ldots,p_{r,1},\ldots,p_{r,s})\in \mca{P}_{\lambda}$, and thus $m\in \mca{M}_{p}$. Furthermore, suppose that $m\in \mca{M}_{p'}$ for some $p'\in \mca{P}_{\lambda'}$, where $\lambda'\in \Lambda$. Then we have $p'_{k,i}(j)=p_{k,i}(j)$ for all $k\in [r]$, $i\in [s]$, and $j\in [\min\{\lambda_{i},\lambda'_{i}\}]$. Now, if $\lambda_{i}<\lambda'_{i}$ for some $i\in [s]$, then we have $p_{1,i}(\lambda_{i})=\cdots=p_{r,i}(\lambda_{i})$, contrary to $p\in \mca{P}_{\lambda}$. Likewise, if $\lambda'_{i}<\lambda_{i}$ for some $i\in [s]$, then we have $p'_{1,i}(\lambda'_{i})=\cdots=p'_{r,i}(\lambda'_{i})$, contrary to $p'\in \mca{P}_{\lambda'}$. We deduce that $\lambda'=\lambda$, and thus $p'=p$. This proves \eqref{st:prefixproperties}.
\medskip

Now, for each $p\in \mca{P}$, let
$\omega_{p}=\min\{|X_{1,p}|,\ldots,|X_{r,p}|\}$,
and choose $k_{p}\in [r]$ such that $|X_{k_{p},p}|=\omega_{p}$. For each $p\in \mca{P}$, since $\mf{a}_{m}$ contains a vertex of $X_{k_{p},p}$ for every $m\in \mca{M}_{p}$, it follows that
$$|\mca{M}_{p}|\leq \sum_{x\in X_{k_{p},p}}|\{m\in [M]:x\in \supp(\mf{a}_{m})\}|\leq \tau_{\mf{a}} \omega_{p}.$$
Choose $p_{0}\in \mca{P}$ with $\mca{M}_{p_{0}}\neq \varnothing$, and subject to this, with $\omega_{p_{0}}$ as large as possible. Then, by the second and third bullets of \eqref{st:prefixproperties}, we have
$$|\mca{M}|=\sum_{p\in \mca{P}}|\mca{M}_{p}|\leq \tau_{\mf{a}}\sum_{\substack{p\in \mca{P}\\\mca{M}_{p}\neq \varnothing}}\omega_{p}\leq \tau_{\mf{a}}\nu^{2\sigma_{\mf{a}}+(r-1)s}\omega_{p_{0}}.$$
On the other hand, by the assumption of \Cref{lem:choosefertileedge}, we have $|\mca{M}|\geq \tau_{\mf{a}}\nu^{2\sigma_{\mf{a}}+s(r+t-1)}\Delta$. It follows that
$$\omega_{p_{0}}\geq \mfrac{|\mca{M}|}{\tau_{\mf{a}}\nu^{2\sigma_{\mf{a}}+(r-1)s}}\geq \Delta\nu^{st}.$$
Now, choose $m\in \mca{M}_{p_{0}}$ (recall that $\mca{M}_{p_{0}}\neq \varnothing$). Then, by the first bullet of \eqref{st:prefixproperties}, for every $k\in [r]$, we have
$$\Bigm|\!\mca{R}_{\Gamma}\left(\mf{a}_{m},v_{m}^{\smallparen{k}}\right)\cap X\!\Bigm|\ =|X_{k,p_{0}}|\geq \omega_{p_{0}}\geq \Delta\nu^{st}.$$
Hence, $\mf{a}_{m}$ is $(X,\Delta)$-fertile. This completes the proof of \Cref{lem:choosefertileedge}.
\end{proof}

\subsection{Sampling the entries of $\mf{a}$: A sketch}\label{subsec:sampligsketch}

In view of \Cref{lem:choosefertileedge}, in order to prove \Cref{lem:completeparts}, it remains to construct, for a candidate $(\Gamma,G_0,r,s,t)$ with $|V(G_0)|=\nu\in \poi$,  $\delta,\mu$ as in \Cref{lem:completeparts}, and a $\delta$-dense subset $X$ of $V(\Gamma)$, a tuple $\mf{a}$ of arcs of $\Gamma$ with at least $\tau_{\mf{a}}\nu^{2\sigma_{\mf{a}}+s(r+t-1)}\delta^{\mu}$ entries contained in $X$. This construction captures the bulk of the technical work in the proof of \Cref{lem:completeparts}, so we think it is useful to first give a sketch.

Roughly, the idea is to ``sample'' the entries of $\mf{a}$ from a certain subdigraph $F$ of some strong power of $G_0$; namely, for suitable choices of $\beta,\rho\in \poi$, we use only

\begin{itemize}[itemsep=1.5mm,topsep=3pt]
    \item vertices of $G_0^{\boxtimes \rho}$ that are ``balanced,'' meaning that each vertex of $G_0$ appears equally often among their entries (and in particular $\rho$ is divisible by $\nu$); and \item arcs of $G_0^{\boxtimes \rho}$ (over balanced vertices of $G_0^{\boxtimes \rho}$) that are nonconstant in at least $\beta$ coordinates; this restriction is what we will refer to as ``$\beta$-thinning.''
\end{itemize}
The key fact to keep in mind is that using only balanced vertices of $G_0^{\boxtimes \rho}$ ensures that no vertex of $\Gamma$ is contained in too many entries of $\mf{a}$, thereby controlling $\tau_{\mf{a}}$, while using only arcs of $G_0^{\boxtimes \rho}$ with many nonconstant coordinates helps the sampled arcs of $\Gamma$ reach their first nonconstant entries ``quickly'' in each of the $s$ coordinates, thereby controlling $\sigma_{\mf{a}}$.

Throughout the construction of $\mf{a}$, we fix appropriate $\beta,\rho\in \poi$, as well as $\sigma\in \poi$ with $\sigma<t$ as an upper bound on $\sigma(a)$ for each entry $a$ of $\mf{a}$. To construct a single entry $a=(v^{\smallparen{1}},\ldots,v^{\smallparen{r}})$ of $\mf{a}$, we fix:

\begin{itemize}[itemsep=1.5mm,topsep=3pt]
    \item an arc $b=(u^{\smallparen{1}},\ldots,u^{\smallparen{r}})$ of the subdigraph $F$ of $G_0^{\boxtimes \rho}$; that is, with balanced vertices and at least $\beta$ nonconstant coordinates;
    \item a choice of $s$ maps $\psi_{1},\ldots,\psi_{s}\in [\rho]^{\sigma}$; and
    \item a choice of $s$ tuples $z_{1},\ldots,z_{s}\in V(G_0)^{t-\sigma}$.
\end{itemize}
Then, for each $k\in [r]$ and every $i\in [s]$, we select a prefix of length $\sigma$ for $v_{i}^{\smallparen{k}}$ from the entries of $u^{\smallparen{k}}$ using $\psi_{i}$, and then append the fixed length-$(t-\sigma)$ tail $z_{i}$ to it; that is, we set
$$v_{i}^{\smallparen{k}}(j)=\begin{cases}
    u^{\smallparen{k}}(\psi_{i}(j))&\qquad\text{for every }1\leq j\leq \sigma;\\
    z_{i}(j-\sigma)&\qquad\text{for every }\sigma+1\leq j\leq t.
\end{cases}$$
The role of the length-$\sigma$ prefixes is to ensure that $(v^{\smallparen{1}},\ldots,v^{\smallparen{r}})$ is an arc of $\Gamma$, and to achieve that, for each $i\in [s]$, the sequence $\psi_{i}(1),\ldots,\psi_{i}(\sigma)$ must hit the set of coordinates at which $b$ is nonconstant; crucially, we assumed at the outset that this set is large (it has cardinality at least $\beta$). In fact, we need these hits to occur early enough that the sum of their first-hit positions over all $s$ coordinates is at most $\sigma$. This condition on $\psi_{1},\ldots,\psi_{s}$ (or, to be accurate, a slight strengthening of it) is what we will refer to as ``$\beta$-hitting.'' Once the prefixes ensure that $a$ is an arc of $\Gamma$, the tails do not interfere with $a$ being an arc; this is why we use, for each $i\in [s]$,  the same tail $z_{i}$ in the $i^{\rm th}$ coordinate across all $r$ vertices of $a$.

Now, for each choice of $$b,\psi_{1},\ldots,\psi_{s},z_{1},\ldots,z_{s}$$
as above (with $\psi_{1},\ldots,\psi_{s}$ being ``$\beta$-hitting''), this procedure yields an arc $a$ of $\Gamma$. The tuple $\mf{a}$ is the list of all these arcs (with repetitions included, listed in any order). We will prove that, starting with the correct choice of $\beta,\rho,\sigma$, the resulting tuple $\mf{a}$ will have, for each $X\subseteq V(\Gamma)$ of density at least $\delta$, at least
$$\tau_{\mf{a}}\nu^{2\sigma_{\mf{a}}+s(r+t-1)}\delta^{\mu}$$
entries contained in $X$, hence enabling an application of \Cref{lem:choosefertileedge}.

\subsection{Forcing many images inside $X$}\label{subsec:manyimagesinsideX} We now make the latter sketch precise. Let $\rho\in \poi$ and let $V$ be a set with $|V|=\nu\in \poi$ such that $\rho$ is divisible by $\nu$. We say that a $\rho$-tuple $y\in V^{\rho}$ is \textit{balanced} if each element of $V$ appears the same number of times among the entries of $y$; that is, for every $v\in V$, $|\{i\in [\rho]:y_{i}=v\}|=\rho/\nu$.

\begin{figure}[!t]
    \centering
    \includegraphics[width=0.85\linewidth]{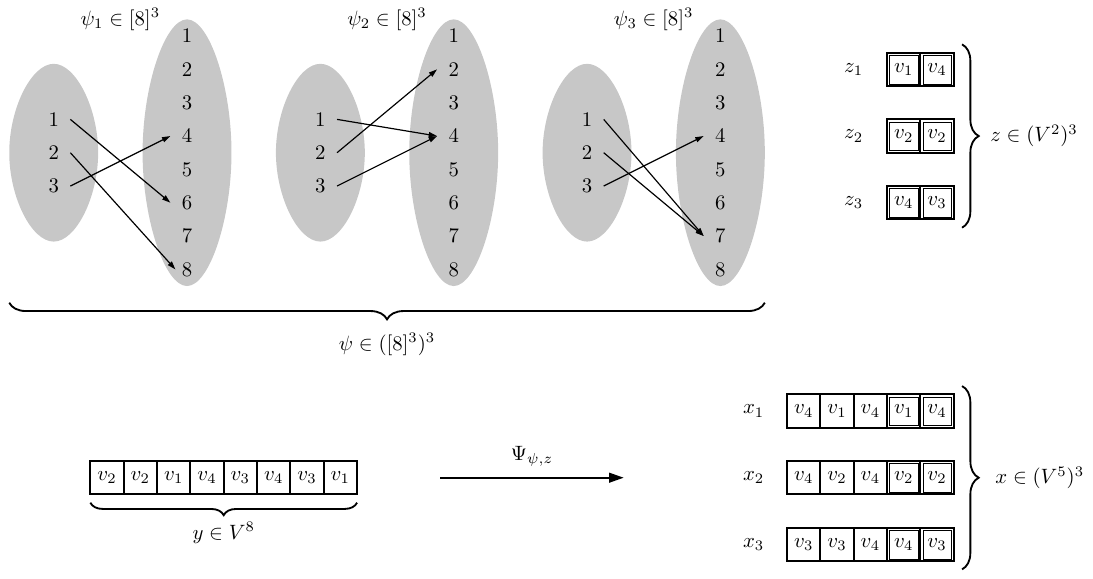}
    \caption{Example of a prefix sampler with $\rho=8$, $\sigma=s=3$, $t=5$, and $V=\{v_1,v_2,v_3,v_4\}$: the maps $\psi_1,\psi_2,\psi_3$ and tails $z_1,z_2,z_3$ (top), and the image $x$ of some balanced $y\in V^8$ under $\Psi_{\psi,z}$ (bottom).}
    \label{fig:prefix}
\end{figure}

Let $\rho,\sigma,s,t\in \poi$ with $\sigma<t$ and let $V$ be a finite and nonempty set. Given the $s$-tuples $\psi=(\psi_{1},\ldots,\psi_{s})\in ([\rho]^{\sigma})^{s}$ of maps from $[\sigma]$ to $[\rho]$ and $z=(z_{1},\ldots,z_{s})\in (V^{t-\sigma})^{s}$ of $(t-\sigma)$-tuples over $V$, the \textit{$(\psi,z)$-prefix sampler on $V$} is the map
$\Psi_{\psi,z}:V^{\rho}\to (V^{t})^{s}$
given by the rule
$\Psi_{\psi,z}: y\in V^{\rho}\mapsto x\in (V^{t})^{s}$,
where
$$x_{i}=\left(y(\psi_{i}(1)),\ldots,y(\psi_{i}(\sigma)),z_{i}(1),\ldots,z_{i}(t-\sigma)\right)$$
for every $i\in [s]$. See \Cref{fig:prefix}. So, in the image $\Psi_{\psi,z}(y)\in (V^{t})^{s}$ of $y\in V^{\rho}$, for every $i\in [s]$, $\psi_{i}$ gives a ``prefix of length $\sigma$'' in the $i^{\rm th}$ coordinate by specifying which entries of $y$ to read (in what order), and $z_{i}$ is the fixed ``tail'' appended to all such prefixes.
\medskip

We sample prefixes only from balanced tuples in $V^{\rho}$ (and so we take $\rho$ divisible by $|V|$). \Cref{lem:manytriples} below shows that, if we restrict the choice of $\psi$ to a sufficiently dense family $\mca{F}\subseteq ([\rho]^{\sigma})^{s}$ of $s$-tuples of maps, then, for every hypergraph $F$ on balanced tuples with small\footnote{In \Cref{lem:manytriples}, we write $1-\delta_1$ instead of $\delta_1$ for the upper bound on the density of independent sets of $F$, and $1-\delta_3$ instead of $\delta_3$ for the lower bound on the density of $X$, merely to keep the factor $\delta_1\delta_2-\delta_3$ in the conclusion neat.} independence number, and every sufficiently dense subset $X$ of $(V^{t})^{s}$, there are many choices of $f\in E(F)$ and $(\psi,z)\in \mca{F}\times (V^{t-\sigma})^{s}$ such that the image of $f$ under the $(\psi,z)$-prefix sampler $\Psi_{\psi,z}$ on $V$ is contained in $X$. As discussed in the previous subsection, in our application, $\mca{F}$ will be the family of all ``$\beta$-hitting'' tuples of maps and the hyperedges of $F$ will be the supports of the arcs in the ``$\beta$-thinning'' of $G_0^{\boxtimes \rho}$ restricted to balanced tuples. These will be defined later, and the definitions ensure that the sampler maps each of these arcs to an arc of $\Gamma=(G_0^{\mkern2mu\odot t})^{\times s}$. The proof, however, only uses the density of $\mca{F}$ and an upper bound on $\alpha(F)$, so we state and prove the lemma in general to avoid further accumulating assumptions and definitions (yet).

\begin{lemma}\label{lem:manytriples}
Let $\rho,\sigma,s,t\in \poi$ with $\sigma<t$ and let $V$ be a set with $|V|=\nu\in \poi$ such that $\rho$ is divisible by $\nu$, and let $\mca{V}$ be the set of balanced tuples in $V^{\rho}$. For each $(\psi,z)\in ([\rho]^{\sigma})^{s}\times (V^{t-\sigma})^{s}$, let $\Psi_{\psi,z}$ be the $(\psi,z)$-prefix sampler on $V$. Let $\delta_{1},\delta_{2},\delta_{3}\in [0,1]$, and
\begin{itemize}[itemsep=1.5mm,topsep=3pt]
\item let $F$ be a hypergraph with $V(F)=\mca{V}$ and $\alpha(F)\leq (1-\delta_{1})|\mca{V}|$;
    \item let $\mca{F}\subseteq ([\rho]^{\sigma})^{s}$ with $|\mca{F}|\geq \delta_{2}\rho^{\sigma s}$; and
    \item let $X\subseteq (V^{t})^{s}$ with $|X|\geq (1-\delta_{3})\nu^{st}$.
\end{itemize} Then there are at least
$(\delta_{1}\delta_{2}-\delta_{3})\rho^{\sigma s}\nu^{s(t-\sigma)}|\mca{V}|$
triples $(f,\psi,z)\in E(F)\times \mca{F}\times (V^{t-\sigma})^{s}$ for which $\Psi_{\psi,z}(f)\subseteq X$.

\end{lemma}

\begin{proof}
Let 
$$\mca{T}=\{(f,\psi,z)\in E(F)\times \mca{F}\times (V^{t-\sigma})^{s}: \Psi_{\psi,z}(f)\subseteq X\}$$
and let 
$$q=\rho/|V|.$$
Fix $y\in \mca{V}$ and $x\in (V^{t})^{s}$. If $\Psi_{\psi,z}(y)=x$ for some $(\psi,z)\in ([\rho]^{\sigma})^{s}\times (V^{t-\sigma})^{s}$, then $z$ is uniquely determined by $x$, and since $y\in \mca{V}$, for each $i\in [s]$ and $j\in [\sigma]$ there are exactly $q$ choices of $\psi_{i}(j)\in [\rho]$ satisfying $y(\psi_{i}(j))=x_{i}(j)$. In other words,

\sta{\label{st:manytoone} For every $y\in \mca{V}$ and every $x\in (V^{t})^{s}$, the number of pairs $(\psi,z)\in ([\rho]^{\sigma})^{s}\times (V^{t-\sigma})^{s}$ satisfying $\Psi_{\psi,z}(y)=x$ is exactly $q^{\sigma s}$.}

Now, for each $(\psi,z)\in ([\rho]^{\sigma})^{s}\times (V^{t-\sigma})^{s}$, let $Y_{\psi,z}=\mca{V}\cap \Psi_{\psi,z}^{-1}(X)$. Let $\mathscr{F}=\mca{F}\times (V^{t-\sigma})^{s}$. By \eqref{st:manytoone} and since $|X|\geq (1-\delta_{3})|V|^{st}$, we have
$$\sum_{(\psi,z)\in ([\rho]^{\sigma})^{s}\times (V^{t-\sigma})^{s}}|Y_{\psi,z}|=q^{\sigma s}|\mca{V}||X|\geq (1-\delta_{3})\rho^{\sigma s}|V|^{s(t-\sigma)}|\mca{V}|.$$
Let $\delta=|\mca{F}|/\rho^{\sigma s}$. Then $\delta\geq \delta_{2}$. Since $|Y_{\psi,z}|\leq |\mca{V}|$ for all $(\psi,z)\in ([\rho]^{\sigma})^{s}\times (V^{t-\sigma})^{s}$, we have
$$\sum_{(\psi,z)\in (([\rho]^{\sigma})^{s}\setminus \mca{F})\times (V^{t-\sigma})^{s}}|Y_{\psi,z}|\leq (1-\delta)\rho^{\sigma s}|V|^{s(t-\sigma)}|\mca{V}|.$$
It follows that
$$\sum_{(\psi,z)\in \mathscr{F}}|Y_{\psi,z}|\geq (\delta-\delta_{3})\rho^{\sigma s}|V|^{s(t-\sigma)}|\mca{V}|.$$
On the other hand, for every $Y\subseteq \mca{V}$, we have $|E(F[Y])|\geq |Y|-\alpha(F)$, because deleting one vertex from each hyperedge leaves a stable set. Since $$|\mathscr{F}|=|\mca{F}||V|^{s(t-\sigma)}=\delta\rho^{\sigma s}|V|^{s(t-\sigma)}$$
and $\alpha(F)\leq (1-\delta_{1})|\mca{V}|$, we deduce that 
$$|\mathscr{F}|\alpha(F)\leq (\delta-\delta\delta_{1})\rho^{\sigma s}|V|^{s(t-\sigma)}|\mca{V}|,$$ and so
$$|\mca{T}|=\sum_{(\psi,z)\in \mathscr{F}}|E(F[Y_{\psi,z}])|\geq \sum_{(\psi,z)\in \mathscr{F}}\bigl(|Y_{\psi,z}|-\alpha(F)\bigr)\geq (\delta\delta_{1}-\delta_{3})\rho^{\sigma s}|V|^{s(t-\sigma)}|\mca{V}|.$$
Recall also that $\delta\geq \delta_{2}$. This completes the proof of \Cref{lem:manytriples}.
\end{proof}

\subsection{Thinning strong powers, counting balanced tuples, and shrinking prefixes}\label{subsec:countinglemmas}
It remains to specify the hypergraph $F$ and the family $\mca{F}$  to which we apply \Cref{lem:manytriples}, and also to give a lower bound for the number $|\mca{V}|$ of balanced tuples. 

Let $r\geq 3$ be an integer, and let $G_0$ be an $r$-digraph. For $\beta,\rho\in \poi$ with $\beta\leq \rho$, the \textit{$\beta$-thinning of $G_0^{\mkern2mu\boxtimes \rho}$} is the subdigraph $F$ of $G_0^{\mkern2mu\boxtimes \rho}$ with $V(F)=V(G_0^{\mkern2mu\boxtimes \rho})$ and
$$A(F)=\left\{b\in A(G_0^{\mkern2mu\boxtimes \rho}):\ \bigm|\!\! \{i\in [\rho]:|\{v(i):v\in \supp(b)\}|>1\}\!\! \bigm|\, \geq \beta \right\}.$$
So, for each surviving arc $b$, there are at least $\beta$ coordinates at which the entries of $b$ form an arc of $G_0$. The following lemma shows that we can pass to the $\beta$-thinning of $G_0^{\mkern2mu\boxtimes \rho}$ while keeping the stability number fairly small.

\begin{lemma}\label{lem:thinning}
Let $\beta,r,\nu\in \poi$ with $r\geq 3$, and let $G_0$ be an $r$-digraph on $\nu$ vertices with $\overline{\Theta}(G_0)\leq \theta$ for some $\theta\in(0,1)$. Let $\vartheta=\lceil-2/\log\theta\rceil$ and let $\rho=4\vartheta^{2}\beta\nu$. Let $F$ be the $\beta$-thinning of $G_0^{\mkern2mu\boxtimes \rho}$. Then $\alpha(F)\leq \nu^{\rho}/(2^{4\beta\vartheta\nu})$.
\end{lemma}

\begin{proof}
By the choice of $\vartheta$, we have $\theta\leq 2^{-2/\vartheta}$. For each $v\in V(F)=V(G_0^{\mkern2mu\boxtimes \rho})=V(G_0)^{\rho}$, let
$$D_{v}=\{u\in V(F): |\{i\in [\rho]: u(i)\neq v(i)\}|<\beta\}.$$

We claim that

\sta{\label{st:sizeDv} $|D_{v}|<2^{4\beta\vartheta\nu}$ for all $v\in V(F)$.}

To see this, note that
$$ |D_{v}|=\sum_{j=0}^{\beta-1}\binom{\rho}{j}(\nu-1)^{j}<(4\vartheta\nu)^{\beta}\sum_{j=0}^{\beta-1}\binom{\rho}{j}\left(\mfrac{\nu-1}{4\vartheta\nu}\right)^{\! j}<(4\vartheta\nu)^{\beta}\left(1+\mfrac{1}{4\vartheta}\right)^{\! \rho}\leq 2^{2\beta\vartheta\nu}\!\left(1+\mfrac{1}{4\vartheta}\right)^{\! \rho},$$
where the last inequality holds since $2\vartheta\nu\leq 2^{2\vartheta\nu -1}$. Moreover, since $1+1/(4\vartheta)<e^{1/(4\vartheta)}$, it follows that 
$(1+(1/4\vartheta))^{\rho}<e^{\rho/(4\vartheta)}=(e^{1/2})^{2\beta\vartheta\nu}<2^{2\beta\vartheta\nu}$.
This proves \eqref{st:sizeDv}.
\medskip

Now, let $S$ be a stable set in $F$, and let $S'\subseteq S$ be maximal subject to $D_{v}\cap S'=\{v\}$ for every $v\in S'$. It follows from \eqref{st:sizeDv} and the maximality of $S'$ that $|S'|\geq |S|/(2^{4\beta\vartheta\nu})$. Also, $S'$ is a stable set in $G_0^{\mkern2mu\boxtimes \rho}$, for otherwise there exists $b\in A(G_0^{\mkern2mu\boxtimes \rho})$ with $\supp(b)\subseteq S'\subseteq S$, and since $D_{v}\cap S'=\{v\}$ for all $v\in\supp(b)\subseteq S'$, it follows that $|\{i\in [\rho]: |\{v(i):v\in\supp(b)\}|>1\}|\geq \beta$. But then $b\in A(F)$, contrary to the assumption that $S$ is stable in $F$. Hence,
$$|S|\leq 2^{4\beta\vartheta\nu}|S'|\leq 2^{4\beta\vartheta\nu}\alpha(G_0^{\mkern2mu\boxtimes \rho})\leq 2^{4\beta\vartheta\nu}(\theta\nu)^{\rho}
\leq 2^{4\beta\vartheta\nu}\left(\nu^{\rho}2^{-2\rho/\vartheta}\right)=\nu^{\rho}/(2^{4\beta\vartheta\nu}).$$
This completes the proof of \Cref{lem:thinning}.
\end{proof}

For $\rho,\sigma\in \poi$, $\psi\in [\rho]^{\sigma}$ and $B\subseteq [\rho]$, we define
$$\ell_{B}(\psi)=\begin{cases}
    \min\{j\in [\sigma]:\psi(j)\in B\} & \quad \text{if }\  \psi^{-1}(B)\neq \varnothing;\\
    \sigma+1 & \quad \text{if }\   \psi^{-1}(B)=\varnothing.
\end{cases}$$
Thus, $\ell_{B}(\psi)$ is the length of the shortest ``prefix'' of $\psi$ that meets $B$ (and $\sigma+1$ if it does not meet $B$ at all). Let $s\in \poi$. For $\beta\in \poi$, we say that an $s$-tuple $(\psi_{1},\ldots,\psi_{s})\in ([\rho]^{\sigma})^{s}$ is \textit{$\beta$-hitting} if 
$$\ell_{B}(\psi_{1})+\cdots+\ell_{B}(\psi_{s})\leq \sigma$$
for every $B\subseteq [\rho]$ with $|B|\geq \beta$. The following lemma bounds the number of $\beta$-hitting tuples from below.

\begin{lemma}\label{lem:prefixmaps}
Let $\beta,\gamma,s,\sigma\in \poi$ with $\beta\geq s$, $\gamma\geq 2$ and $\sigma\geq 2\beta$, and let $\rho=\beta\gamma$. Then all but fewer than $(9\gamma\sigma/\beta)^{\beta}2^{\beta-(\sigma/\gamma)}\rho^{\sigma s}$ tuples $(\psi_{1},\ldots,\psi_{s})\in ([\rho]^{\sigma})^{s}$ are $\beta$-hitting.
\end{lemma}

\begin{proof}
Let $B\in \binom{[\rho]}{\beta}$, and let
$$\mca{S}_B=\{(\psi_{1},\ldots,\psi_{s})\in ([\rho]^{\sigma})^{s}:\ell_{B}(\psi_{1})+\cdots+\ell_{B}(\psi_{s})\geq \sigma+1\}.$$
Note that every subset $B$ of $[\rho]$ with $|B|\geq \beta$ contains some $B'\in \binom{[\rho]}{\beta}$, and in particular $\ell_{B}(\psi_{i})\leq \ell_{B'}(\psi_{i})$ for every $i\in [s]$. Therefore, since $\binom{\rho}{\beta}\leq (3\gamma)^{\beta}$,
it suffices to show that 
$$|\mca{S}_B|<\left(\mfrac{3\sigma}{\beta}\right)^{\beta}2^{\beta-(\sigma/\gamma)}\rho^{\sigma s}$$
for every $B\in \binom{[\rho]}{\beta}$. 

Let $B\in \binom{[\rho]}{\beta}$ be fixed, and let $\Lambda=\{\lambda\in (\poi\cup \{0\})^{s}:\lambda(1)+\cdots+\lambda(s)=\sigma+1-s\}$. Since $s-1<\beta\leq \sigma/2$, we have
$$|\Lambda|=\binom{\sigma}{s-1}<\binom{\sigma}{\beta}\leq \left(\mfrac{3\sigma}{\beta}\right)^{\! \beta}.$$
For each $\lambda\in \Lambda$, let 
$$\mca{S}_{\lambda}=\{(\psi_{1},\ldots,\psi_{s})\in \mca{S}_B:\ell_{B}(\psi_{i})>\lambda(i)\text{ for every }i\in [s]\}.$$
If $(\psi_{1},\ldots,\psi_{s})\in \mca{S}_B$, then $(\ell_{B}(\psi_{1})-1)+\cdots+(\ell_{B}(\psi_{s})-1)\geq \sigma+1-s$, and so some $\lambda\in \Lambda$ satisfies $\lambda(i)\leq \ell_{B}(\psi_{i})-1$ for every $i\in [s]$. Consequently,
$$\mca{S}_B=\bigcup_{\lambda\in \Lambda}\mca{S}_{\lambda}.$$
Also, note that $(1-(1/\gamma))^{\gamma}<1/e<1/2$. Thus, for every $\lambda\in \Lambda$,
$$|\mca{S}_{\lambda}|\leq \prod_{i=1}^{s}(\rho-\beta)^{\lambda(i)}\rho^{\sigma-\lambda(i)}=\left(1-\mfrac{1}{\gamma}\right)^{\! \sigma+1-s}\rho^{\sigma s}<2^{-(\sigma+1-s)/\gamma}\rho^{\sigma s}<2^{\beta-(\sigma/\gamma)}\rho^{\sigma s}.$$
It follows that
$$|\mca{S}_B|\leq \sum_{\lambda\in \Lambda}|\mca{S}_{\lambda}|<\left(\mfrac{3\sigma}{\beta}\right)^{\beta}2^{\beta-(\sigma/\gamma)}\rho^{\sigma s}.$$
This completes the proof of \Cref{lem:prefixmaps}.
\end{proof}

We also need a quick lower bound on the number of balanced tuples:

\begin{lemma}\label{lem:balanced}
    Let $q,\nu\in \poi$ and let $\rho=q\nu$. Let $V$ be a set with $|V|=\nu$ and let $\mca{V}$ be the set of all balanced tuples in $V^{\rho}$. Then $|\mca{V}|>\nu^{\rho}(3q+3)^{-\nu}$.
\end{lemma}
\begin{proof}
Let $V=\{v_{1},\ldots, v_{\nu}\}$, let
$\Lambda=\{\lambda\in (\poi\cup \{0\})^{\nu}:\lambda_{1}+\cdots+\lambda_{\nu}=\rho\}$, and for each $\lambda\in \Lambda$, let
$\mca{V}_{\lambda}=\{x\in V^{\rho}: |\{j\in [\rho]:x(j)=v_{i}\}|=\lambda_{i}\text{ for every }i\in [\nu]\}$. Then $|\mca{V}_{\lambda}|=\rho!/(\lambda_{1}! \cdots \lambda_{\nu}!)$. In particular, $|\mca{V}_{\lambda}|$ attains its maximum over all $\lambda\in \Lambda$ precisely when $\lambda_{1}=\cdots=\lambda_{\nu}=\rho/\nu=q$; that is, when $\mca{V}_{\lambda}=\mca{V}$. Since $(\mca{V}_{\lambda}: \lambda\in \Lambda)$ is a partition of $V^{\rho}$, it follows that
$|\mca{V}|\geq \nu^{\rho}/|\Lambda|$. On the other hand,
$$|\Lambda|=\binom{\rho+\nu-1}{\nu-1}<\binom{\rho+\nu}{\nu}\leq \left(\mfrac{3(\rho+\nu)}{\nu}\right)^{\! \nu}=(3q+3)^{\nu}.$$
This completes the proof of \Cref{lem:balanced}.
\end{proof}

\subsection{Forcing many arcs inside $X$}\label{subsec:manyedgesinsideX} We are now ready to combine the material from the previous two subsections to construct the tuple $\mf{a}$ required by \Cref{lem:choosefertileedge}.

\begin{lemma}\label{lem:actualtuple}
Let $(\Gamma,G_0,r,s,t)$ be a candidate with $|V(G_0)|=\nu\in \poi$ and $\overline{\Theta}(G_0)\leq \theta$ for some $\theta\in (0,1)$. Let
$$\mu=\mfrac{208\nu\log\nu}{(1-\theta)^{2}}$$
and let $\delta\in (0,1]$ such that
$$2^{4\nu(s+2)/(1-\theta)}\leq 1/\delta\leq 2^{(1-\theta)^{2}t/(104\nu)}.$$
Let $X$ be a $\delta$-dense subset of $V(\Gamma)$. Then there exists $\mf{a}\in A(\Gamma)^{M}$, for some $M\in \poi$, such that at least
$$\tau_{\mf{a}}\nu^{2\sigma_{\mf{a}}+s(r+t-1)}\delta^{\mu}$$
entries of $\mf{a}$ are contained in $X$.
\end{lemma}

\begin{proof}
Throughout, write $V=V(G_0)$ and let $d=1/\delta$. Since $\alpha(G_0)\leq \theta\nu<\nu$, we have $\nu\geq r\geq 3$. Let
$$\vartheta=\left\lceil\mfrac{-2}{\log\theta}\right\rceil;\qquad \beta=\left\lceil\mfrac{\log(4d)}{2\vartheta\nu}\right\rceil;\qquad \gamma=4\vartheta^{2}\nu,$$
and let
$$\rho=\beta\gamma=4\vartheta^{2}\beta\nu;\qquad \sigma=\beta\gamma(2\vartheta\nu+3\lceil\log \gamma\rceil+6).$$
We start by proving several inequalities involving the above parameters.

\sta{\label{st:tupleparameters} We have
\begin{itemize}[itemsep=1mm,topsep=3pt]
    \item $\vartheta\leq 2/(1-\theta)$;
    \item $\beta>s+2$;
    \item $\sigma\leq 8\beta\vartheta\gamma\nu\leq 2\beta\gamma^{2}$;
    \item $\beta\vartheta\gamma\nu<3\vartheta^{2}\nu\log d$; and
    \item $\sigma<t$.
\end{itemize}}

For the first inequality, note that if $\theta\leq 1/2$, then $\vartheta\leq 2\leq 2/(1-\theta)$. Also, if $1/2<\theta<1$, then $1<1/\theta<2$, and so $\log(1/\theta)\geq (1/\theta)-1$ by the concavity of $\log$ on $[1,2]$. Thus,
$$\vartheta=\left\lceil\mfrac{2}{\log(1/\theta)}\right\rceil\leq \mfrac{2}{\log(1/\theta)}+1\leq \mfrac{2\theta}{1-\theta}+1=\mfrac{1+\theta}{1-\theta}<\mfrac{2}{1-\theta}.$$
For the second, from $d\geq 2^{4\nu(s+2)/(1-\theta)}$, we have $\log d\geq 4\nu(s+2)/(1-\theta)\geq 2\vartheta\nu(s+2)$. By the choice of $\beta$, we have
$\beta>(\log d)/(2\vartheta\nu)\geq s+2$. For the third, fourth, and fifth inequalities, note that since $\vartheta\geq 1$ and $\nu\geq 3$, we have $(2\vartheta-1)(\nu-1)\geq 2$, and so $2\vartheta\nu-2\geq 2\vartheta+\nu-1$. Combined with $\vartheta\leq 2^{\vartheta-1}$ and $\nu\leq 2^{\nu-1}$, this yields $\gamma=4\vartheta^{2}\nu\leq 2^{2\vartheta+\nu-1}\leq 2^{2\vartheta\nu-2}$, and so
$$\sigma=\beta\gamma(2\vartheta\nu+3\lceil\log \gamma\rceil+6)\leq \beta\gamma(2\vartheta\nu+3(2\vartheta\nu-2)+6)=8\beta\vartheta\gamma\nu\leq 2\beta\gamma^{2}.$$
Moreover, $\log d\geq 2\vartheta\nu(s+2)>4\vartheta\nu+4$. Consequently,
$$\beta\vartheta\gamma\nu\leq \vartheta\left(\mfrac{\log(4d)}{2\vartheta\nu}+1\right)(4\vartheta^{2}\nu)\nu=2\vartheta^{2}\nu(\log d+2\vartheta\nu+2)<3\vartheta^{2}\nu\log d.$$
It follows that
$$\sigma\leq 8\beta\vartheta\gamma\nu<24\vartheta^{2}\nu\log d\leq \mfrac{96\nu\log d}{(1-\theta)^{2}}\leq \mfrac{12t}{13}<t,$$
where the penultimate inequality follows from $d\leq 2^{(1-\theta)^{2}t/(104\nu)}$. This proves \eqref{st:tupleparameters}.
\medskip

Let $\mca{V}$ be the set of all balanced tuples in $V^{\rho}$. We show that

\sta{\label{st:tuplecomparison} $2|\mca{V}|^{r-1}\nu^{2\sigma+(r-1)s}<\delta^{1-\mu}$.}

By \eqref{st:tupleparameters}, we have $\beta>s$. Since $\gamma>\nu\geq r$, it follows that
$$(r-1)s<\nu \beta<\beta\gamma=\rho.$$ Also, by \eqref{st:tupleparameters},
$$2\sigma+\rho r\leq 16\beta\vartheta\gamma\nu+\beta\gamma\nu\leq 17\beta\vartheta\gamma\nu<51\vartheta^{2}\nu\log d.$$
Since $|\mca{V}|\leq \nu^{\rho}$, $d=1/\delta>2$ and $\vartheta^{2}\nu\log\nu>2$, it follows that
$$2d|\mca{V}|^{r-1}\nu^{2\sigma+(r-1)s}\leq 2d\nu^{2\sigma+\rho r}<d^{2+51\vartheta^{2}\nu\log\nu}< d^{52\vartheta^{2}\nu\log\nu}\leq d^{208\nu\log\nu/(1-\theta)^{2}}=d^{\mu},$$
where the penultimate inequality uses $\vartheta\leq 2/(1-\theta)$ from \eqref{st:tupleparameters}. This proves \eqref{st:tuplecomparison}.
\medskip

Let $q=\rho/\nu=4\vartheta^{2}\beta$. Let $F_{0}$ be the $\beta$-thinning of $G_0^{\mkern2mu\boxtimes \rho}$, and let $F$ be a spanning subdigraph of $F_{0}[\mca{V}]$ obtained by keeping exactly one arc with each support. Also, let $\mca{F}$ be the family of all $\beta$-hitting tuples in $([\rho]^{\sigma})^{s}$. We claim that

\sta{\label{st:tuplesourceandmaps} We have $\alpha(F)<(\delta/4)|\mca{V}|$ and $|\mca{F}|>(1-\delta/4)\rho^{\sigma s}$.}

By \eqref{st:tupleparameters}, $\beta>s+2\geq 3$. It follows that $(2\vartheta-1)(\beta-1)>2$, and so $2\vartheta+\beta+1<2\beta\vartheta$. Since $\vartheta\leq 2^{\vartheta-1}$ and $\beta\leq 2^{\beta-1}$,
$$3q+3=3(4\vartheta^{2}\beta+1)<16\vartheta^{2}\beta\leq 2^{2\vartheta+\beta+1}<2^{2\beta\vartheta}.$$
Thus, by \Cref{lem:thinning,lem:balanced} and the choice of $\beta$,
$$\alpha(F)\leq \mfrac{\nu^{\rho}}{2^{4\beta\vartheta\nu}}<\mfrac{|\mca{V}|(3q+3)^{\nu}}{2^{4\beta\vartheta\nu}}<\mfrac{|\mca{V}|}{2^{2\beta\vartheta\nu}}\leq \mfrac{|\mca{V}|}{4d}=\mfrac{\delta|\mca{V}|}{4}.$$
Recall that $\gamma>2$, $\sigma>\beta\gamma>2\beta$ and $\rho=\beta\gamma$. By \Cref{lem:prefixmaps},
$$|\mca{F}|>\left(1-\left(\mfrac{9\gamma\sigma}{\beta}\right)^{\beta}2^{\beta-\sigma/\gamma}\right)\rho^{\sigma s}.$$
Recall also that by \eqref{st:tupleparameters}, we have
$\sigma\leq 2\beta\gamma^{2}$. Therefore,
$$\left(\mfrac{9\gamma\sigma}{\beta}\right)^{\!\beta}2^{\beta-\sigma/\gamma}\leq (18\gamma^{3})^{\beta}2^{\beta-\sigma/\gamma}<2^{\beta(3\lceil\log \gamma\rceil+6)-\sigma/\gamma}=2^{-2\beta\vartheta\nu}\leq \mfrac{1}{4d}=\mfrac{\delta}{4}.$$
This proves \eqref{st:tuplesourceandmaps}.
\medskip

Next,  for each $(\psi,z)\in ([\rho]^{\sigma})^{s}\times (V^{t-\sigma})^{s}$, let $\Psi_{\psi,z}$ be the $(\psi,z)$-prefix sampler on $V$, and for every $(b,\psi,z)\in A(F)\times \mca{F}\times (V^{t-\sigma})^{s}$, let
$$a_{b,\psi,z}=(\Psi_{\psi,z}(u^{\smallparen{1}}),\ldots,\Psi_{\psi,z}(u^{\smallparen{r}})),\qquad\text{where }b=(u^{\smallparen{1}},\ldots,u^{\smallparen{r}}).$$
We claim that

\sta{\label{st:tuplehyperedges} For every $(b,\psi,z)\in A(F)\times \mca{F}\times (V^{t-\sigma})^{s}$, we have $a_{b,\psi,z}\in A(\Gamma)$ and $\sigma(a_{b,\psi,z})\leq \sigma$.}

Let $b=(u^{\smallparen{1}},\ldots,u^{\smallparen{r}})\in A(F)$, let $\psi=(\psi_{1},\ldots,\psi_{s})\in \mca{F}$, let $z\in (V^{t-\sigma})^{s}$, and let
$$B_{b}=\{j\in [\rho]:(u^{\smallparen{1}}(j),\ldots,u^{\smallparen{r}}(j))\in A(G_0)\}.$$
Since $F$ is a subdigraph of the $\beta$-thinning of $G_0^{\mkern2mu\boxtimes \rho}$, we have $|B_{b}|\geq \beta$. For each $i\in [s]$, let $\lambda_{i}=\ell_{B_{b}}(\psi_{i})$. Since $\psi$ is $\beta$-hitting, it follows that $\lambda_{1}+\cdots+\lambda_{s}\leq \sigma$, and in particular $\lambda=(\lambda_{1},\ldots,\lambda_{s})\in [\sigma]^{s}$. For each $k\in [r]$, write
$$v^{\smallparen{k}}=\Psi_{\psi,z}(u^{\smallparen{k}}).$$
For each $i\in [s]$, by the choice of $\lambda_{i}$, we have $\psi_{i}(j)\notin B_{b}$ for all $j\in [\lambda_{i}-1]$, and $\psi_{i}(\lambda_{i})\in B_{b}$. Since $b\in A(G_0^{\mkern2mu\boxtimes \rho})$, it follows that
\begin{itemize}[itemsep=1.5mm,topsep=3pt]
    \item $v_{i}^{\smallparen{1}}(j)=\cdots=v_{i}^{\smallparen{r}}(j)$ for every $j\in [\lambda_{i}-1]$; and
    \item $(v_{i}^{\smallparen{1}}(\lambda_{i}),\ldots,v_{i}^{\smallparen{r}}(\lambda_{i}))\in A(G_0)$.
\end{itemize}
Therefore, $\lambda$ is the certificate for $a_{b,\psi,z}=(v^{\smallparen{1}},\ldots,v^{\smallparen{r}})$ to belong to $A(\Gamma)$. Moreover, $\sigma(a_{b,\psi,z})=\lambda_{1}+\cdots+\lambda_{s}\leq \sigma$. This proves \eqref{st:tuplehyperedges}.
\medskip

From here on, let
$$\mf{a}=(a_{b,\psi,z}:(b,\psi,z)\in A(F)\times \mca{F}\times (V^{t-\sigma})^{s})$$
and let $M=|A(F)\times \mca{F}\times (V^{t-\sigma})^{s}|$. By \eqref{st:tuplehyperedges}, $\mf{a}$ is an $M$-tuple of arcs of $\Gamma$ with $\sigma_{\mf{a}}\leq \sigma$.

To bound $\tau_{\mf{a}}$, note that for every $y\in \mca{V}$ and every $x\in (V^{t})^{s}=V(\Gamma)$, the number of pairs $(\psi,z)\in ([\rho]^{\sigma})^{s}\times (V^{t-\sigma})^{s}$ satisfying $\Psi_{\psi,z}(y)=x$ is exactly $q^{\sigma s}$ (with an argument identical to the one before \eqref{st:manytoone}). To count the entries $a_{b,\psi,z}$ of $\mf{a}$ containing each $x\in V(\Gamma)$, we may first choose a pair $(b,y)$ with $b\in A(F)$ and $y\in\supp(b)$, and then a pair $(\psi,z)$ with $\Psi_{\psi,z}(y)=x$. Since
$r|A(F)|\leq r\binom{|\mca{V}|}{r}\leq |\mca{V}|^{r}$, it follows that $\tau_{\mf{a}}\leq q^{\sigma s}|\mca{V}|^{r}$.

Let $F'$ be the hypergraph with vertex set $\mca{V}$ and hyperedge set $\{\supp(a):a\in A(F)\}$. Since each hyperedge of $F'$ is the support of a unique arc of $F$, we have $\alpha(F')=\alpha(F)$ and a triple counted for $F'$ gives exactly one entry of $\mf{a}$. Now, by \eqref{st:tuplesourceandmaps}, we can apply \Cref{lem:manytriples} to $F'$ with $\delta_{1}=\delta_{2}=1-\delta/4$ and $\delta_{3}=1-\delta$. It follows that the number of entries of $\mf{a}$ contained in $X$ is at least
$$\left(\left(1-\mfrac{\delta}{4}\right)^{2}-(1-\delta)\right)\rho^{\sigma s}\nu^{s(t-\sigma)}|\mca{V}|=\left(\mfrac{\delta^2}{16}+\mfrac{\delta}{2}\right)\rho^{\sigma s}\nu^{s(t-\sigma)}|\mca{V}|>\mfrac{\delta}{2}q^{\sigma s}\nu^{st}|\mca{V}|.$$
Combining this with \eqref{st:tuplecomparison}, $\sigma_{\mf{a}}\leq \sigma$ and $\tau_{\mf{a}}\leq q^{\sigma s}|\mca{V}|^{r}$, we deduce that the number of entries of $\mf{a}$ contained in $X$ is greater than
$$\mfrac{\delta}{2}q^{\sigma s}\nu^{st}|\mca{V}|\geq \mfrac{\tau_{\mf{a}}\delta\nu^{st}}{2|\mca{V}|^{r-1}}>\tau_{\mf{a}}\nu^{2\sigma+s(r+t-1)}\delta^{\mu}\geq \tau_{\mf{a}}\nu^{2\sigma_{\mf{a}}+s(r+t-1)}\delta^{\mu}.$$
This completes the proof.
\end{proof}

\subsection{Part Assembly} At long last, we give a proof of \Cref{lem:completeparts}, which we restate:

\completeparts*

\begin{proof} By the choice of $\delta$ and $\mu$, and by \Cref{lem:actualtuple,lem:choosefertileedge} (with $\Delta=\delta^{\mu}$), there is an arc $a=(v^{\smallparen{1}},\ldots,v^{\smallparen{r}})\in A(\Gamma)$ which is $(X,\delta^{\mu})$-fertile. For each $k\in [r]$, let
$$X_{k}=\mca{R}_{\Gamma}\!\left(a,v^{\smallparen{k}}\right)\cap X.$$
Since $a$ is $(X,\delta^{\mu})$-fertile, each $X_{k}$ has density at least $\delta^{\mu}$ in $V(\Gamma)$. By \Cref{obs:replace}, for every $(x^{\smallparen{1}},\ldots,x^{\smallparen{r}})\in X_{1}\times \cdots\times X_{r}$, we have $(x^{\smallparen{1}},\ldots,x^{\smallparen{r}})\in A(\Gamma)$; in particular, $X_{1},\ldots,X_{r}$ are pairwise disjoint. This completes the proof of \Cref{lem:completeparts}.
\end{proof}

\section{Constructing $h$-lexicographic $r$-digraphs of Shannon ratio below $1$}\label{sec:smallshannon}

In this section, we prove \Cref{thm:smallshannon}. Let us first give a sketch. The goal is to construct, for fixed integers $h\geq 2$ and $r\geq 3$, an $r$-digraph $G_{0}$ on $\nu\leq 2^{12hr^{2}}$ vertices such that (a) $G_{0}$ is $h$-lexicographic; and (b) for every $n\in \poi$ and every stable set $X$ in $G_{0}^{\mkern2mu\boxtimes n}$, we have $|X|\leq (\nu/4)^{n}$. We start with a digraph $\mca{D}$ (recall that a \textit{digraph} is a simple $2$-digraph) with vertex set $V$ of suitable cardinality $\nu$ along with an $(r-1)$-coloring of its arcs, take $V(G_{0})=V$, and declare an ordered $r$-tuple $(x_{1},\ldots,x_{r})$ of distinct vertices in $V$ to be an arc if $x_{1},\ldots,x_{r}$ form a ``rainbow outstar'' in $\mca{D}$ centered at $x_{1}$; that is, $x_{i+1}$ is an out-neighbor of $x_{1}$ of color $i$ for every $i\in [r-1]$. Moreover, we construct $\mca{D}$ so that it satisfies the following two properties (constructing $\mca{D}$ with these properties, especially the latter, is the most technical part of the proof):
\medskip

\begin{enumerate}[{\rm (A)},itemsep=1.5mm,topsep=3pt]
    \item $\mca{D}$ has ``directed'' and ``mixed'' girth larger than $(r-1)h$; that is, every cycle of length at most $(r-1)h$ in $\mca{D}$ is both undirected and monochromatic.
    \item For every $n\in \poi$, the $n^{\rm th}$ Kronecker power of the ``outstar detector'' of $\mca{D}$ has slice rank at most $(\nu/4)^{n}$. Here the outstar detector is the function $T\in \mathbb{Q}^{V^{r}}$ defined by $T(x)=1$ if $x_{1}=\cdots=x_{r}$, $T(x)=-1$ if $x_{1},\ldots,x_{r}$ form a rainbow outstar in $\mca{D}$ centered at $x_{1}$, and $T(x)=0$ otherwise. Its $n^{\rm th}$ Kronecker power is the function $T^{\otimes n}\in \mathbb{Q}^{(V^{n})^{r}}$ defined by $$T^{\otimes n}(x)=\prod_{k=1}^{n}T(x_{1}(k),\ldots,x_{r}(k)).$$
    (We will define slice rank in Subsection~\ref{subsec:slicerank}; its definition is not needed to follow this sketch.)
\end{enumerate}

Then, we show that properties (a) and (b) for $G_{0}$ follow, respectively, from (A) and (B). Explicitly, a quick induction on the number of vertices of a subdigraph of $G_{0}$ with at most $h$ arcs derives (a) from (A). To deduce (b) from (B), observe that if $X$ is a stable set in $G_{0}^{\mkern2mu\boxtimes n}$, then $T^{\otimes n}|_{X^{r}}$ is diagonal: for every $x\in X^{r}$, we have $T^{\otimes n}(x)=1$ if $x_{1}=\cdots=x_{r}$, and $T^{\otimes n}(x)=0$ otherwise. A lemma of Tao \cite{taoslicerank} then implies that the slice rank of $T^{\otimes n}$ is at least $|X|$. But now by (B), $|X|\leq (\nu/4)^{n}$, as required.

\subsection{Rainbow outstars in arc-colored digraphs}\label{subsec:arccolored} Let $D$ be a digraph. For each $(u,v)\in A(D)$, we say that $u$ is an \textit{in-neighbor} of $v$ and $v$ is an \textit{out-neighbor} of $u$. The sets of all in-neighbors and of all out-neighbors of a vertex $u$ in $D$ are denoted, respectively, by $N_{D}^{-}(u)$ and $N_{D}^{+}(u)$.  For $m\in \poi$, an \textit{$m$-arc-colored digraph} is a pair $\mca{D}=(D,\varphi)$ where $D$ is a digraph and $\varphi\in [m]^{A(D)}$. Let $\mca{D}=(D,\varphi)$ be an $m$-arc-colored digraph, and write $V=V(D)$.

\begin{itemize}[itemsep=1.5mm,topsep=3pt]
\item We say that a cycle $C$ in $D$ is \textit{monochromatic} if $|\varphi(A(C))|=1$.
    \item For every $u\in V$ and $i\in [m]$, we define $$N^{+}_{\mca{D},i}(u)=\{v\in N_{D}^{+}(u):\varphi(u,v)=i\}.$$
\item The \textit{outstar $(m+1)$-digraph} of $\mca{D}$ is the $(m+1)$-digraph $G$ with $V(G)=V$ and
$$A(G)=\{(x_{1},\ldots,x_{m+1})\in V^{\underline{m+1}}:\ x_{i+1}\in N^{+}_{\mca{D},i}(x_{1}) \text{ for every } i\in [m]\}.$$
\end{itemize}

Our first lemma says that:

\begin{lemma}\label{lem:outstars}
Let $h,m\in \poi$ with $h\geq 1$ and let $\mca{D}=(D,\varphi)$ be an $m$-arc-colored digraph such that every cycle of length at most $hm$ in $D$ is both undirected and monochromatic. Then the outstar $(m+1)$-digraph $G$ of $\mca{D}$ is $h$-lexicographic.
\end{lemma}

\begin{proof}
We prove by induction on $|V|$ that every subdigraph $H=(V,A)$ of $G$ with $|A|\leq h$ is lexicographic. We may assume that $A\neq \varnothing$. For each arc $a\in A$, write 
$$a=(x_{a,1},\ldots,x_{a,m+1}).$$
Then $x_{a,i+1}\in N^{+}_{\mca{D},i}(x_{a,1})$ for every $i\in [m]$.

Let $D'$ be the digraph with $V(D')=V$ and
$$A(D')=\{(x_{a,1},x_{a,i+1}):a\in A,\ i\in [m]\}.$$
Since $|A(D')|\leq m|A|\leq hm$, every cycle in $D'$ is both undirected and monochromatic. Since $A\neq \varnothing$, there is a connected component $C_{0}$ of the underlying undirected graph of $D'$ with at least two vertices. Since $D'$ has no directed cycle, there exists $u\in V(C_{0})$ with $N^{-}_{D'}(u)=\varnothing$.

Let $D''$ be the digraph obtained from $D'$ by deleting $u$, and let $\mca{C}$ be the set of connected components of the underlying undirected graph of $D''$. For each $C\in \mca{C}$, all arcs between $u$ and $C$, if there are any such arcs, are directed away from $u$, and have the same color. Indeed, if two such arcs $(u,x)$ and $(u,y)$ had different colors, then together with a path in $C$ between $x$ and $y$, they would form a non-monochromatic cycle in $D'$, which is impossible. In other words,

\sta{\label{st:outstarcomponents} For every $C\in \mca{C}$ with $N_{D'}^{+}(u)\cap V(C)\neq \varnothing$, there exists a unique $i_{C}\in [m]$ such that
$$N^{+}_{D'}(u)\cap V(C)\subseteq N^{+}_{\mca{D},i_{C}}(u).$$}

Now, for every connected component $C\in \mca{C}$ with $N_{D'}^{+}(u)\cap V(C)\neq \varnothing$, let $i_{C}\in [m]$ be as in \eqref{st:outstarcomponents}. Define 
$$V_{0},V_1,\ldots,V_{m}$$
as follows:

\begin{itemize}[itemsep=1.5mm,topsep=3pt]
    \item let $V_{0}$ be the union of $\{u\}$ and the vertex sets of all components $C\in \mca{C}$ with $N_{D'}^{+}(u)\cap V(C)=\varnothing$. Equivalently, 
    $$V_{0}=\{u\}\cup (V(H)\setminus V(C_{0})).$$
    \item for each $i\in [m]$, let $V_{i}$ be the union of the vertex sets of all $C\in \mca{C}$ for which $N_{D'}^{+}(u)\cap V(C)\neq \varnothing$ and $i_{C}=i$.
\end{itemize}

Since $N^{-}_{D'}(u)=\varnothing$ and $C_{0}$ has at least two vertices, it follows from the definition of $D'$ that there exists $a\in A(H)$ such that $x_{a,1}=u\in V_{0}$, and thus $x_{a,i+1}\in V_{i}$ for all $i\in [m]$. So, by \eqref{st:outstarcomponents}, $(V_{0},\ldots,V_{m})$ is a partition of $V(D')=V(H)$ into $m+1$ nonempty proper subsets. In particular, by the inductive hypothesis, $H[V_{i}]$ is lexicographic for every $i\in \{0,\ldots,m\}$. 

Moreover, let $a\in A(H)$. If $x_{a,1}=u$, then by \eqref{st:outstarcomponents}, we have $x_{a,i+1}\in V_{i}$ for every $i\in [m]$, and so $a\in V_{0}\times V_{1}\times\cdots\times V_{m}$. If $x_{a,1}\neq u$, then since $N^{-}_{D'}(u)=\varnothing$, it follows that $u\notin \supp(a)$; in particular, $\supp(a)\subseteq V(D'')$, and thus $\supp(a)\subseteq V(C)$ for some $C\in \mca{C}$ because $\supp(a)$ induces a connected subgraph in the underlying undirected graph of $D''$; note that $x_{a,1}$ is adjacent to all other vertices in $\supp(a)$. We deduce that either $a\in V_{0}\times V_{1}\times\cdots\times V_{m}$, or $\supp(a)\subseteq V_{i}$ for some $i\in \{0,\ldots,m\}$. Hence, by \Cref{obs:recursivelexicographic}, $H$ is lexicographic. This completes the proof of \Cref{lem:outstars}.
\end{proof}

For the next lemma, we need two more definitions:

\begin{itemize}[itemsep=1.5mm,topsep=3pt]
    \item Let $\mca{D}$ be an $m$-arc-colored digraph with vertex set $V$ for some $m\in \poi$. The \textit{outstar detector} of $\mca{D}$ is the function $T_{\mca{D}}\in \mathbb{Q}^{V^{m+1}}$ defined by
$$T_{\mca{D}}(x)=\begin{cases}
1 &\quad \text{if } x_{1}=\cdots=x_{m+1};\\
-1 &\quad \text{if } x_{i+1}\in N^{+}_{\mca{D},i}(x_{1}) \text{ for every } i\in [m];\\
0 &\quad \text{otherwise}.
\end{cases}$$
\item Let $m\in \poi$, let $\mathbb{F}$ be a field, let $V$ be a set, and let $T\in \mathbb{F}^{V^{m+1}}$. We say that $T$ is \textit{diagonal} if $T(x)=0$ except possibly when $x_{1}=\cdots=x_{m+1}$. For each $n\in \poi$, the \textit{$n^{\rm th}$ Kronecker power} of $T$ is the function $T^{\otimes n}\in \mathbb{F}^{(V^{n})^{m+1}}$ defined by
$$T^{\otimes n}(x)=\prod_{k=1}^{n} T(x_{1}(k),\ldots,x_{m+1}(k)).$$ 
\end{itemize}

\begin{lemma}\label{lem:kroneckerdiagonal}
Let $m\in \poi$, let $\mca{D}=(D,\varphi)$ be an $m$-arc-colored digraph, and let $G$ be the outstar $(m+1)$-digraph of $\mca{D}$. Then, for all $n\in \poi$, every stable set $X$ in $G^{\mkern2mu\boxtimes n}$, and every $x=(x_{1},\ldots,x_{m+1})\in X^{m+1}$, we have $T_{\mca{D}}^{\otimes n}(x)=1$ if $x_{1}=\cdots=x_{m+1}$, and $T_{\mca{D}}^{\otimes n}(x)=0$ otherwise. In particular, $T_{\mca{D}}^{\otimes n}\! \bigm|_{X^{m+1}}\in \mathbb{Q}^{X^{m+1}}$ is diagonal.
\end{lemma}
\begin{proof}
    Let $x=(x_{1},\ldots,x_{m+1})\in X^{m+1}$ with $T_{\mca{D}}^{\otimes n}(x_{1},\ldots,x_{m+1})\neq 0$. It follows that $T_{\mca{D}}(x_{1}(k),\ldots,x_{m+1}(k))\neq 0$ for all $k\in [n]$. From the definition of $T_{\mca{D}}$ and $G$, it follows that for each $k\in [n]$, either $x_{1}(k)=\cdots=x_{m+1}(k)$ or $(x_{1}(k),\ldots,x_{m+1}(k))\in A(G)$. Thus, by the definition of $G^{\mkern2mu\boxtimes n}$, either $x_{1}=\cdots=x_{m+1}$ or $(x_{1},\ldots,x_{m+1})\in A(G^{\mkern2mu\boxtimes n})$, and the latter is impossible since $X$ is stable in $G^{\mkern2mu\boxtimes n}$. It is also immediate from the definition of $T_{\mca{D}}$ that $T_{\mca{D}}^{\otimes n}(x)=1$ if $x_{1}=\cdots=x_{m+1}$. This completes the proof of \Cref{lem:kroneckerdiagonal}.
\medskip
\end{proof}

\subsection{A slice of slice rank}\label{subsec:slicerank}
The key tool in our proof of the bound $1/4$ on the Shannon ratio is slice rank, introduced by Tao \cite{taoslicerank} in 2016 in his symmetric reformulation of the cap-set proof of Ellenberg and Gijswijt \cite{capset}; see \cite{sliceranksurvey} for a survey.
\medskip

Let $V$ be a finite set. We define $\mathbf{1}_{V}:2^{V}\times V\to \{0,1\}$ by 
 $$\mathbf{1}_{V}(X,v)=\begin{cases}
     1& \quad \text{if }v\in X;\\
     0& \quad \text{if }v\notin X;
 \end{cases}$$
 We also define 
 $\mathbf{1}_{V}(v_{0},v)=\mathbf{1}_{V}(\{v_{0}\},v)$.
 
 Let $m\in \poi$ and let $\mathbb{F}$ be a field.

\begin{itemize}[itemsep=2mm]
    \item For $i\in [m+1]$, we denote by 
$$\mathbb{F}^{V^{m+1}}_{-i}$$
the set of all functions $f\in \mathbb{F}^{V^{m+1}}$ that are ``independent of the $i^{\rm th}$ entry''; that is, for all $x,x'\in V^{m+1}$, if $x(j)=x'(j)$ for every $j\in [m+1]\setminus \{i\}$, then $f(x)=f(x')$. 
\item A \textit{slice in $\mathbb{F}^{V^{m+1}}$ in direction $i$} is a function $S\in \mathbb{F}^{V^{m+1}}$ for which there exists $$(f,g)\in \mathbb{F}^{V}\times \mathbb{F}^{V^{m+1}}_{-i}$$
such that
$S(x)=f(x_{i})g(x)$ for every $x\in V^{m+1}$. By a \textit{slice in $\mathbb{F}^{V^{m+1}}$} we mean a slice in $\mathbb{F}^{V^{m+1}}$ in direction $i$ for some $i\in [m+1]$. 
\item The \textit{slice rank} of a function $T\in \mathbb{F}^{V^{m+1}}$, denoted by $\sr(T)$, is the minimum number of slices in $\mathbb{F}^{V^{m+1}}$ whose sum is equal to $T$.
\end{itemize}
Observe that $\sr(T)\leq |V|$ for every $T\in \mathbb{F}^{V^{m+1}}$, because
$$T(x)=\sum_{v\in V}\mathbf{1}_{V}(v,x_{1})T(v,x_{2},\ldots,x_{m+1}),$$
and $x\mapsto \mathbf{1}_{V}(v,x_{1})T(v,x_{2},\ldots,x_{m+1})$ is a slice in $\mathbb{F}^{V^{m+1}}$ in direction $1$ for each $v\in V$.
\medskip

We need two lemmas about slice rank. The first, due to Tao~\cite{taoslicerank}, characterizes the slice rank of every diagonal $T\in \mathbb{F}^{V^{m+1}}$.

\begin{lemma}[Tao~{\cite[Lemma~1]{taoslicerank}}]\label{lem:diagonal}
Let $m\in \poi$, let $V$ be a finite set and let $\mathbb{F}$ be a field. For each $v\in V$, define $\overline{v}\in V^{m+1}$ by $\overline{v}_{i}=v$ for all $i\in [m+1]$. Let $T\in \mathbb{F}^{V^{m+1}}$ be diagonal. Then 
$$\sr(T)=|\{v\in V:T(\overline{v})\neq 0\}|.$$
\end{lemma}
\medskip

The second lemma bounds the slice rank of Kronecker powers:

\begin{lemma}\label{lem:slicepowers}
Let $m,\rho,\nu\in \poi$ with $\rho\leq \nu$. Let $\mathbb{F}$ be a field, let $V$ be a set with $|V|=\nu$, and let $T\in \mathbb{F}^{V^{m+1}}$ with $\sr(T)\leq \rho$. Then, for every $n\in \poi$, we have
$$\sr\! \left(T^{\otimes n}\right)\leq \left(2\rho^{1/(m+1)}\nu^{m/(m+1)}\right)^{\! n}.$$
\end{lemma}

\begin{proof}
 Since $\sr(T)\leq \rho$, there exist integers $\rho_{1},\ldots,\rho_{m+1}\geq 0$ with $\rho_{1}+\cdots+\rho_{m+1}\leq \rho$
 as well as a set $$\mca{S}_{i}\subseteq \mathbb{F}^{V}\times \mathbb{F}^{V^{m+1}}_{-i}$$
 with $|\mca{S}_{i}|\leq \rho_{i}$ for each $i\in [m+1]$, such that for every $(x_{1},\ldots,x_{m+1})\in V^{m+1}$, we have
$$T(x_{1},\ldots,x_{m+1})=\sum_{i=1}^{m+1}\sum_{(f,g)\in \mca{S}_{i}}f(x_{i})g(x_{1},\ldots,x_{m+1}).$$

Let $\mf{B}$ be the set of all $(n+1)$-tuples 
$$\mf{b}=(\phi;(f_{1},g_{1}),\ldots,(f_{n},g_{n}))$$
such that 
\begin{itemize}[itemsep=1.5mm,topsep=3pt]
    \item $\phi\in [m+1]^{n}$; and \item $(f_{k},g_{k})\in \mca{S}_{\phi(k)}$ for every $k\in [n]$.
\end{itemize}
For each $\mf{b}\in \mf{B}$, define $A_{\mf{b}}\in \mathbb{F}^{(V^{n})^{m+1}}$ by
$$A_{\mf{b}}(x)=\prod_{k=1}^{n} f_{k}(x_{\phi(k)}(k))g_{k}(x_{1}(k),\ldots,x_{m+1}(k)).$$
Observe that

\sta{\label{st:expansion} For every $x\in (V^{n})^{m+1}$, we have 
$$ T^{\otimes n}(x)=\sum_{\mf{b}\in \mf{B}}A_{\mf{b}}(x).$$}

Let $q=\lceil n/(m+1)\rceil$. Then, for each $\mf{b}=(\phi;(f_{1},g_{1}),\ldots,(f_{n},g_{n}))\in \mf{B}$, there exists $i_{\mf{b}}\in [m+1]$ such that $|\phi^{-1}(\{i_{\mf{b}}\})|\geq q$; fix such an $i_{\mf{b}}$ and a $q$-subset $Q_{\mf{b}}$ of $\phi^{-1}(\{i_{\mf{b}}\})$. Define $B_{\mf{b}}\in \mathbb{F}^{(V^{n})^{m+1}}$ by
$$B_{\mf{b}}(x)=\left(\prod_{k\in Q_{\mf{b}}}g_{k}(x_{1}(k),\ldots,x_{m+1}(k))\right)\left(\prod_{k\in [n]\setminus Q_{\mf{b}}}f_{k}(x_{\phi(k)}(k))g_{k}(x_{1}(k),\ldots,x_{m+1}(k))\right).$$

It follows that

\sta{\label{st:fixedi} For every $\mf{b}\in \mf{B}$ and every $x\in (V^{n})^{m+1}$, we have
$$A_{\mf{b}}(x)=\left(\prod_{k\in Q_{\mf{b}}}f_{k}(x_{i_{\mf{b}}}(k))\right)B_{\mf{b}}(x).$$}

Next, for every $\mf{b}\in \mf{B}$ and $z\in V^{[n]\setminus Q_{\mf{b}}}$, define $\pi_{\mf{b},z}:(V^{n})^{m+1}\to (V^{n})^{m+1}$ by $\pi_{\mf{b},z}(x)=y$ such that for every $i\in [m+1]$ and $k\in [n]$, we have
$$y_{i}(k)=\begin{cases}
    x_{i}(k)&\quad\text{if }i\neq i_{\mf{b}};\\
    x_{i_{\mf{b}}}(k)&\quad\text{if }i=i_{\mf{b}}\text{ and }k\in Q_{\mf{b}};\\
    z(k)&\quad\text{if }i=i_{\mf{b}}\text{ and }k\notin Q_{\mf{b}}.
\end{cases}$$

We claim that

\sta{\label{st:independentvariables} Let $\mf{b}\in \mf{B}$. Then, for every $z\in V^{[n]\setminus Q_{\mf{b}}}$, we have $$B_{\mf{b}}\circ \pi_{\mf{b},z}\in \mathbb{F}^{(V^{n})^{m+1}}_{-i_{\mf{b}}}.$$ Moreover, for every $x\in (V^{n})^{m+1}$, we have
$$B_{\mf{b}}(x)=\sum_{z\in V^{[n]\setminus Q_{\mf{b}}}}\mathbf{1}_{V^{[n]\setminus Q_{\mf{b}}}}\!\left(z,\,x_{i_{\mf{b}}}\big|_{[n]\setminus Q_{\mf{b}}}\right)B_{\mf{b}}(\pi_{\mf{b},z}(x)).$$}

Let $z\in V^{[n]\setminus Q_{\mf{b}}}$ and let $x,x'\in (V^{n})^{m+1}$ such that $x_{i}=x'_{i}$ for all $i\in [m+1]\setminus \{i_{\mf{b}}\}$. Write $y=\pi_{\mf{b},z}(x)$ and $y'=\pi_{\mf{b},z}(x')$. Our goal is to prove that $B_{\mf{b}}(y)=B_{\mf{b}}(y')$. For each $k\in Q_{\mf{b}}$, since $y_{i}(k)=y'_{i}(k)$ for all $i\in [m+1]\setminus \{i_{\mf{b}}\}$, and since $g_{k}\in \mathbb{F}^{V^{m+1}}_{-\phi(k)}=\mathbb{F}^{V^{m+1}}_{-i_{\mf{b}}}$, it follows that 
$$g_{k}(y_{1}(k),\ldots,y_{m+1}(k))=g_{k}(y'_{1}(k),\ldots,y'_{m+1}(k)).$$
Also, for every $k\in [n]\setminus Q_{\mf{b}}$, we have $(y_{1}(k),\ldots,y_{m+1}(k))=(y'_{1}(k),\ldots,y'_{m+1}(k))$, since $y_{i}(k)=y'_{i}(k)$ for all $i\in [m+1]\setminus \{i_{\mf{b}}\}$ and $y_{i_{\mf{b}}}(k)=y'_{i_{\mf{b}}}(k)=z(k)$. Thus, by the definition of $B_{\mf{b}}$, we have $B_{\mf{b}}(y)=B_{\mf{b}}(y')$. This proves the first assertion. For the second assertion, fix $x\in (V^{n})^{m+1}$ and let $$w=x_{i_{\mf{b}}}\! \bigm|_{[n]\setminus Q_{\mf{b}}}.$$ Then $\pi_{\mf{b},w}(x)=x$, $\mathbf{1}_{V^{[n]\setminus Q_{\mf{b}}}}(w,w)=1$, and $\mathbf{1}_{V^{[n]\setminus Q_{\mf{b}}}}(z,w)=0$ for every $z\in V^{[n]\setminus Q_{\mf{b}}}\setminus \{w\}$. This proves \eqref{st:independentvariables}.
\medskip

Now, for each $i\in [m+1]$, define
$$\mca{F}_{i}=\left\{f\in \mathbb{F}^{V}:(f,g)\in \mca{S}_{i}\text{ for some }g\in \mathbb{F}^{V^{m+1}}_{-i}\right\}.$$
Let $\mf{C}$ be the set of all triples $\mf{c}=(i,Q,\mf{f})$ where 
\begin{itemize}[itemsep=1.5mm,topsep=3pt]
    \item $i\in [m+1]$;
    \item $Q\subseteq [n]$ with $|Q|=q$; and \item $\mf{f}:k\mapsto \mf{f}_{k}$ is a function from $Q$ to $\mca{F}_{i}$.
\end{itemize}
Since $|\mca{F}_{i}|\leq |\mca{S}_{i}|\leq \rho_{i}$ for all $i\in [m+1]$, it follows that 
$$|\mf{C}|=\sum_{i=1}^{m+1}\binom{n}{q}|\mca{F}_{i}|^{q}\leq \binom{n}{q}\sum_{i=1}^{m+1}\rho_{i}^{q}\leq \binom{n}{q}\left(\sum_{i=1}^{m+1}\rho_{i}\right)^{\! q}.$$

Therefore,

\sta{\label{st:sizeB}$\displaystyle|\mf{C}|\leq \binom{n}{q}\rho^{q}.$}

For every $\mf{c}=(i,Q,\mf{f})\in \mf{C}$, let $\mf{B}_{\mf{c}}$ be the set of all $\mf{b}=(\phi;(f_{1},g_{1}),\ldots,(f_{n},g_{n}))\in \mf{B}$ such that 
\begin{itemize}[itemsep=1.5mm,topsep=3pt]
    \item $i_{\mf{b}}=i$;
    \item $Q_{\mf{b}}=Q$; and 
    \item $f_{k}=\mf{f}_{k}$ for all $k\in Q_{\mf{b}}=Q$.
\end{itemize}

For each $\mf{c}=(i,Q,\mf{f})\in \mf{C}$ and every $z\in V^{[n]\setminus Q}$, define 
$$F_{\mf{c},z}\in \mathbb{F}^{V^{n}}\quad  \text{and}\quad  G_{\mf{c},z}\in \mathbb{F}^{(V^{n})^{m+1}}$$
by
$$F_{\mf{c},z}(x)=\mathbf{1}_{V^{[n]\setminus Q}}\!\left(z,\,x\big|_{[n]\setminus Q}\right)\prod_{k\in Q}\mf{f}_{k}(x(k));$$
$$G_{\mf{c},z}(x)=\sum_{\mf{b}\in \mf{B}_{\mf{c}}}B_{\mf{b}}(\pi_{\mf{b},z}(x)).$$
Note that for each $\mf{c}=(i,Q,\mf{f})\in \mf{C}$ and every $\mf{b}\in \mf{B}_{\mf{c}}$, we have $i_{\mf{b}}=i$. It therefore follows from the first assertion of \eqref{st:independentvariables} that

\sta{\label{st:bigslice} For every $\mf{c}=(i,Q,\mf{f})\in \mf{C}$ and every $z\in V^{[n]\setminus Q}$, we have $G_{\mf{c},z}\in \mathbb{F}^{(V^{n})^{m+1}}_{-i}$.}

For each $\mf{b}=(\phi;(f_{1},g_{1}),\ldots,(f_{n},g_{n}))\in \mf{B}$, let
$$\mf{c}_{\mf{b}}=\bigl(i_{\mf{b}},\,Q_{\mf{b}},\,k\mapsto f_{k}\bigr)\in \mf{C}.$$
From \eqref{st:fixedi}, the second assertion of \eqref{st:independentvariables}, and the definition of $F_{\mf{c}_{\mf{b}},z}$, it follows that for every $x\in (V^{n})^{m+1}$, we have

\begin{align*}
A_{\mf{b}}(x)
&=\sum_{z\in V^{[n]\setminus Q_{\mf{b}}}}\mathbf{1}_{V^{[n]\setminus Q_{\mf{b}}}}\!\left(z,\,x_{i_{\mf{b}}}\big|_{[n]\setminus Q_{\mf{b}}}\right)\left(\prod_{k\in Q_{\mf{b}}}f_{k}(x_{i_{\mf{b}}}(k))\right)B_{\mf{b}}(\pi_{\mf{b},z}(x))\\
&=\sum_{z\in V^{[n]\setminus Q_{\mf{b}}}}F_{\mf{c}_{\mf{b}},z}(x_{i_{\mf{b}}})B_{\mf{b}}(\pi_{\mf{b},z}(x)).
\end{align*}

Moreover, for each $\mf{b}\in \mf{B}$, the triple $\mf{c}_{\mf{b}}$ is indeed the only $\mf{c}\in \mf{C}$ for which $\mf{b}\in \mf{B}_{\mf{c}}$. In particular, the nonempty sets among $(\mf{B}_{\mf{c}}:\mf{c}\in \mf{C})$ form a partition of $\mf{B}$. Therefore, from \eqref{st:expansion}, it follows that for every $x\in (V^{n})^{m+1}$, we have

\begin{align*}
T^{\otimes n}(x)
&=\sum_{\mf{c}=(i,Q,\mf{f})\in \mf{C}}\ \sum_{\mf{b}\in \mf{B}_{\mf{c}}}A_{\mf{b}}(x)\\
&=\sum_{\mf{c}=(i,Q,\mf{f})\in \mf{C}}\ \sum_{\mf{b}\in \mf{B}_{\mf{c}}}\ \sum_{z\in V^{[n]\setminus Q_{\mf{b}}}}F_{\mf{c}_{\mf{b}},z}(x_{i})B_{\mf{b}}(\pi_{\mf{b},z}(x))\\
&=\sum_{\mf{c}=(i,Q,\mf{f})\in \mf{C}}\ \sum_{z\in V^{[n]\setminus Q}}F_{\mf{c},z}(x_{i})\sum_{\mf{b}\in \mf{B}_{\mf{c}}}B_{\mf{b}}(\pi_{\mf{b},z}(x))\\
&=\sum_{\mf{c}=(i,Q,\mf{f})\in \mf{C}}\ \sum_{z\in V^{[n]\setminus Q}}F_{\mf{c},z}(x_{i})G_{\mf{c},z}(x).
\end{align*}
By \eqref{st:bigslice}, each summand in the last expression is a slice in $\mathbb{F}^{(V^{n})^{m+1}}$. Since $|V^{[n]\setminus Q}|=\nu^{n-q}$ for every $\mf{c}=(i,Q,\mf{f})\in \mf{C}$, and by \eqref{st:sizeB}, we deduce that
$$\sr\! \left(T^{\otimes n}\right)\leq |\mf{C}|\nu^{n-q}\leq \binom{n}{q}\rho^{q}\nu^{n-q}=\binom{n}{q}(\rho/\nu)^{q}\nu^{n}\leq \left(2\rho^{1/(m+1)}\nu^{m/(m+1)}\right)^{\! n},$$
where the last inequality holds since $\binom{n}{q}\leq 2^{n}$, $\rho\leq \nu$, and $q\geq n/(m+1)$. This completes the proof of \Cref{lem:slicepowers}.
\end{proof}

\subsection{Constructing the arc-colored digraph}\label{subsec:constructingD} Here, we take the main technical step in the proof of \Cref{thm:smallshannon}.

\begin{lemma}\label{lem:coloreddigraph}
For all $h,m\in \poi$ with $h\geq 2$, there is an $m$-arc-colored digraph $\mca{D}=(D,\varphi)$ with the following specifications:
\medskip

\begin{itemize}[itemsep=1.5mm,topsep=3pt]
    \item $|V(D)|\leq 2^{12(m+1)^{2}h}$.
    \item Every cycle of length at most $hm$ in $D$ is both undirected and monochromatic.
    \item For every $n\in \poi$, we have
    $\sr(T_{\mca{D}}^{\otimes n})\leq \left(|V(D)|/4\right)^{n}$.
\end{itemize}
\end{lemma}
\begin{proof}
Let
$$\nu=m^{2}8^{m+2}\bigl(2m^{3}8^{m+2}\bigr)^{\! 2hm}.$$

We start with the following:

\sta{\label{st:bipartitegirth} There exists a bipartite graph $H$ of girth greater than $4hm$ with a bipartition $(V,W)$ such that $|V|=\nu$, $|W|=\nu/(2m8^{m+1})$ and every vertex in $V$ has degree $2m$ in $H$.}

Let $\Delta=m^{2}8^{m+2}$ and let $V,W$ be disjoint with $|V|=\nu$ and $|W|=\nu/(2m8^{m+1})$. Let $\mca{H}$ be the class of all bipartite graphs with bipartition $(V,W)$ and girth greater than $4hm$ in which every vertex in $V$ has degree at most $2m$ and every vertex in $W$ has degree at most $\Delta$. Choose $H\in \mca{H}$ with as many edges as possible (note that $\mca{H}\neq \varnothing$ since the edgeless graph with vertex set $V\cup W$ belongs to $\mca{H}$). If every vertex in $V$ has degree exactly $2m$ in $H$, then we are done. So, we may assume that some vertex $x\in V$ has degree strictly smaller than $2m$ in $H$. Since $|E(H)|\leq 2m\nu$, it follows that the number of vertices in $W$ with degree exactly $\Delta$ in $H$ is at most 
$2m\nu/\Delta=|W|/2$.
Also, since each vertex in $V$ has degree at most $2m$ and each vertex in $W$ has degree at most $\Delta$, there are at most
$$2m\sum_{j=0}^{2hm-1}(2m\Delta)^{j}<2m(2m\Delta)^{2hm}=\mfrac{|W|}{2}$$
vertices in $W$ at distance at most $4hm-1$ from $x$. Therefore, there exists $w\in W$ of degree smaller than $\Delta$ such that every path in $H$ between $x$ and $w$ has length greater than $4hm-1$. But now $H'=H+xw$ has girth greater than $4hm$, and so $H'\in \mca{H}$, contrary to the choice of $H$. This proves \eqref{st:bipartitegirth}.
\medskip

From here on, let $H$ be as in \eqref{st:bipartitegirth}. For every $x\in V$, fix an enumeration
$$u_{1,x},v_{1,x},\ldots,u_{m,x},v_{m,x}$$
of the $2m$ neighbors of $x$ in $H$.
For every two distinct vertices $x,y\in V$, let $M_{x,y}$ be the set of all pairs $(i,z)$ where $i\in [m]$ and $z\in V\setminus \{x,y\}$, such that
$$u_{i,x}=u_{i,z}\qquad\text{and}\qquad v_{i,z}=v_{i,y}.$$
Note that $M_{x,y}$ and $M_{y,x}$ are not necessarily equal, and that for all distinct $x,y\in V$ and each $(i,z)\in M_{x,y}$,
$x\dd u_{i,x}\dd z\dd v_{i,y}\dd y$ is a path of length four in $H$ between $x$ and $y$.

Moreover,

\sta{\label{st:uniquez} Let $x,y\in V$ be distinct. Then either $M_{x,y}=\varnothing$ or $M_{x,y}$ is a singleton. Moreover, at least one of $M_{x,y}$ and $M_{y,x}$ is empty.}

Recall that by \eqref{st:bipartitegirth}, $H$ has girth larger than $4hm\geq 8$; thus, there is at most one path of length four in $H$ between $x$ and $y$. Now, if $(i,z),(i',z')\in M_{x,y}$ are distinct, then either $i\neq i'$, and so $u_{i,x}\neq u_{i',x}$, or $z\neq z'$; in either case, the two paths 
$$x\dd u_{i,x}\dd z\dd v_{i,y}\dd y\quad \text{ and }\quad x\dd u_{i',x}\dd z'\dd v_{i',y}\dd y$$
between $x$ and $y$ in $H$ are distinct. Likewise, if $(i,z)\in M_{x,y}$ and $(i',z')\in M_{y,x}$, then $u_{i,x}\neq v_{i',x}$ (even if $i=i'$), and again the two paths 
$$x\dd u_{i,x}\dd z\dd v_{i,y}\dd y\quad \text{ and } \quad x\dd v_{i',x}\dd z'\dd u_{i',y}\dd y$$
in $H$ are distinct. This proves \eqref{st:uniquez}.
\medskip

Henceforth, let 
$$\mca{A}=\{(x,y)\in V^{\underline{2}}: M_{x,y}\neq \varnothing\}.$$
By \eqref{st:uniquez}, for each $(x,y)\in \mca{A}$, there exist unique $i_{x,y}\in [m]$ and $z_{x,y}\in V\setminus \{x,y\}$ such that $M_{x,y}=\{(i_{x,y},z_{x,y})\}$. In particular, for each $(x,y)\in \mca{A}$,
$$P_{x,y}=x\dd u_{i_{x,y},x}\dd z_{x,y}\dd v_{i_{x,y},y}\dd y$$
is the only path of length four in $H$ between $x$ and $y$.
\medskip

Define the $m$-arc-colored digraph $\mca{D}=(D,\varphi)$ as follows: 

\begin{itemize}[itemsep=1.5mm,topsep=3pt]
    \item Let $D$ be the digraph with $V(D)=V$ and $A(D)=\mca{A}$.
    \item Define $\varphi:A(D)\to [m]$ by 
$\varphi(x,y)=i_{x,y}$
for every $(x,y)\in A(D)=\mca{A}$.
\end{itemize}
Note that by \eqref{st:uniquez}, for all distinct $x,y\in V(D)$, either $(x,y)\notin A(D)$ or $(y,x)\notin A(D)$; thus, $D$ is indeed a digraph under our definition.
\medskip

Recall, from the choice of $\nu$, that
$$\log\nu=3m+6+2\log m+2hm(3m+7+3\log m).$$ Since $\log m< m$, it follows that
$$\log\nu<5m+6+2hm(6m+7)\leq h(12m^{2}+19m+6)<12(m+1)^{2}h.$$
Therefore,

\sta{\label{st:sizeD} $|V(D)|=\nu < 2^{12(m+1)^{2}h}$.}

Also, we show that

\sta{\label{st:shortcycles} Every cycle of length at most $hm$ in $D$ is both undirected and monochromatic.}

Suppose not. Assume that for some $l\in \poi$ with $3\leq l\leq hm$, there is a cycle of length $l$ in $D$ that is either directed or not monochromatic. Then, there is a cycle $C$ of length $l$ with vertex set $\{x_{1},\ldots,x_{l}\}$ and edge set $\{x_{j}x_{j+1}:j\in [l-1]\}\cup \{x_{l}x_{1}\}$ in the underlying undirected graph of $D$ such that, assuming $x_{l+1}=x_{1}$, and writing $(a_{j},b_{j})$ for the unique element of $\{(x_{j},x_{j+1}),(x_{j+1},x_{j})\}\cap A(D)$, either

\begin{itemize}[itemsep=1.5mm,topsep=3pt]
    \item $(a_{j},b_{j})=(x_{j},x_{j+1})$ for all $j\in [l]$; or
    \item $i_{a_{1},b_{1}}\neq i_{a_{2},b_{2}}$.
\end{itemize}

For each $j\in [l]$, write $i_{j}=i_{a_{j},b_{j}}$ (with $i_{l+1}=i_{1}$), $z_{j}=z_{a_{j},b_{j}}$, and $P_{j}=P_{a_{j},b_{j}}$. Let $U$ be the graph union of all the paths $P_{1},\ldots,P_{l}$. Then $U$ is a connected subgraph of $H$ with at most $4l\leq 4hm$ edges. Since $H$ has girth larger than $4hm$, it follows that $U$ is a tree. In particular, since every edge of $U$ is a cut-edge, and since 
$$x_{1}\dd P_{1}\dd x_{2}\dd\cdots\dd x_{l}\dd P_{l}\dd x_{1}$$
is a closed walk in $U$ that traverses each edge of $U$ at least once, it follows that the same walk traverses each edge of $U$ an even number of times. In other words,
$$\sum_{j=1}^{l}\mathbf{1}_{E(H)}(E(P_{j}),e)$$
is even for every $e\in E(H)$, and nonzero for every $e\in E(U)\subseteq E(H)$. On the other hand, note that for each $j\in [l]$, the three vertices in $V(P_{j})\setminus \{a_{j},b_{j}\}$ have degree $2$ in $P_{j}$. Thus, every vertex in $V(U)\setminus \{x_{1},\ldots,x_{l}\}$ has degree at least $2$ in $U$.

Now, assume first that $(a_{j},b_{j})=(x_{j},x_{j+1})$ for all $j\in [l]$. Then, for every $j\in [l]$, both $u_{i_{j+1},x_{j+1}}$ and $v_{i_{j},x_{j+1}}$ are neighbors of $x_{j+1}$ in $U$, and note that $u_{i_{j+1},x_{j+1}}\neq v_{i_{j},x_{j+1}}$ (even if $i_{j+1}=i_{j}$). But then $U$ has minimum degree at least two, a contradiction. Next, assume that $i_{1}\neq i_{2}$. Consider the two edges
$$e_{1}=x_{2}u_{i_{2},x_{2}}\quad \text{ and } e_{2}=x_{2}v_{i_{2},x_{2}}$$
of $H$. By definition, exactly one of $e_{1}$ and $e_{2}$ belongs to $E(P_{2})$ (depending on whether $(a_{2},b_{2})=(x_{2},x_{3})$ or $(a_{2},b_{2})=(x_{3},x_{2})$), whereas $E(P_{1})\cap \{e_{1},e_{2}\}=\varnothing$ since $i_{1}\neq i_{2}$. Also, for every $j\in [l]\setminus \{1,2\}$ with $E(P_{j})\cap \{e_{1},e_{2}\}\neq \varnothing$, it follows from $x_{2}\notin \{a_{j},b_{j}\}$ that $z_{j}=x_{2}$ and $i_{j}=i_{2}$, which in turn yields $e_{1},e_{2}\in E(P_{j})$. But now 
$$\sum_{j=1}^{l}|E(P_{j})\cap \{e_{1},e_{2}\}|$$
is odd, a contradiction. This proves \eqref{st:shortcycles}.
\medskip

In view of \eqref{st:sizeD} and \eqref{st:shortcycles}, it remains to prove that $\mca{D}$ satisfies the third bullet in \Cref{lem:coloreddigraph}. 

For each $i\in [m]$ and every $x,y\in V$, write $$\eta_{i}(x,y)=\mathbf{1}_{V}(N^{+}_{\mca{D},i}(x),y).$$ 
It is straightforward to check, from the definition of $T_{\mca{D}}$, that

\sta{\label{st:expandT} For every $x\in V^{m+1}$, we have 
$$T_{\mca{D}}(x)=\prod_{i=1}^{m}\mathbf{1}_{V}(x_{1},x_{i+1})-\prod_{i=1}^{m}\eta_{i}(x_{1},x_{i+1}).$$}

Next, for each $i\in [m]$ and every $w\in W$, define $$\zeta_{i,w},\xi_{i,w},c_{i,w}\in \mathbb{Q}^{V}$$
by
$$\zeta_{i,w}(x)=\mathbf{1}_{W}(w,u_{i,x});$$
$$\xi_{i,w}(x)=\mathbf{1}_{W}(w,v_{i,x});$$ 
and
$$c_{i,w}(x)=|\{z\in V\setminus \{x\}:u_{i,z}=u_{i,x},\ v_{i,z}=w\}|.$$

We claim that

\sta{\label{st:arcidentity} Let $i\in [m]$ and let $x,y\in V$. Then
$$\mathbf{1}_{V}(x,y)-\eta_{i}(x,y)=\sum_{w\in W}\bigl(\zeta_{i,w}(x)\zeta_{i,w}(y)-c_{i,w}(x)\xi_{i,w}(y)\bigr).$$}
First, observe that
$$\sum_{w\in W}\zeta_{i,w}(x)\zeta_{i,w}(y)=\mathbf{1}_{W}(u_{i,x},u_{i,y}).$$
Also, let
$$Z=\{z\in V\setminus \{x\}:u_{i,z}=u_{i,x},\ v_{i,z}=v_{i,y}\}.$$
Then, by definition,
$$\sum_{w\in W}c_{i,w}(x)\xi_{i,w}(y)=c_{i,v_{i,y}}(x)=|Z|.$$
It therefore suffices to show that
$$|Z|=\mathbf{1}_{W}(u_{i,x},u_{i,y})+\eta_{i}(x,y)-\mathbf{1}_{V}(x,y).$$
To see this, assume that $x=y$. Then $\mathbf{1}_{W}(u_{i,x},u_{i,y})=\mathbf{1}_{V}(x,y)=1$ and $\eta_{i}(x,y)=0$. Moreover, $Z=\varnothing$ since otherwise for every $z\in Z$,
$$x\dd u_{i,x}\dd z\dd v_{i,y}\dd y$$
would be a cycle of length $4\leq 4hm$ in $H$, contrary to \eqref{st:bipartitegirth}. Now, assume that $x\neq y$. Then $\mathbf{1}_{V}(x,y)=0$. By definition, we have $y\in Z$ if and only if $u_{i,x}=u_{i,y}$; in other words, 
$|Z\cap \{y\}|=\mathbf{1}_{W}(u_{i,x},u_{i,y})$. Moreover, for every $z\in V\setminus \{x,y\}$, we have $z\in Z$ if and only if $(i,z)\in M_{x,y}$. From \eqref{st:uniquez} and the definition of $\mca{D}$, it follows that 
$$|Z\setminus \{y\}|= \mathbf{1}_{V}(N^{+}_{\mca{D},i}(x),y)=\eta_{i}(x,y).$$
This proves \eqref{st:arcidentity}.
\medskip

Now, for each $i\in [m]$, define $\phi_{i}\in \mathbb{Q}^{V^{m+1}}_{-(i+1)}$ by
$$\phi_{i}(x)=\left(\prod_{j=1}^{i-1}\eta_{j}(x_{1},x_{j+1})\right)\left(\prod_{j=i+1}^{m}\mathbf{1}_{V}(x_{1},x_{j+1})\right).$$
Then, from \eqref{st:expandT}, it follows that for every $x\in V^{m+1}$, we have\footnote{The second equality follows from this elementary identity: Let $m\in \poi$, let $R$ be a commutative ring, and let $a_{1},\ldots,a_{m},b_{1},\ldots,b_{m}\in R$. Then
$$\prod_{i=1}^{m} a_{i}-\prod_{i=1}^{m} b_{i}
=\sum_{i=1}^{m}(a_{i}-b_{i})\left(\prod_{j=1}^{i-1}b_{j}\right)\left(\prod_{j=i+1}^{m} a_{j}\right).$$}
$$T_{\mca{D}}(x)=\prod_{i=1}^{m}\mathbf{1}_{V}(x_{1},x_{i+1})-\prod_{i=1}^{m}\eta_{i}(x_{1},x_{i+1})=\sum_{i=1}^{m}\bigl(\mathbf{1}_{V}(x_{1},x_{i+1})-\eta_{i}(x_{1},x_{i+1})\bigr)\phi_{i}(x).$$
Therefore, by \eqref{st:arcidentity},
$$T_{\mca{D}}(x)=\sum_{i=1}^{m}\sum_{w\in W}\bigl(\zeta_{i,w}(x_{i+1})\zeta_{i,w}(x_{1})\phi_{i}(x)-\xi_{i,w}(x_{i+1})c_{i,w}(x_{1})\phi_{i}(x)\bigr).$$
Note also that, for each $i\in [m]$ and $w\in W$, both 
$$x\mapsto \zeta_{i,w}(x_{1})\phi_{i}(x)$$
and 
$$x\mapsto c_{i,w}(x_{1})\phi_{i}(x)$$
belong to $\mathbb{Q}^{V^{m+1}}_{-(i+1)}$, and so both
$$x\mapsto \zeta_{i,w}(x_{i+1})\zeta_{i,w}(x_{1})\phi_{i}(x)$$
and
$$x\mapsto \xi_{i,w}(x_{i+1})c_{i,w}(x_{1})\phi_{i}(x)$$
are slices in $\mathbb{Q}^{V^{m+1}}$ in direction $i+1$.  Since $|W|=\nu/(2m8^{m+1})$ by \eqref{st:bipartitegirth}, it follows that 
$$\sr(T_{\mca{D}})\leq 2m|W|=\mfrac{\nu}{8^{m+1}}< \nu.$$
Hence, by \Cref{lem:slicepowers} with $\rho=\lfloor\nu/8^{m+1}\rfloor$, we have
$$\sr\!\left(T_{\mca{D}}^{\otimes n}\right)\leq \left(2\left\lfloor\mfrac{\nu}{8^{m+1}}\right\rfloor^{1/(m+1)}\nu^{m/(m+1)}\right)^{\! n}\leq \left(\mfrac{\nu}{4}\right)^{\! n}.$$
This completes the proof of \Cref{lem:coloreddigraph}.
\end{proof}

\subsection{Part assembly}\label{subsec:partassembly} Finally, we prove \Cref{thm:smallshannon}, which we restate.

\smallshannon*

\begin{proof}
Let $\mca{D}=(D,\varphi)$ be the $(r-1)$-arc-colored digraph given by \Cref{lem:coloreddigraph} applied with $m=r-1$. Let $G_{0}$ be the outstar $r$-digraph of $\mca{D}$, and write $V(G_{0})=V(D)=V$ and $|V|=\nu$. By the first assertion of \Cref{lem:coloreddigraph}, we have $\nu\leq 2^{12hr^{2}}$. By the second bullet of \Cref{lem:coloreddigraph}, every cycle of length at most $(r-1)h$ in $D$ is both undirected and monochromatic, which combined with \Cref{lem:outstars} implies that $G_{0}$ is $h$-lexicographic. It remains to prove that $\overline{\Theta}(G_{0})\leq 1/4$, and for that, it suffices to show that
$\alpha(G_{0}^{\mkern2mu\boxtimes n})\leq (\nu/4)^{n}$
for all $n\in \poi$.

Let $n\in \poi$ and let $X$ be a stable set in $G_{0}^{\mkern2mu\boxtimes n}$ of maximum cardinality. By \Cref{lem:kroneckerdiagonal}, for every $x=(x_{1},\ldots,x_{r})\in X^{r}$, we have $T_{\mca{D}}^{\otimes n}(x)=1$ if $x_{1}=\cdots=x_{r}$, and $T_{\mca{D}}^{\otimes n}(x)=0$ otherwise. In particular, $T_{\mca{D}}^{\otimes n}\! \bigm|_{X^{r}}\in \mathbb{Q}^{X^{r}}$ is diagonal. Therefore, by \Cref{lem:diagonal}, and since $\sr\!\left(T_{\mca{D}}^{\otimes n}|_{X^{r}}\right)\leq \sr(T_{\mca{D}}^{\otimes n})$, it follows that
$$\alpha(G_{0}^{\mkern2mu\boxtimes n})=|X|=\sr\left(T_{\mca{D}}^{\otimes n}\!\! \bigm|_{X^{r}}\right)\leq \sr\!\left(T_{\mca{D}}^{\otimes n}\right).$$
On the other hand, by the third bullet of \Cref{lem:coloreddigraph},
$\sr\!\left(T_{\mca{D}}^{\otimes n}\right)\leq (\nu/4)^{n}$.
This completes the proof of \Cref{thm:smallshannon}.
\end{proof}

\section{Acknowledgments}\label{sec:Acknowledgement} Our thanks to Lior Gishboliner and Sophie Spirkl for reading various parts of this manuscript and suggesting improvements, and to them and Xiangyu Li for discussions on related topics.

\section{AI declaration}\label{sec:AI}
All proofs and writing are entirely due to the author. ChatGPT was used to proofread the final draft.

\bibliographystyle{plain}
\bibliography{ref}
\end{document}